\documentclass[a4paper, 11pt]{article} 
\usepackage[margin=2.3cm, includefoot, footskip=30pt]{geometry}

\usepackage[T1]{fontenc}

\usepackage{lmodern}

\usepackage{todonotes} 

\usepackage{amsmath, amssymb, mathtools, stmaryrd}
\usepackage{graphicx}

\usepackage{mathrsfs}
\usepackage{mathtools}
\usepackage{dsfont}
\usepackage{amsthm}
\usepackage{enumerate}
\usepackage{color}
\usepackage{verbatim}

\usepackage{array}

\usepackage{amssymb, amsopn, amscd}

\usepackage{microtype}

\usepackage{babel}

\usepackage{xcolor}
\usepackage[colorlinks]{hyperref}
\hypersetup{final}
\hypersetup{
    colorlinks,
    linkcolor={blue!40!black},
    citecolor={blue!40!black},
    urlcolor={blue!80!black}
}
\usepackage{nameref}
\usepackage[all]{hypcap}

\theoremstyle{plain}
\newtheorem{theorem}{Theorem}[section]
\newtheorem{corollary}[theorem]{Corollary}
\newtheorem{proposition}[theorem]{Proposition}
\newtheorem{lemma}[theorem]{Lemma}

\newtheorem{definition}[theorem]{Definition}

\newcommand{\vertex}{\mathcal V}
\newcommand{\edge}{\mathcal E}
\newcommand{\swap}{\mathrm{Swap}}
\newcommand{\Cont}{\mathrm{Cont}}
\newcommand{\pend}{\mathrm{Pend}}

\newcommand{\Int}{\mathrm{Int}}
\newcommand{\clInt}{\overline{\mathrm{Int}}}
\newcommand{\Ext}{\mathrm{Ext}}
\newcommand{\clExt}{\overline{\mathrm{Ext}}}
\newcommand{\D}{\mathcal D}

\newcommand{\E}{\mathbb{E}}
\newcommand{\C}{\mathcal{C}}
\newcommand{\cut}{\mathrm{Cut}}

\newcommand{\R}{\mathbb{R}}
\newcommand{\X}{\mathbb{X}}

\newcommand{\Z}{\mathbb{Z}}

\newcommand{\1}{\mathds 1}

\renewcommand{\P}{\mathbb{P}}
\newcommand{\range}[2]{[\![#1,#2]\!]}

\numberwithin{equation}{section}

\begin{document}

\title{Topological end structure of invariant percolations on planar graphs}
\author{Tom Garcia-Sanchez\footnote{\href{mailto:tom.garcia-sanchez@imt-nord-europe.fr}{tom.garcia-sanchez@imt-nord-europe.fr} -- Univ. Lille, CNRS, IMT Nord Europe, UMR 8524 - Laboratoire Paul Painlev\'e, F-59000 Lille, France}}

\maketitle

\begin{abstract}
    In this paper, we study the geometry of infinite clusters in \emph{invariant percolations} on \emph{quasi-transitive} planar graphs. We investigate the number of infinite clusters having exactly $k$ topological ends, for each $k\in\{1,2,\infty\}$. We refer to the collection of these numbers as the \emph{end structure} of the percolation. Our main result classifies the possible end structures in this setting, distinguishing between the amenable and nonamenable cases, with examples realizing all cases. As a byproduct of our proofs, we also determine when the percolation can be reduced to an invariant forest preserving both its connectivity and end structure.
\end{abstract}


\begin{figure}[h]
    \centering
    \includegraphics[width=0.6\linewidth]{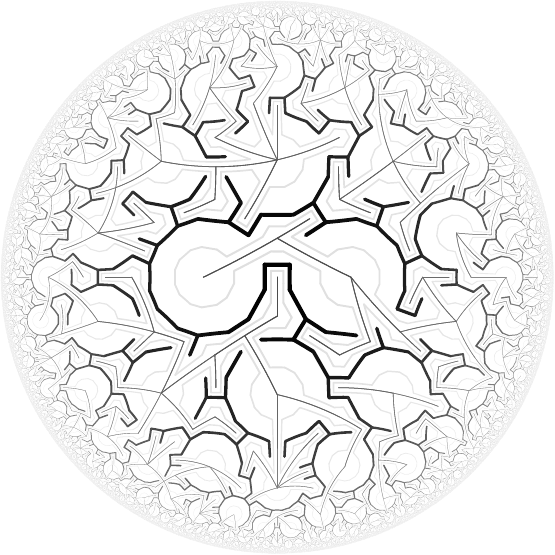}
    \caption{Simulation of an invariant forest in a nonamenable planar graph, having infinitely many one- and two-ended connected components (in thin black and light gray, respectively), and a unique $\infty$-ended one (in bold black).}
    \label{fig_cover}
\end{figure}

\tableofcontents

\section{Introduction}

\label{section_introduction}

In this paper, we study the possible geometry of the infinite clusters in invariant percolation on planar graphs. We aim to make the exposition as self-contained and accessible as possible. Let us begin by presenting and motivating the setting within the framework of group-invariant percolations on graphs, following the seminal work of Benjamini, Lyons, Peres, and Schramm~\cite{BLPS}.

Let $X=(V,E)$ be a connected simple graph that is countably infinite but locally finite (that is, every vertex has finite degree). Throughout, we identify each edge with a two-element subset of $V$. We consider a percolation $\omega$ on $X$, i.e., a random subgraph of $X$ equipped with the standard product topology. We are interested in the connected components (or clusters) of $\omega$ and, more precisely, their numbers of \emph{topological ends}. For a subgraph $H$ of $X$, its number of (topological) ends is defined as the supremum of the infinite connected component count in the subgraph of $H$ induced by $V\setminus K$, where $K$ ranges over finite subsets of $V$. If this number is $k\in\Z_{\geq1}\cup\{\infty\}$, we say that $H$ is $k$-ended. Intuitively, the number of ends measures how many genuinely distinguishable ways of escaping to infinity a graph has. It is a natural and important topological invariant. Our aim is to characterize the possible values of the sequence $(N_k)_{k\in\Z_{\geq1}\cup\{\infty\}}$, where $N_k$ denotes the (random) number of $k$-ended infinite clusters in $\omega$ for each $k\in\Z_{\geq1}\cup\{\infty\}$. As will be detailed later, such problem was notably considered and addressed by H\"aggstr\"om~\cite{haggstrom_regular_trees} in the specific case of invariant percolations on regular trees. Figure~\ref{fig_cover} shows a simulation of an invariant forest (i.e.\ acyclic percolation) that will be considered later as an example.

Of course, without further assumptions on $X$ and $\omega$, any arbitrary behavior is possible. It is therefore natural to impose some homogeneity assumption on the graph $X$, and to require the law of $\omega$ to respect it. To this end, we consider the automorphism group $\mathrm{Aut}(X)$ of $X$, consisting of all bijections $g:V\to V$ that preserve adjacency (that is, $E=\{g(e):e\in E\}$), equipped with the composition operation. This group acts naturally on $V$ by evaluation, setting $gv\coloneqq g(v)$ for every $g\in\mathrm{Aut}(X)$ and $v\in V$. We formulate our homogeneity assumption in terms of this action as follows. Fix a subgroup $G\subset\mathrm{Aut}(X)$, and assume its action on $V$ is \emph{quasi-transitive}, that is the number $\#V/G$ of classes (or orbits) is finite. Intuitively, this means there is only finitely many types of vertices that one can distinguish: if two vertices $u,v\in V$ have the same class $Gu=Gv$, then there exists a graph automorphism $g$ such that $g(u)=v$. Finally, we require the percolation to respect this homogeneity. More precisely, we assume that the law of $\omega$ is $G$-invariant: for every $g\in G$, $g\omega$ and $\omega$ have the same distribution (we consider here the induced action of $G$ on subgraphs of $X$). We emphasize that we work with $G$ rather than the whole automorphism group in order to retain greater generality.

Standard examples of graphs that are homogeneous as defined above are the $d$-dimensional lattice $\Z^d$ with $d\geq2$, considering the group of all translations, which acts \emph{transitively} (i.e., with a single orbit). One can also think of regular trees. More generally, we can consider finitely generated groups acting on their corresponding Cayley graphs. Recall that, given a group $G$ with a finite generating subset $S\subset G$, the Cayley graph $X$ of $G$ with respect to $S$ has vertex set $V\coloneqq G$ and its edges consist of all pairs $\{g, sg\}$ where $(s,g)\in S\times G$. In that case, $G$ acts naturally and transitively on $V$ by automorphisms of $X$, and can thus be identified with a subgroup of $\mathrm{Aut}(X)$.

In addition to homogeneity, the large-scale geometry of $X$ plays a fundamental role. In particular, to obtain meaningful results, it is important to distinguish between \emph{amenable} and \emph{nonamenable} graphs, which can be thought of, roughly speaking, as reflecting Euclidean and hyperbolic geometries, respectively. For instance, the $d$-dimensional lattices $\Z^d$ with $d\geq2$ are amenable, whereas regular trees of degree at least three are nonamenable. To make this distinction precise, we introduce the isoperimetric constant of $X$, defined as
    \[\iota(X)\coloneqq\inf\left\{\frac{\#\partial K}{\#K}:K\subset V,~1\leq\#K<\infty\right\},\]
where $\partial K\coloneqq\{e\in E:e\cap K\neq\emptyset,~e\cap(V\setminus K)\neq\emptyset\}$ denotes the edge boundary of $K$ in $X$ for all $K\subset V$. We say that $X$ is amenable if $\iota(X)=0$, and nonamenable otherwise.

We finally introduce one last assumption on the group $G$, which will play an important role in our results: \emph{unimodularity}. We assume that $G\subset V^V$ is closed with respect to the standard product topology. Under this assumption, $G$ is a locally compact topological group and therefore admits a non-trivial left-invariant Haar measure $\mu$, unique up to multiplication by a positive constant. Formally, we have $\mu(gB)=\mu(B)$ for each measurable set $B\subset G$ and $g\in G$. If $\mu$ is also right-invariant, meaning $\mu(\cdot g)=\mu(\cdot)$, we say that $G$ is unimodular. Although this condition may seem somewhat technical at first, it is automatically satisfied whenever $G$ is countable: in that case, $\mu$ is simply a positive multiple of the counting measure. This includes, in particular, finitely generated groups acting on their Cayley graphs. The importance of unimodularity in our setting is that it allows to use a \emph{mass-transport principle}. Notably, as will be recalled later, if $G$ is unimodular, then, by a classical mass-transport argument, almost surely, every infinite cluster of $\omega$ has either one, two, or infinitely many ends. Throughout this paper, we will then refer to the triple $(N_1,N_2,N_\infty)$ as the end structure of $\omega$.

Throughout, we assume implicitly that the subgroup $G\subset\mathrm{Aut}(X)$ acts quasi-transitively on $X$ and that the percolation $\omega$ is $G$-invariant in law. Any other assumption will be stated explicitly.\\

Let us now recall what happens in the most standard example, namely the \emph{Bernoulli bond percolation}, which is obtained by retaining each edge of $X$, independently of all the others, with fixed probability $p\in(0, 1)$. Such percolation is automatically invariant with respect to any subgroup of automorphisms, and its end structure is very well understood. By a standard \emph{ergodicity} and \emph{insertion-tolerance} argument, the number of infinite clusters must be constant equal to $0$, $1$, or $\infty$ on an event of full probability. All three possibilities can occur within a single graph for different values of the parameter $p$ (see, e.g.,~\cite{hyperbolic_percolation}). An elementary \emph{deletion-tolerance} argument shows that whenever there is almost surely a unique infinite cluster, it must be one-ended. Finally, if there are almost surely infinitely many infinite clusters and $G$ is unimodular, a mass-transport argument based on the notion of \emph{isolated} ends using insertion-tolerance gives that every infinite cluster is almost surely $\infty$-ended (see~\cite[Proposition 3.10]{indistinguishability_percolation}, which extends to the quasi-transitive case).

By contrast, the picture is considerably more complicated in the setting considered in this paper, where we allow for arbitrary dependency structures, provided only that the law of $\omega$ is $G$-invariant. This greater flexibility gives rise to a much richer variety of possible end structures. As an illustration, Figure~\ref{fig_cover} shows a simulation of an invariant forest on a nonamenable graph which will be constructed later, featuring infinitely many one- and two-ended clusters together with a unique $\infty$-ended one almost surely.

Still, as we summarize in the following proposition, which we prove in detail later, without any planarity assumption, the classification of possible end structures (i.e., those that can occur with positive probability) is essentially already known using standard arguments.

\begin{proposition}[Non-planar classification]
    \label{prop_classif_non_planar}
    Assume $G$ is unimodular. Then, one has the following.
    \begin{itemize}
        \item\textbf{Amenable case.} If $X$ is amenable, then $N_\infty=0$ almost surely, and for each fixed $d\geq3$, all end structures compatible with this constraint are realized by translation-invariant percolations in the $d$-dimensional lattice $\Z^d$.
        \item\textbf{Nonamenable case.} If $X$ is nonamenable, then $N_2\in\{0,\infty\}$ almost surely, and all end structures compatible with this constraint are realized.
    \end{itemize}
\end{proposition}

Let us briefly mention the main ideas behind this classification. The fact that $N_\infty=0$ almost surely when $X$ is amenable is a classical application of the so-called Burton--Keane~\cite{burton_and_keane} argument. The constraint on $N_2$ when $G$ is nonamenable comes from the fact that $2$-ended connected components of an invariant percolation behave like $\Z$ for most relevant properties. In particular, if $N_2\notin\{0,\infty\}$ with positive probability, then, up to enlarging the probability space, one can select a single invariant connected subgraph $X_0$ of $X$ with $\P[p_c(X_0)=1]>0$, where $p_c$ denotes the Bernoulli bond percolation threshold. A standard equivalent equivalent characterization in terms of \emph{hyperfiniteness} then gives that $X$ must be amenable.

We finally point out that the question of whether all the admissible end structures in the nonamenable case of Proposition~\ref{prop_classif_non_planar} can be realized on a single graph is surprisingly delicate. We do not know if this is the case or not.


\subsection*{Main results}

It is then natural to ask what additional constraints are enforced by \emph{planarity}. Recall that $X$ is called \emph{planar} if it can be embedded in the plane with non-crossing simple paths of $\R^2$ as edges. The graph is additionally said to be \emph{proper planar} if such an embedding can be chosen \emph{locally finite}, meaning that any compact set $K\subset\R^2$ intersects only finitely many edges and vertices. In this work, we will need to consider a notion of planarity compatible with the action of $G$, and will therefore say that $X$ is \emph{invariantly proper planar} if it admits a locally finite embedding on the plane for which the action of $G$ can be realized by homeomorphisms. The precise formulation and a discussion of these assumptions are deferred to the next section. Our main results are gathered in the following theorem.

\begin{theorem}[Planar classification]
    \label{thm_planar_classif}
    Assume $X$ is invariantly proper planar. Then $G$ is countable, hence unimodular, and one has the following.
    \begin{itemize}
        \item\textbf{Amenable case.} If $X$ is amenable, then with probability one, $N_\infty=0$, and $N_1\leq2$ with $N_1=2\implies N_2<\infty$. Further, all end structures compatible with these constraints are realized by translation-invariant percolations in $\Z^2$.
        \item\textbf{Nonamenable case.} If $X$ is nonamenable, then almost surely, $N_1\in\{0,1,\infty\}$, $N_2\in\{0, \infty\}$, $N_\infty\in\{0, 1, \infty\}$, and $N_1=1\implies N_2=N_\infty=0$. Further, all end structures compatible with these constraints are realized within a single graph.
    \end{itemize}
\end{theorem}

We now briefly discuss the additional constraints in the theorem compared with Proposition~\ref{prop_classif_non_planar}, which thus reflect the genuine rigidity imposed by planarity. In the amenable case, the constraint $N_1\leq2$ almost surely will be established through careful considerations ultimately relying on a Burton-Keane type argument. As will be explained later, this will in fact only require that $X$ is amenable and proper planar, regardless of whether the group action is compatible with a particular embedding. By contrast, the a.s.\ implication $N_1=2\implies N_2<\infty$ will be obtained by exploiting the invariant planar structure together with topological considerations. Both proof ideas are inspired by our earlier work~\cite{stationary_planar_forests}, in which analogous constraints were established for translation-stationary random spatial forests in the plane. In the nonamenable case, the a.s.\ planar constraints $N_1\in\{0,1,\infty\}$ and $N_\infty\in\{0,1,\infty\}$ are already known when $X$ is one-ended and $G$ acts transitively (see \cite[Lemma 3.5]{perco_hyperbolic_plane}). This corresponds to a setting in which a unique locally finite embedding in the plane exists up to homeomorphisms and the dual graph can be exploited. By contrast, our setting is considerably more general and notably includes graphs whose planar duals may have vertices of infinite degree, so that the usual duality arguments are not directly applicable. We develop here a different approach, which also allows us to establish the additional a.s.\ constraint $N_1=1\implies N_2=N_\infty=0$.

Note that the classification problem for the end structures has been solved for invariant percolations on regular trees by H\"aggstr\"om~\cite{haggstrom_regular_trees}. He shows that the number of infinite clusters is almost surely zero or infinite except when the percolation equals the whole tree. Considering the restriction of the percolation to its $k$-ended clusters, this gives that if the percolation is a.s.\ different from the tree, $N_k\in\{0,\infty\}$ a.s.\ for each $k\in\{1,2,\infty\}$, and he shows all possibilities compatible with these constraints are realized.

We emphasize that the construction of a translation-invariant percolation on $\Z^2$ realizing $(N_1,N_2)=(1,\infty)$ almost surely is non-trivial. To the best of our knowledge, this is the first time such an example is exhibited. 

We mention that the construction we will provide to show that all end structures admissible in the nonamenable case of Theorem~\ref{thm_planar_classif} can be realized within a single graph is not transitive. It would be interesting to investigate whether such an example can be found among transitive graphs, or even among Cayley graphs. This question is particularly relevant because the set of end structures realizable with positive probability by invariant percolations on a given graph is not determined by its quasi-isometry class (see e.g.\ \cite{bridson2013metric} for a definition). For instance, the standard Cayley graphs of $\Z$ and $\Z\times(\Z/2\Z)$ are quasi-isometric, yet no invariant percolation on the former can have exactly two infinite clusters with positive probability, whereas it is possible on the latter.\\

Beyond the classification problem, a natural related question is to determine whether $\omega$ can be reduced to a forest. To formalize this, we call \emph{end-equivalent} two percolations $\omega_1$ and $\omega_2$ on $X$ defined on a common probability space if, almost surely, they have the same equivalence classes of connected vertices, each inducing subgraphs in $\omega_1$ and $\omega_2$ having an equal number of ends. Using this definition, $\omega$ is said to be \emph{reducible to a forest} if there exists, up to enlarging the probability space, a random subgraph $\omega_F$ of $\omega$ that is invariant, end-equivalent to $\omega$, and almost surely acyclic. We answer this forest reducibility question in the following theorem. We note that, in the definition above, one may require $(\omega,\omega_F)$ to be jointly invariant rather than separately, without changing the result.

\begin{theorem}
    \label{thm_forest_reducibility}
    Assume $X$ is invariantly proper planar. Then $\omega$ is reducible to a forest if and only if $X$ is amenable or $N_1\neq1$ almost surely.
\end{theorem}

We mention that, as will be formalized later, we can always assume without loss of generality that the $2$-ended components are acyclic, since the latter essentially behave like $\Z$ as already mentioned, and this regardless of planarity. The treatment of one-ended components in the amenable case can also be obtained without the planarity assumption using a result of Tim\'ar~\cite{existence_single_one_ended} crucially exploiting unimodularity. We present here a different approach, exploiting planarity instead and obtaining an efficient proof that also covers the nonamenable case. Finally, the treatment of connected components having infinitely many ends is a direct consequence of the work of Hutchcroft and Nachmias~\cite{planar_FUSF}, which establish that the so-called \emph{free uniform spanning forest} of any connected proper planar graph with bounded degrees consists of a single tree almost surely.\\

It is natural to ask wether our results can be extended by replacing the deterministic background graph $X$ with a random rooted graph $(X,o)$. In that case, a natural choice of assumptions is to require $X$ to be almost surely proper planar and such that, when the percolation $\omega\subset X$ is viewed as a marking of $X$, $([X, \omega], o)$ is unimodular in the sense of random rooted networks (see~\cite{unimodular_random_networks}). This framework is considerably more general than the one considered in this paper. In this direction, some results of Benjamini and Tim\'ar~\cite{invariant_enbedding_unimodular_planar} on homogeneous embeddings of unimodular random planar graphs may prove useful once combined with the ideas developed here and in our previous work~\cite{stationary_planar_forests}. We do not pursue further in this direction here and leave the problem open.

Finally, we emphasize that our framework cannot be entirely stripped of its ambient graph $X$. A common planar graph (or space) seems essential for the type of rigidity results we establish here: it provides a shared geometric background that constrains the possible coexistence of clusters. If one is instead interested in the possible geometry of individual clusters, without imposing constraints on how they may interact, a number of classification results are available in considerable generality. For instance, we may cite the work of Baccelli, Mir-Omid, and Khezeli~\cite{unimodular_classification} on vertex-shifts.

\section{Tools}

\label{section_setting}

In this section, we set the main definitions and tools that will be used throughout the paper. We begin with a few graph conventions. By slight abuse of notation, for any two graphs $H$ and $H'$, we write $H\subset H'$ to mean that $H$ is a subgraph of $H'$. Similarly, we will use the union symbol for subgraphs of $X$ to refer to the graph obtained by adding both their vertex and edge sets. The vertex and edge sets of any $H\subset X$ will be denoted by $V(H)$ and $E(H)$ respectively. If $H\subset X$ and $V_0\subset V$ is a subset, we will denote by $H[V_0]$ the subgraph of $H$ induced by $V_0$. The graph distance in $X$ will be denoted by $d$. Finally the random set of $k$-ended connected components of $\omega$, also called \emph{clusters}, represented as subgraphs of $\omega$, will be denoted by $\C_k$ for each $k\in\Z_+\cup\{\infty\}$.

\subsection{Planarity}

We now precisely define the planarity assumptions we will consider. The graph $X$ is said to be \emph{planar} if there exists an \emph{embedding} of $X$ into the plane with no edge crossing, that is, an injective map $p:V\to\R^2$ and, for each edge $\{u,v\}\in E$, a simple path $\gamma_{\{u,v\}}\subset\R^2$ between $p(u)$ and $p(v)$, such that for any two distinct edges $e$ and $e'$ in $X$, the sets $\gamma_e\setminus p(e)$ and $\gamma_{e'}\setminus p(e')$ are disjoint. If the embedding can be chosen locally finite, i.e.\ such that
    \[\#p(V\cap K)<\infty\quad\text{and}\quad\#\{e\in E:\gamma_e\cap K\neq\emptyset\}<\infty\]
for any compact $K\subset\R^2$, the graph is said to be \emph{proper planar}. Finally, if there exists a locally finite embedding and a family $(\Psi_g)_{g\in G}$ of homeomorphisms $\R^2\to\R^2$ such that
    \[p(gu)=\Psi_g[p(u)]\quad\text{and}\quad\gamma_{ge}=\Psi_g(\gamma_e)\]
for all $u\in V$ and $e\in E$, then $X$ is said to be \emph{invariantly proper planar}. When this last property holds, we say that the action of $G$ extends to the corresponding embedding by homeomorphisms of the plane. 

Note that although invariant proper planarity may seem to be a very restrictive constraint that is difficult to verify in practice, results of Richter and Thomassen~\cite{3connectedplanarity} show that proper planar graphs that are $3$-connected, i.e.\ such that any two vertices are connected by three paths that are vertex-disjoint except at the endpoints, have a unique locally finite embedding up to homeomorphism. This in turn implies invariant proper planarity for such graphs with respect to any automorphism subgroup. Furthermore, if $X$ is one-ended and $G$ acts transitively, then $X$ is $3$-connected by~\cite[Lemma 2.2]{oneendedimplies3connected}. However, a one-ended quasi-transitive graph need not be $3$-connected. For instance, this is the case for the graph obtained from the planar lattice by either subdividing each of its edges or attaching a pendant vertex to each of its points.

We stress that a graph may be planar but not properly. For instance, the Cayley graph of the group $\Z\times(\Z/3\Z)$, with generators $(1,0)$ and $(0,1)$, that is, the product of a bi-infinite line with a $3$-cycle, can be shown to be planar but not properly. Similarly, a graph may be proper planar but not invariantly with respect to some automorphism subgroup. For instance, the $4$-regular tree $T_4$, which is the Cayley graph of the free group $F_2$ on two generators, is proper planar but not invariantly with respect to $\mathrm{Aut(T_4)}$, by Theorem~\ref{thm_planar_classif}, as the latter is uncountable. However, $T_4$ can be shown to be invariantly proper planar with respect to the action of $F_2$. This illustrates that invariant proper planarity is a property that crucially depends on the automorphism group considered. 

We now briefly explain why, and in which way, the assumption of invariant proper planarity will be used throughout. Fix a locally finite embedding of $X$ into the plane. We will frequently consider random variables that depend on the topology of this embedding, and in particular we will define random objects in terms of the open connected components of $\R^2$ minus the image of certain random subgraphs of $X$. Using the local finiteness of the embedding, the resulting random objects will be automatically measurable. In our arguments, invariance in law under the action of $G$ will be crucial. It is therefore important that the random variables defined from invariant objects together with the embedding as described inherit such a property. For an arbitrary fixed embedding, this need not hold. However, if the action extends to the embedding via homeomorphisms of the plane, then this is automatically the case. We will omit the details of such verifications: this is precisely where invariant proper planarity will be used in full strength.

In the remainder of the paper, whenever an embedding of $X$ in the plane is fixed, for all subgraphs $H\subset X$, we will denote by
    \[H_{\R^2}\coloneqq p[V(H)]\cup\bigcup_{e\in E(H)}\gamma_e\]
its corresponding image in $\R^2$, and call the connected components of $\R^2\setminus H_{\R^2}$ \emph{faces} for $H_{\R^2}$. If $F\subset H_{\R^2}$ is any set, we will also denote by $H^F$ the smallest subgraph of $H$ whose image in the embedding contains $F$. Finally, by convenience, up to relabeling the vertices, we will systematically assume without loss of generality that $V\subset\R^2$ and $p=\mathrm{Id}$. 

Throughout, $\|\cdot\|$ will denote the standard Euclidean norm on $\R^2$, $\mathbb D\coloneqq\{z\in\R^2:\|z\|<1\}$ the open unit disk, and $\mathbb S^1\coloneqq\partial\mathbb D$ the unit circle. We recall that $J\subset\R^2\cup\{\infty\}$ is said to be a Jordan curve if it is homeomorphic to $\mathbb S^1$. The Jordan-Sch\"onflies theorem then states that $J$ separates $\R^2\cup\{\infty\}$ into two connected components sharing $J$ as their common boundary, and that there exists more precisely an homeomorphism $\Psi$ of $\R^2\cup\{\infty\}$ with $\Psi(J)=\mathbb S^1$ (see, e.g., \cite{topology_book}). If $J\subset\R^2$, the point at infinity can be removed everywhere. In that case, we denote by $\Int J$ the unique bounded (precompact in $\R^2$) connected component of $\R^2\setminus J$ and by $\Ext J$ the other one. We also denote by $\clInt J$ and $\clExt J$ their respective topological closure. Note that if $\Phi_\gamma:\mathbb S^1\to\gamma\subset\mathbb R^2\cup\{\infty\}$, $\Phi_\pi:\mathbb S^1\to\pi\subset\mathbb R^2\cup\{\infty\}$ are homeomorphisms, $(x, y)\in\gamma\times\pi$, and $\Phi$ is the unique rotation of $\R^2\cup\{\infty\}$ around $0$ that sends $\Phi_\pi^{-1}(x)$ to $\Phi_\gamma^{-1}(y)$, then $\Psi_{\gamma}\circ\Phi\circ\Psi_\pi^{-1}$ is a homeomorphism of $\R^2\cup\{\infty\}$ mapping $\gamma$ to $\pi$ and $x$ to $y$. In particular, considering $(x,y)=(\infty,\infty)$, if $\gamma,\gamma'\subset\R^2$ satisfy that both $\gamma\cup\{\infty\}$ and $\gamma'\cup\{\infty\}$ are Jordan curves, then there exists an homeomorphism of $\R^2$ sending $\gamma$ to $\gamma'$.

We conclude this subsection by stating the following topological result, which will be a central tool. Its proof is deferred to Section~\ref{section_topological_proofs}. Note that all the assumptions referring to $G$ can be dropped for this statement.

\begin{theorem}
    \label{thm_face_boundary}
    Consider a locally finite planar embedding of $X$, a subgraph $H\subset X$, and a face $U$ of $H_{\R^2}$. The graph $H^{\partial U}$ has edge-disjoint cycles, no connected component with more than one end, and $\partial U=(H^{\partial U})_{\R^2}$. If $H$ is connected, then so is $H^{\partial U}$. If the connected components of $H$ have at most one end, then $H_{\R^2}$ admits at most one unbounded face.
\end{theorem}

\subsection{The mass-transport principle}

Next, we review the fundamental mass-transport principle. First, recall that the following is elementary yet very useful.

\begin{proposition}
    \label{prop_invariance}
    If $A$ is an invariant random subset of $V$, then $\#A\in\{0,\infty\}$ almost surely.
\end{proposition}

\begin{proof}
    Since $G$ acts quasi-transitively on the infinite set $V$, there must exist $o\in V$ such that $\#Go=\infty$. Whenever $\#A\notin\{0,\infty\}$, there exists finitely many vertices of $Go$ at minimal distance from $A$ in $X$, and one can uniformly choose independently one of them, denoted $v(A)$. Then, since $A$ is invariant and $\#gA=\#A$ for each $g\in G$,
        \begin{equation*}
            \begin{split}
                \P(\#A\notin\{0,\infty\})&=\sum_{g\in G}\P[v(A)=go,~\#A\notin\{0,\infty\}]\\
                &=\sum_{g\in G}\P[v(g^{-1}A)=o,~\#g^{-1}A\notin\{0,\infty\}]\\
                &=\sum_{g\in G}\P[v(A)=o,~\#A\notin\{0,\infty\}]\\
                &\in\{0,\infty\}.
            \end{split}
        \end{equation*}
    This shows $\#A\in\{0,\infty\}$ almost surely, as desired.
\end{proof}

From now on, unless specified otherwise, we assume that $G$ is unimodular. One of the key advantages of this assumption is that it unlocks the following mass-transport principle, which has been extensively used to derive numerous results (see in particular~\cite{BLPS}).

\begin{proposition}[Mass-transport principle]
    \label{prop_mass_transport}
    Let $f$ be a \emph{mass transport} on $X$, i.e., a random function $V^2\to[0,\infty], (u, v)\mapsto f(u, v)$. If $f$ is invariant under the diagonal action of $G$ on $V^2$, i.e.\ $(u, v)\mapsto f(gu, gv)$ and $f$ have the same law for each $g\in G$, then
        \[\E\left[\sum_{y\in V}f(o, y)\right]<\infty\iff\E\left[\sum_{x\in V}f(x, o)\right]<\infty\]
    for all $o\in V$. In words, the average mass sent from and received by any $o\in V$ are both either finite or infinite.
\end{proposition}

\begin{proof}
    Set $\bar f:V^2\to [0,\infty],~(u, v)\mapsto \E[f(u, v)]$. By invariance of $f$, $\bar f(gu, gv)=\bar f(u, v)$ for all $(u, v)\in V^2$ and $g\in G$. For each $x\in V$, let $S_x\coloneqq\{g\in G:gx=x\}$ denotes the stabilizer set of $x$ in $G$. Note that for all $x\in V$, $S_x$ is compact and open so that $\mu(S_x)\in(0,\infty)$ by properties of the Haar measure $\mu$. Let $(u, v)\in V^2$. One can write
        \begin{equation*}
            \begin{split}
                \sum_{z\in Gv} \bar f(u, z)\mu(S_v)&=\sum_{y\in Gv}\bar f(u, z)\mu(\{g\in G:gv=z\})
                =\int_G\bar f(u, gv)\mathrm d\mu(g)\\
                &=\int_G\bar f(g^{-1}u, v)\mathrm d\mu(g)
                =\sum_{z\in Gu} \bar f(z, v)\mu(\{g\in G:g^{-1}u=z\})\\
                &=\sum_{z\in Gu} \bar f(u, z)\mu(S_z).
            \end{split}
        \end{equation*}
    Since $G$ is unimodular, $\mu(S_z)=\mu(S_u)$ for all $z\in Gu$ and the display above simplifies to
        \[\frac{1}{\mu(S_u)}\sum_{z\in Gv} \bar f(u, z)=\frac{1}{\mu(S_v)}\sum_{z\in Gu} \bar f(z, v).\]
    Let $o\in V$ and let $O$ be a set of representatives for $V/G$. Assume $\E[\sum_{y\in V}f(o, y)]=\infty$. Then, as $G$ acts quasi-transitively, $O$ is finite and there must exists $o'\in R$ such that $\sum_{y\in Go'}\bar f(o, y)=\infty$. Then, 
        \[\E\left[\sum_{x\in V}f(x, o)\right]\geq\sum_{x\in Go}\bar f(x, o)=\frac{\mu(S_o)}{\mu(S_{o'})}\sum_{y\in Go'}\bar f(o, y)=\infty.\]
    The other implication is obtained symmetrically.
\end{proof}

Note that when $G$ acts transitively on $V$ (i.e. $Gv=V$ for all $v\in V$), then the proof of Proposition~\ref{prop_mass_transport} actually gives that for any diagonally invariant $f:V^2\to[0,\infty]$, the average mass sent from and received by any vertex are equal. We mention that the strength of the mass-transport principle (MTP) motivated the development of a more general framework of \emph{unimodular random networks}, whose definition is to satisfy an abstract version of the MTP (see~\cite{unimodular_random_networks}). We emphasize that the MTP strengthens Proposition~\ref{prop_invariance}, as the latter can be alternatively obtained by considering the mass-transport in which, whenever $\#A\notin\{0,\infty\}$, every $v\in V$ distributes $1$ unit of mass uniformly over $A$. An important classical consequence of the MTP is the following.

\begin{corollary}
    \label{coro_number_ends}
    Almost surely, all infinite clusters of $\omega$ have $1$, $2$, or $\infty$ many ends.
\end{corollary}

\begin{proof}
    Fix $3\leq k<\infty$ and a realization of $\omega$. For any $C\in\C_k$, let $\cut_k(C)$ denote the collection of connected subsets $K\subset V(C)$ of minimal size such that $C[V\setminus K]$ has $k$ infinite clusters. For each $C\in\C_k$, $\cut_k(C)\neq\emptyset$ and all the elements of $\cut_k(C)$ must intersect. Indeed, if by contradiction $K$ and $K'$ are two disjoint elements of $\cut_k(C)$, then $C[V\setminus K]$ and $C[V\setminus K']$ have exactly $k-1$ infinite clusters non adjacent to $K'$ and $K$, respectively. This implies that $C[V\setminus(K\cup K')]$ has at least $2(k-1)\geq k-1+3-1>k$ infinite clusters, which is absurd since $C$ is $k$-ended. Therefore, for each $C\in\C_k$, as $X$ has finite degrees and all the $K\in\cut_k(C)$ have the same size, then, $\mathrm{center}(C)\coloneqq\bigcup_{K\in\cut_k(C)}K$ is bounded and non-empty. Now, consider the following invariant mass-transport. For each $C\in\C_k$, let all vertices of $C$ distribute $1$ unit of mass uniformly in $\mathrm{center}(C)$. Then, the average mass sent from any vertex is less than $1$. Since the mass received by a vertex $x\in V$ is infinite when $x\in\mathrm{center}(C)$ for some $C\in\C_k$, the MTP implies that $\C_k=\emptyset$ almost surely.
\end{proof}

Note that in the absence of unimodularity, Corollary~\ref{coro_number_ends} may fail (see~\cite[Example 7.6]{BLPS}).

\subsection{Hyperfiniteness}

Finally, we recall a key equivalent characterization of amenability when $G$ is unimodular, which follows from~\cite[Theorems 3.4 and 5.1]{BLPS}.

\begin{theorem}[Characterization of amenability via hyperfiniteness]
    \label{thm_hyperfiniteness}
    The graph $X$ is amenable if and only if there exists an invariant random non-decreasing sequence of subgraphs $(X_n)_{n\geq1}$ such that, almost surely, $(X_n)_{n\geq1}$ converges to $X$, and $X_n$ has no infinite cluster for each $n\geq1$.
\end{theorem}

Note that in the statement of Theorem~\ref{thm_hyperfiniteness}, the invariance of the sequence $(X_n)_{n\geq1}$ is to be understood in law under the diagonal action of $G$, i.e.\ $(gX_n)_{n\geq1}$ and $(X_n)_{n\geq1}$ must be identically distributed for each $g\in G$. Also, the convergence of $(X_n)_{n\geq1}$ is to be understood pointwise as subgraphs of $X$ and can be formulated equivalently by requiring that the union of the graphs $(X_n)_{n\geq1}$ is almost surely $X$ since the sequence is non-decreasing. An important consequence of this characterization is the following.

\begin{corollary}
    \label{coro_pc_random_subgraph}
    If there exists an invariant random a.s.\ connected subgraph $X_0$ of $X$ with $\P[p_c(X_0)=1]>0$, then $X$ is amenable. 
\end{corollary}

\begin{proof}
    Up to conditioning on the invariant event $\{p_c(X_0)=1\}$, one can assume without loss of generality that $p_c(X_0)=1$ almost surely. Let $(U_e)_{e\in E}$ be i.i.d.\ random variables uniform in $[0,1]$, independent of $X_0$. For each $x\in V$, let $v_x$ denote the closest point from $x$ in $X_0$. If there are multiple possibilities, choose one uniformly at random, independently from anything else. For each $n\geq1$, let $X_n$ be the subgraph of $X$ where there is an edge between $x$ and $y$ if and only if $d(x, v_x)\leq n$, $d(y, v_y)\leq n$, and $v_x$ is connected to $v_y$ in $X_0$ using edges $e\in E(X_0)$ satisfying $U_e\leq1-\frac1n$. By construction, $(X_n)_{n\geq1}$ is invariant and non-decreasing. Fix $(x, y)\in V^2$ and $\varepsilon>0$. Since $d(x, v_x)<\infty$ and $d(y, v_y)<\infty$ almost surely, then for all $n\geq1$ big enough, the probability that $d(x, v_x)\leq n$ and $d(y, v_y)\leq n$ is at least $1-\frac\varepsilon2$. Moreover, the probability that $v_x$ is connected to $v_y$ in $X_0$ using edges $e\in E(X_0)$ satisfying $U_e\leq1-\frac1n$ is at least $1-\frac\varepsilon2$ for all $n\geq1$ big enough. Together, this shows that $\P[\{u, v\}\in E(X_n)]\geq1-\varepsilon$ for all $n\geq1$ big enough, and thus $\lim_{n\to\infty}\P[\{u, v\}\in E(X_n)]=1$, i.e., $(X_n)_{n\geq0}$ converges almost surely to $X$. Finally, since $p_c(X_0)=1$ almost surely, then with probability one, for each $n\geq0$, $X_n$ has no infinite clusters. Applying Theorem~\ref{thm_hyperfiniteness} completes the proof.
\end{proof}

\section{The amenable case}

\label{section_amenable}

In this section, we treat the amenable cases of Proposition~\ref{prop_classif_non_planar}, Theorem~\ref{thm_planar_classif} and Theorem~\ref{thm_forest_reducibility}. We begin with the following proposition, which constitutes a first step for the reduction of $\omega$ to a forest.

\begin{proposition}
    \label{prop_first_reduction}
    Assume $X$ is amenable. Up to enlarging the probability space, there exists a random forest $\omega'\subset\omega$ having almost surely the same equivalence classes of connected vertices as $\omega$ and such that $(\omega,\omega')$ is invariant.
\end{proposition}

\begin{proof}
    Since $X$ is amenable, there exists from Theorem~\ref{thm_hyperfiniteness} an invariant random non-decreasing sequence $(X_n)_{n\geq0}$ of subgraphs such that, almost surely, $(X_n)_{n\geq1}$ converges to $X$, and $X_n$ has no infinite clusters for all $n\geq1$. Then, setting $\omega_n$ to be the restriction of $\omega$ to $X_n$ for each $n\geq1$, one has that with probability one, $(\omega_n)_{n\geq1}$ converges to $\omega$ and $\omega_n$ has no infinite clusters for all $n\geq1$. Set $\omega_0$ to be the trivial graph with vertex set $V(\omega)$ and no edges for convenience. Now, let us construct inductively an invariant random non-decreasing sequence $(F_n)_{n\geq0}$ such that, for each $n\geq0$, $F_n$ is almost surely a spanning forest of $\omega_n$ having the same equivalence classes of connected vertices. To initialize, one can set $F_0\coloneqq\omega_0$. Now, assume $F_n$ has been constructed for some $n\geq0$. To define $F_{n+1}$, consider a connected component $C$ of $\omega_{n+1}$. By construction, $V(C)$ is a.s.\ finite and can be written as the union of equivalence classes of connected vertices in $F_n$. Starting from $F_n$ restricted to $C$, repeatedly add edges of $\omega_{n+1}$ that join equivalence classes of connected vertices in the current graph within $C$, until a single one remains. Whenever multiple edges can be added, choose one uniformly at random independently from everything else. Performing this procedure independently in each connected component $C$ of $\omega_{n+1}$ produces a.s.\ a well-defined graph $F_{n+1}$. By construction, $F_{n+1}$ is almost surely a spanning forest of $\omega_{n+1}$ having the same equivalence classes of connected vertices. Moreover, $(F_n)_{n\geq0}$ is invariant. Now let $F$ be the non-decreasing limit of $(F_n)_{n\geq0}$. Since $(\omega_n)_{n\geq0}$ converges a.s.\ to $\omega$ and $F_n$ has the same equivalence classes of connected vertices than $\omega_n$ for each $n\geq0$, then this property remains true at the limit for $F$ and $\omega$. Since $(F_n)_{n\geq0}$ is invariant, so is $F$. Finally, $F$ is a forest. Indeed, if $F$ contained a cycle, then each of its edges would belong to $E(F_n)$ for some $n\geq0$. Since a cycle contains finitely many edges, taking the maximum of such indices would show the cycle was already present in $F_n$ for some big enough $n\geq0$, which contradicts that the latter is a forest. This completes the proof.
\end{proof}

Next, we establish that the unique constraint on the end structure of the percolation when $X$ is amenable and no planarity constraint is available, provided $\omega$ is a forest, i.e.\ almost surely acyclic, is that $N_\infty=0$ almost surely. Its proof is a classical application of the so-called Burton--Keane argument.

\begin{proposition}
    \label{prop_burtonkeane}
    If $X$ is amenable and $\omega$ is a forest, then $N_\infty=0$ almost surely.
\end{proposition}

\begin{proof}
    Let $\omega_\infty$ be the random subgraph of $\omega$ induced by all the vertices $u\in V(\omega)$ such that $\omega[V\setminus\{u\}]$ has at least $2$ infinite connected component. Then, $\omega_\infty$ is an invariant forest, and to show that $N_\infty=0$, it suffices to check that, almost surely, $\omega_\infty$ has no vertex of degree at least $3$. Let $\mathcal T$ denote the set of vertices with degree at least $3$ in $\omega_\infty$. Fix a finite set $O\subset V$ of representatives for $V/G$, denote by $D<\infty$ the maximal degree of vertices in $X$ and set
        \[k\coloneqq\max_{u\in V}d(u, Go)=\max_{u\in O}d(u, Go)<\infty.\]
    Fix any finite subset $K\subset V$ and define $B(K, k)\coloneqq\{u\in V:d(u, K)\leq k\}$. By construction, $\omega_\infty$ has no vertex of degree $1$, hence $\omega_\infty[B(K, k+1)]$ is almost surely a finite forest whose number of leaves is at most $\#\partial B(K, k)$. Since it is a classical fact that the number of leaves in a finite forest is at least the count of vertices with degree $3$ or more, one deduces that
        \begin{equation}
            \label{eq_trif_count}
            \E(\#[B(K, k)\cap\mathcal T])\leq\#\partial B(K, k).
        \end{equation}
    By definition, every vertex of $V$ lies at distance $k$ from $Go$. Since the number of vertices within distance $k$ from any $v\in Go$ is at most $D^k$, then one deduces that
        \begin{equation}
            \label{eq_cardK}
            \#K\leq D^k\#[B(K, k)\cap (Go)].
        \end{equation}
   One can also check that $\#\partial B(K, k)\leq D^k\#\partial K$ so that
        \begin{equation*}
            \begin{split}
                D^k\#\partial K&\geq \#\partial B(K, k)\\
                &\geq \E(\#[B(K, k)\cap\mathcal T])\\
                &\geq \E(\#[B(K, k)\cap (Go)\cap\mathcal T])\\
                &=\P(o\in\mathcal T)\#[B(K, k)\cap (Go)]\\
                &\geq\P(o\in\mathcal T)D^{-k}\#K,
            \end{split}
        \end{equation*}
    where the second and last inequalities follows~\eqref{eq_trif_count} and~\eqref{eq_cardK}, respectively. This shows
        \[\P(o\in\mathcal T)\leq D^{2k}\frac{\#\partial K}{\#K}.\]
    Taking the infimum on $K$, as $X$ is amenable, this yield $\P(o\in\mathcal T)\leq D^{2k}\iota(X)=0$. Since this holds for each $o\in O$, and $\mathcal T$ is invariant, then $\mathcal T=\emptyset$ almost surely. This concludes the proof.
\end{proof}

Together with Proposition~\ref{prop_first_reduction} and the following lemma, one can drop the assumption that $\omega$ is a forest in the previous result. We recall that $H'\subset X$ is said to span $H\subset X$ if $H'\subset H$ and $V(H')=V(H)$.

\begin{lemma}
    \label{lemma_ends_subgraph}
    If $H\subset H'$ are two subgraphs of $X$ such that $H'$ is connected and spans $H$, then $H'$ has at least as many ends as $H$.
\end{lemma}

\begin{proof}
    Fix a finite subset $K\subset V$. As $V(H')=V(H)$, the equivalence classes of connected vertices in $H[V\setminus K]$ and $H'[V\setminus K]$ respectively induce two partitions partition $\Pi$ and $\Pi'$ of $V(H)\setminus K$. Since $H'$ and $H$ are connected and $K$ is finite, both $\Pi$ and $\Pi'$ consist of only finitely many classes. Additionally, as $H\subset H'$, $\Pi'$ is a sub-partition of $\Pi$. Together, this implies that $\Pi'$ must have at least as many infinite classes as $\Pi$. This shows $H[V\setminus K]$ has at least as many infinite clusters as $H'[V\setminus K]$. Hence $H'$ has at least as many ends as $H$.
\end{proof}

\begin{corollary}
    \label{coro_classic_BK}
    If $X$ is amenable, then almost surely, $N_\infty=0$. 
\end{corollary}

\begin{proof}
    It is a direct consequence of Propositions~\ref{prop_first_reduction} and \ref{prop_burtonkeane} together with Lemma~\ref{lemma_ends_subgraph}.
\end{proof}

Up to here, the non-planar constraints when $X$ is amenable have been obtained. The rest of the section is devoted to taking into account planarity and presenting examples that realize all cases of the classifications in that case.

\subsection{The swapping trick}

In this subsection, we prove forest reducibility of $\omega$ when $X$ is amenable and invariantly proper planar. Note that although this holds more generally without any planarity constraints as a direct consequence of the work of Tim\'ar~\cite{existence_single_one_ended}, the argument developed here, summarized in the theorem below, is significantly more efficient and will also apply in the nonamenable case. Throughout, $\X$ will denote the space of subgraphs $H\subset X$, equipped with the pointwise topology.

\begin{theorem}[Swapping trick]
    \label{thm_swapping_trick}
    Assume $X$ is invariantly proper planar. Then, there exists a random measurable map $\swap:\X^2\to\X$ such that
    \begin{itemize}
        \item for each $g\in G$, $(H, T)\mapsto g^{-1}\swap(gH, gT)$ is distributed as $\swap$, and
        \item for all fixed one-ended graph $H\in\X$ spanned by a two-ended tree $T\in\X$, $\swap(H,T)$ is almost surely a one-ended spanning tree of $H$.
    \end{itemize}
\end{theorem}

The goal of this subsection is to establish the previous theorem. We begin by showing that it implies forest reducibility in the amenable case.

\begin{corollary}
    \label{coro_amenable_forest_reducibility}
    If $X$ is amenable and invariantly proper planar, then $\omega$ is reducible to a forest.
\end{corollary}

\begin{proof}
    Let $\omega'\subset\omega$ be given by Proposition~\ref{prop_first_reduction}. Up to enlarging the probability space, one can take $\swap$ independent from $(\omega,\omega')$. Let $\omega_F$ be obtained from $\omega'$ by replacing $\omega'[V(C)]$ by $\swap(\omega'[V(C)], C)$ for each $C\in\C_1$ such that $\omega'[V(C)]$ is two-ended. By construction, since using Proposition~\ref{prop_burtonkeane} and Lemma~\ref{lemma_ends_subgraph}, with probability one, for each $C\in\C$, either $\omega'[V(C)]$ and $C$ have the same number of ends, or $C\in\C_1$ and $\omega'[V(C)]$ is a two-ended spanning tree of $C$, then $\omega_F$ is equivalent to $\omega$. Finally, that $\omega_F$ is invariant follows from equivariance of $\swap$ in law, i.e.\ that $(H, T)\mapsto\swap(gH,gT)$ is distributed as $g\swap$ for each $g\in G$, and its independence from $(\omega,\omega')$.
\end{proof}

From now on, we assume that $X$ is invariantly proper planar and fix a locally finite embedding for which the group action extends by homeomorphisms of the plane. We also fix an enumeration $[(u_i,v_i)]_{i\geq1}$ of $V^2$. Let 
$(L_u)_{u\in V}$ be i.i.d.\ random variables uniforms in $[0,1]$. If $H\in\X$ is not one-ended or $T\in\X$ is not a two-ended spanning tree of $H$, we set $\swap(H, T)$ to be the empty graph. Now, fix a one-ended graph $H\in\X$ and a two-ended tree $T\in\X$ spanning $H$. The remainder of this subsection is dedicated to constructing $\swap(H, T)$ in that case.

Since $T$ is a two-ended tree with finite degrees, there is a unique decomposition
    \[T=Z\cup\bigcup_{z\in V(Z)}Y_z,\]
where $Z$ a graph isomorphic to $\Z$ and $(Y_z)_{z\in V(Z)}$ are vertex-disjoint finite trees such that $V(Z)\cap V(Y_z)=\{z\}$ for each $z\in V(Z)$. In words, $Z$ is the unique bi-infinite path in $T$, and $(Y_z)_{z\in V(Z)}$ are the finite trees attached to it. For any $u\in V(H)$, we denote by $z(u)$ the unique $z\in V(Z)$ such that $u\in V(Y_z)$. As it is isomorphic to $\Z$, $Z$ admits exactly $2$ opposite total orders compatible with the graph structure in the sense that $z\in Z$ is between $z_1\in Z$ and $z_2\in Z$ if and only if the unique simple path between $z_1$ and $z_2$ in $Z$ passes through $z$. We select one of these two orders as follows. Let $i\geq1$ be the minimal index such that $\{u_i,v_i\}\in E(Z)$. If $L_{u_i}\leq\frac12$, we choose the order unique compatible total order $\preceq$ for which $u_i\preceq v_i$. Otherwise, we choose the opposite order. Let $\prec$ denote the strict order associated with $\preceq$. We now introduce the notion of a \emph{shortcut}, and prove that they exist with arbitrarily far corresponding vertices on $Z$.

\begin{definition}[Shortcuts]
    We say that $(u, v)\in V^2$ is a shortcut if $\{u, v\}\in E(H)$ and $z(u)\prec z(v)$.
\end{definition}

\begin{proposition}
    \label{prop_shortcut}
    For any $(z^-,z^+)\in V(Z)^2$ with $z^-\preceq z^+$, there exists a shortcut $(u,v)\in V^2$ with $z(u)\prec z^-\preceq z^+\prec z(v)$.
\end{proposition}

\begin{proof}
    Set $K\coloneqq\{u\in V(T):z^-\preceq z(u)\preceq z^+\}$. Then, $K$ is finite and the subgraph $T'\coloneqq T[V\setminus K]$ has only two connected components, namely with vertices vertices $V(C^-)\coloneqq\{u\in V(T):z(u)\prec z^-\}$ and $C^+\coloneqq\{u\in V(T):z^+\prec z(u)\}$, and they are both infinite. On the other hand, since $H$ is one-ended, the subgraph $H'\coloneqq H[V\setminus K]$ must have only one infinite connected component. Together, as $T'$ is a spanning subgraph of $H'$, this means $V(H)=V(C^-)\cup V(C^+)$ and $H$ is actually connected. In particular, $V(C^-)$ and $V(C^+)$ must be adjacent in $H'\subset H$, so that there exists $(u, v)\in V^2$ with $\{u, v\}\in E(H)$, $u\in V(C^-)$ and $v\in V(C^+)$. By construction, $(u, v)$ is a shortcut with $z(u)\prec z^-\preceq z^+\prec z(v)$.
\end{proof}

Next, in order to exploit planarity, we want to separate shortcuts according to the side of the plane around $Z_{\R^2}$ on which they lie. First, let us formally define this separation. Since $Z$ is isomorphic to $\Z$, then by local finiteness of the embedding, $Z_{\R^2}\cup\{\infty\}$ is a Jordan curve in $\R^2\cup\{\infty\}$, and $\R^2\setminus Z_{\R^2}$ consists of exactly two connected components, both unbounded. To label these regions, we proceed as follows. Let $i\geq1$ be the minimal index such that $\{u_i, v_i\}\in E(H)\setminus E(T)\neq\emptyset$. Then, $\gamma_{\{u_i,v_i\}}\setminus\{u_i,v_i\}\neq\emptyset$ is connected and avoids $Z_{\R^2}$. Let $Q$ be the unique connected component of $\R^2\setminus Z_{\R^2}$ that contains $\gamma_{\{u_i,v_i\}}\setminus\{u_i,v_i\}$. If $L_{u_i}\leq\frac12$, we set $Q_1\coloneqq Q$ and denote by $Q_2$ the other connected component of $\R^2\setminus Z_{\R^2}$. Otherwise, we set $Q_2\coloneqq Q$ and denote by $Q_2$ the other connected component of $\R^2\setminus Z_{\R^2}$. The following corollary ensures we can restrict Proposition~\ref{prop_shortcut} to only shortcuts corresponding to either $\overline{Q_1}$ or $\overline{Q_2}$, where the overline denotes a topological closure.

\begin{corollary}
    \label{coro_either_side}
    There exists $i\in\{1,2\}$ such that for any $(z^-,z^+)\in V(Z)^2$ with $z^-\preceq z^+$, there is a shortcut $(u, v)$ with $\gamma_{\{u, v\}}\subset \overline{Q_i}$ and $z(u)\prec z^-\preceq z^+\prec z(v)$.
\end{corollary}

\begin{proof}
    Fix $z_0\in V(Z)$. For each $n\geq 1$, let $z_{-n}$ and $z_n$ denote the only two vertices at distance $n$ from $z_0$ in $Z$, with $z_{-n}\prec z_n$. For each $n\geq1$, apply Proposition~\ref{prop_shortcut} to get a shortcut $(u_n, v_n)$ with $z(u_n)\prec z_{-n}\preceq z_n\prec z(v_n)$. Now for each $i\in\{1,2\}$, set $I_i\coloneqq\{n\geq1:\gamma_{\{u_n,v_n\}}\subset\overline{Q_i}$. By definition, for each $n\geq1$, one has $\gamma_{\{u_n,v_n\}}\subset\overline{Q_i}$ for some $i\in\{1,2\}$. This implies $I_1\cup I_2=\Z_{>0}$. In particular, there exists $i\in\{1,2\}$ such that $I_i$ is infinite. Now fix $(z^-,z^+)\in V(Z)^2$ with $z^-\prec z^+$. By construction, there exists $n_0\geq1$ such that $z_{-{n_0}}\preceq z^-\preceq z^+\prec z_{n_0}$. Since $I_i$ is infinite, there exists $n\geq n_0$ such that $n\in I_i$. Then, $(u_n, v_n)$ is a shortcut that satisfies $\gamma_{\{u_n,v_n\}}\subset\overline{Q_i}$ and $z(u_n)\prec z_{-n}\preceq z_{-{n_0}}\preceq z^-\preceq z^+\prec z_{n_0}\preceq z_n\prec z(v_n)$. This completes the proof.
\end{proof}

Now, fix $q\in\{1,2\}$ minimal such that for all $(z^-,z^+)\in V(Z)^2$ with $b^-\preceq b^+$, there is a shortcut $(u, v)$ with $\gamma_{\{u, v\}}\subset \overline{Q_q}$ and $z(u)\prec z^-\preceq z^+\prec z(v)$. The existence of such $q$ is ensured by Corollary~\ref{coro_either_side}. The key proposition that motivates the planar separation of shortcuts is the following.

\begin{proposition}
    \label{prop_planarity}
    Let $(u, v)$ and $(u', v')$ be too shortcuts such that both $\gamma_{\{u, v\}}$ and $\gamma_{\{u', v'\}}$ lie in $\overline{Q_q}$. If $z(u)\prec z(u')\prec z(v)$, then $z(v')\preceq z(v)$.
\end{proposition}

\begin{proof}
    Assume by contradiction that $z(u)\prec z(u')\prec z(v)\prec z(v')$. For each $(x, y)\in V(T)^2$, define $\gamma_{\{x, y\}, T}\subset\R^2$ as the unique simple path between $u$ and $v$ in $T_{\R^2}$. Also set
        \[\pi_{x, y}\coloneqq(\gamma_{\{z(x), x\}, T}\cup\gamma_{\{x, y\}}\cup\gamma_{\{y, z(y)\}, T})\setminus\{z(x),z(y)\}\]
    for any shortcut $(x, y)$. Since $z(u)\prec z(u')\prec z(v)$, there can not be any edge between $u$ and $v$ in $Z$. Indeed, otherwise one would have that $z(u)=u$ and $z(v)=v$ are neighbors in $Z$, which prevents $z(u')$ from lying strictly between them. Therefore, $\gamma_{\{u, v\}}\setminus\{u, v\}\subset Q_q$ and $\pi_{u, v}$ must avoid $Z_{\R^2}$. Similarly, $\pi_{u', v'}$ must avoid $Z_{\R^2}$. Since both $\pi_{u, v}$ and $\pi_{u', v'}$ are connected and contain respectively $\gamma_{\{u, v\}}\setminus\{u, v\}$ and $\gamma_{\{u, v\}}\setminus\{u, v\}$, one deduces that
        \begin{equation}
            \label{eq_side_paths}
            \pi_{u, v}\subset Q_q\quad\text{and}\quad\pi_{u', v'}\subset Q_q.
        \end{equation}
    Now, consider
        \[J\coloneqq\gamma_{\{z(u),z(v)\}, T}\cup\pi_{u, v}.\]
    By construction, using~\eqref{eq_side_paths}, $J$ forms a Jordan curve included in $\overline{Q_q}$. Since $\R^2\setminus\overline{Q_q}$ is unbounded, connected, and avoids $J$, then
        \begin{equation}
            \label{eq_extJ}
            \R^2\setminus\overline{Q_q}\subset\Ext J.
        \end{equation}
    Next, observe that because $z(u)\prec z(u')\prec z(v)\prec z(v')$, the unique simple paths between $u$ and $v$ with exactly one edge not in $T$ must be vertex disjoint from the one between $u'$ and $v'$. Hence, $\pi_{u', v'}$ must avoid $\pi_{u, v}$, and
        \begin{equation}
            \label{eq_pi_avoids_J}
            \pi_{u', v'}\cap J=\emptyset.
        \end{equation}
    Moreover, as $z(v)\prec z(v')$, then $z(v')\notin J$. Since $z(v')\in Z_{\R^2}$, it belongs to the closure of $\R^2\setminus\overline{Q_q}$. Hence, the set $\{z(v')\}\cup(\R^2\setminus\overline{Q_q})$ is connected and avoids $J$. From~\eqref{eq_extJ}, this implies $z(v')\in\Ext J$, and since $\pi_{u', v'}$ is connected, combining with \eqref{eq_pi_avoids_J} gives
        \begin{equation}
            \label{eq_pi_in_ext}
            \pi_{u', v'}\subset\Ext J.
        \end{equation}
    From the Jordan-Sch\"onflies theorem, there exists a homeomorphism $\Psi:\R^2\to\R^2$ such that $\Psi(J)=\mathbb S^1$. Since $z(u')\in Z_{\R^2}$ avoids $\overline{Z_{\R^2}\setminus J}$, there exists an open set $U_0$ containing $z(u')$ such that $Z_{\R^2}\cap U_0=J\cap U_0$. As $\Psi(U_0)$ is open, there exists $\varepsilon\in(0,1)$ such that the open ball $B$ of radius $\epsilon$ around $\Psi[z(u')]$ is included in $\Psi(U_0)$. One can check that $B\setminus \mathbb S^1$ has exactly two connected components. Set $U\coloneqq\Psi^{-1}(B)$. By construction, this is an open set containing $z(u)$ such that $U\setminus J$ equals $U\setminus Z_{\R^2}$ and consists of exactly two connected components. Then, the two connected components of $U\setminus Z_{\R^2}$ must be $U\cap Q_q$ and $U\setminus\overline{Q_q}$. On the other hand, the two connected components of $U\setminus J$ must be $U\cap\Int J$ and $U\cap\Ext J$. Then, identifying the two decompositions using that $U\setminus\overline{Q_q}\subset U\cap\Ext J$ from~\eqref{eq_extJ} yields
        \[U\cap Q_q=U\cap\Int J.\]
    Since $z(u')\in U$ belongs to the closure of $\pi_{u', v'}$, together with \eqref{eq_side_paths}, this implies that $\pi_{u', v'}$ intersects $\Int J$. Finally, since $\pi_{u', v'}$ is connected, together with \eqref{eq_pi_avoids_J}, one deduces that
        \[\pi_{u', v'}\subset\Int J,\]
    which contradicts \eqref{eq_pi_in_ext} as $\pi_{u', v'}\neq\emptyset$ while $\Int J\cap\Ext J=\emptyset$. This completes the proof.
\end{proof}

We then define maximal shortcuts and establish their useful properties.

\begin{definition}[Maximal shortcuts]
    Let $(u, v)$ be a shortcut. It is said to be maximal if $\gamma_{\{u, v\}}\subset \overline{Q_q}$ and there is no other shortcut $(u', v')$ with $z(u)=z(u')$ and either $z(v)\prec z(v')$, or $z(v)=z(v')$ with $L_u<L_{u'}$. The set of maximal shortcuts is denoted by $\mathcal S$.
\end{definition}

\begin{figure}[h]
    \label{fig_swapping_trick}
    \centering
    \includegraphics[height=0.25\linewidth]{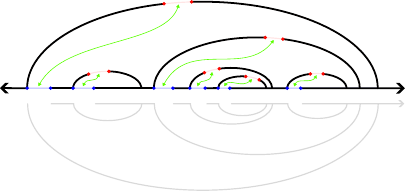}
    \caption{Simplified illustration of the construction of $\swap(H, T)$ from $T$. The graph $T$ is shown in black and blue. The bidirectional horizontal line represents $Z$, while other black lines correspond to paths between $Z$ and the endpoints of maximal shortcuts, the latter being drawn in translucent red. The green arrows represent the edge swaps that are required to obtain $\swap(H, T)$ from $T$. The mirror image of $\swap(H, T)$ is depicted in light gray at the bottom.}
\end{figure}

Finally, we define $\swap(H,T)$ as the subgraph of $H$ obtained from $T$ by deleting the edge $\{z(u),z^{+1}(u)\}$ and then adding $\{u, v\}$ for each $(u, v)\in\mathcal S$, where $z^{+1}(u)$ denotes the unique neighbor $z\in V(Z)$ of $z(u)$ with $z(u)\prec z$. An illustration of this construction is provided Figure~\ref{fig_swapping_trick}.

We now establish that $\swap(H,T)$ is almost surely a one-ended tree, starting with two lemmas.

\begin{lemma}
    \label{lemma_acyclic}
    Almost surely, the graph $\swap(H,T)$ is acyclic and has only infinite connected components.
\end{lemma}

\begin{proof}
    Fix $x\in V(T)$. By construction, there is almost surely a unique edge $\{u, v\}$ that connects $V[Y_{z(x)}]$ to $\{y\in V(T):z(x)\prec z(y)\}$ in $\swap(H,T)$. It corresponds to the unique $(u, v)\in\mathcal S$ with $z(u)=z(x)$ if such a shortcut exists, or otherwise to the edge $\{z(x),z^{+1}(x)\}$. This shows that if $C_x$ is the connected component of $x\in\vertex(T_0)$ in $\swap(G_0,T_0)$, then $\{z(y):y\in V(C_x)\}$ is unbounded in $(Z,\preceq)$, and thus infinite. Now fix a sequence $(x_i)_{1\leq i\leq \ell}\in V(T)^\ell$ with $\ell\geq1$, $x_1=x$ and $z(x)\preceq z(x_i)$ for each $i\in\range1\ell$. If $z(x)=z(x_i)$ for all $i\in\range1\ell$, then all vertices of $(x_i)_{1\leq i\leq \ell}$ belong to $V[Y_{z(x)}]$. Hence, since the subgraph of $\swap(G,T)$ induced by $V[Y_{z(x)}]$ is $Y_{z(x)}$, which is acyclic, then $(x_i)_{1\leq i\leq \ell}$ can not be a simple cycle of $\swap(H,T)$. The same conclusion holds if the $z(x_i)$ for $i\in\range1\ell$ are not all equal, since there is only one edge connecting $V[Y_{b(x)}]$ to $\{y\in V(T):z(x)\prec z(y)\}$ in $\swap(G_0,T_0)$. This shows that $\swap(G_0,T_0)$ is almost surely acyclic and has only infinite connected components.
\end{proof}

\begin{lemma}
    \label{lemma_infinite_path}
    Almost surely, if $(u, v)\in\mathcal S$ and $x\in V(T)$ are such that $z(u)\prec z(x)\prec z(v)$, then any infinite simple path in $\swap(H, T)$ starting at $x$ must pass through $V[Y_{z(u)}]\cup V[Y_{z(v)}]$.
\end{lemma}

\begin{proof}
    Let $(x_i)_{i\geq0}$ be an infinite simple path in $\swap(H,T)$ with $x_0=x$. Consider the sequence $[z(x_i)]_{i\geq0}$. Then, by definition of $\swap(H,T)$, for each $i\geq0$, either $z(x_i)$ and $z(x_{i+1})$ are neighbor in $Z$, or $\{z(x_i), z(x_{i+1})\}=\{z(u'), z(v')\}$ for some $(u', v')\in\mathcal S$. Therefore, using Proposition~\ref{prop_planarity}, one gets that for each $i\geq0$, if $z(u)\prec z(x_i)\prec z(v)$, then $z(u)\preceq z(x_{i+1})\preceq z(v)$. Finally, since the set $\{y\in V(T):z(u)\prec z(y)\prec z(v)\}$ is finite, this implies $(x_i)_{i\geq0}$ must eventually pass through $ V[Y_{z(u)}]\cup V[Y_{z(v)}]$.
\end{proof}

\begin{proposition}
    \label{prop_one_ended_tree}
    The graph $\swap(H,T)$ is almost surely a one-ended spanning tree of $H$.
\end{proposition}

\begin{proof}
    Fix $(x, y)\in V(T)^2$ with $z(x)\preceq z(y)$. By construction of $q$, there exists a shortcut $(u_0, v_0)$ with $\gamma_{\{u_0,v_0\}}\subset\overline{Q_q}$ and $z(u_0)\prec z(x)\preceq z(y)\prec z(v_0)$. Since $Y_{z(u_0)}$ is finite, there is only finitely many shortcuts $(u', v')$ with $z(u')=z(u_0)$. Hence, by definition, there exists almost surely $(u, v)\in\mathcal S$ with $z(u)=z(u_0)$. Since $(u, v)$ is a maximal, $z(v_0)\preceq z(v)$, and thus $z(u)=z(u_0)\prec z(x)\preceq z(y)\prec z(v_0)\preceq z(v)$. Now, from Lemma~\ref{lemma_acyclic}, the connected components of $x$ and $y$ in $\swap(H,T)$ must be infinite. Then, in $\swap(H, T)$, there exist two infinite simple paths starting at $x$ and $y$, and they both pass through $V[Y_{z(u)}]\cup V[Y_{z(v)}]$, which is connected by construction. This shows $\swap(H,T)$ is almost surely connected and hence a tree since it is a.s.\ acyclic from Lemma~\ref{lemma_acyclic}. It remains to check that it is one-ended. To that end, observe additionally that almost surely, $\swap(H,T)$ is acyclic, hence there is only one simple path connecting $x\notin V[Y_{z(u)}]\cup V[Y_{z(v)}]$ to $V[Y_{z(u)}]\cup V[Y_{z(v)}]$ within this graph. Using Lemma~\ref{lemma_infinite_path}, this shows that with probability one, all infinite paths from $x$ in $\swap(H,T)$ must pass through the same point of $V[Y_{z(u)}]\cup V[Y_{z(v)}]$. This implies $\swap(G_0,T_0)$ is a.s.\ one-ended, and completes the proof.
\end{proof}

Finally, checking that the $\swap$ satisfy the required properties establishes Theorem~\ref{thm_swapping_trick}.

\begin{proof}[Proof of Theorem~\ref{thm_swapping_trick}]
    That $H$ is one-ended and $T$ is a two-ended spanning tree of $H$ is an invariant property of $(H, T)\in\X^2$. The construction of $\swap(G, T)$ when this property holds is equivariant in law, as all the choices are made uniformly or use topological properties of the embedding for which the group action extends to homeomorphisms of the plane. Therefore, the map $\swap$ is equivariant in law. Finally, Proposition~\ref{prop_one_ended_tree} ensures that when $H$ is one-ended and $T$ is a two-ended spanning tree of $H$, the graph $\swap(H, T)$ is almost surely a one-ended spanning tree of $H$. This completes the proof.
\end{proof}

\subsection{The planarity constraint $N_1\leq2$}

The goal of this subsection is to establish the following.

\begin{proposition}
    \label{prop_at_most_2}
    If $X$ is amenable and proper planar, then $N_1\leq 2$ almost surely.
\end{proposition}

In what follows, we assume that $X$ is amenable and fix a locally finite embedding of $X$ in the plane. Thanks to Proposition~\ref{prop_first_reduction} and Lemma~\ref{lemma_ends_subgraph}, we can assume throughout that $\omega$ is a forest. We first introduce the following definition.

\begin{definition}[Pendant]
    For any vertex $v\in V$, define the pendant of $v$ as the random set $\pend(v)$ of vertices $u\in V$ such that all infinite simple paths in $\omega$ starting at $u$ must pass through $v$.
\end{definition}

Note that by construction, since $X$ has finite degrees, $\pend(v)$ is almost surely finite for all $v\in V$. Also, for any acyclic realization of $\omega$, if $u\in V\setminus\pend(v)$ belongs to a one-ended component of $\omega$, then as there is only one infinite simple path starting from $u$ in $\omega$, the latter must avoid $v$ by definition of $u\notin\pend(v)$. We extend the definition of $\pend$ to any finite $K\subset V$ by setting
    \[\pend(K)\coloneqq\bigcup_{v\in K}\pend(v).\]
Since $X$ is amenable, Theorem~\ref{thm_hyperfiniteness} gives that there exists a random, invariant, non-decreasing sequence $(X_n)_{n\geq1}$ of subgraphs that converges a.s.\ to $X$ and such that $X_n$ has no infinite cluster for each $n\geq1$. For each $n\geq1$, we denote by $\mathcal Q_n$ the set of connected components for $X_n$. For each $n\geq1$ and $x\in V$, we define $Q_n(x)$ as the unique connected component of $X_n$ to which $x$ belongs. Finally, for any finite $K\subset V$, we set
    \[N_1(K)\coloneqq\#\{C\in\C_1:V(C)\cap K\neq\emptyset\}.\]
To prove Proposition~\ref{prop_at_most_2}, we first establish the following key lemma.

\begin{lemma}
    \label{lemma_planar_burtonkeane}
    For all $m\geq n\geq 1$ and $K\subset V$ finite, defining the random variable
        \[T_n^m(K)\coloneqq\#\{Q\in\mathcal Q_m:\exists x\in Q,~\pend[Q_n(x)]\subset C,~N_1[Q_n(x)]\geq 3,~Q_n(x)\subset K\},\]
    one has $N_1(K)\geq T_n^m(K)$ almost surely.
\end{lemma}

\begin{proof}
    Fix $m\geq n\geq1$, $K\subset V$ finite, and an acyclic realization of $\omega$. Set $n\coloneqq T_n^m(K)$ for convenience. By definition, there exists $(x_i)_{1\leq i\leq n}\in V^n$ such that for each $i\in\range1n$, $N_1[Q_n(x_i)]\geq 3$, $\pend[Q_n(x_i)]\subset Q_m(x_i)$, $Q_n(x_i)\subset K$ and for all $j\in\range1n\setminus\{i\}$, $Q_m(x_i)\cap Q_m(x_j)=\emptyset$. Then, for each $i\in\range1n$, there exists distinct vertices $(y_i^r)_{r\in\{1,2,3\}}$ of $Q_n(x_i)$ lying in different one-ended clusters of $\omega$. Set $R_0\coloneqq1+\max\{\lfloor\|x\|\rfloor:x\in (X[K])_{\R^2}\}$. For each $i\in\range1n$ and $r\in\range13$, let $\pi_i^r:\R_+\to\R^2$ be a parametrization of the unique unbounded simple path in $\omega_{\R^2}$ started at $y_i^r$ chosen such that
        \[1=\sup\{t\geq 0:\pi_i^r(t)\in(X[Q_n(x_i)])_{\R^2}\}\quad\text{and}\quad R=\inf\{t\geq 0:\|\pi_i^r(t)\|\geq R\}\]
    for each integer $R>R_0$. Note that this is possible since the embedding is locally finite, which forces $\pi_i^r$ to be unbounded. By construction, $(\#\{\pi_i^r(R):i\in\range1n,r\in\range13\})_{R>R_0}$ is non-increasing and converges to the number of $(y_i^r)_{i\in\range1n}\in K^n$ that lie in distinct one-ended components of $\omega$. Hence, it suffices to check that $\#\{\pi_i^r(R):i\in\range1n,r\in\range13\}\geq n$ for each $R>R_0$. Fix $R>R_0$. Define the bijection
        \[f:[0,1)\to R\mathbb S^1,~\theta\mapsto(R\cos[2\pi\theta],R\sin[2\pi\theta]).\]
    For each $i\in\range1n$ and $r\in\range13$, set $\theta_i^r\coloneqq f^{-1}[\pi_i^r(R)]$. Then, for every $i\in\range1n$, up to permuting the labels $1$, $2$, and $3$, one can assume without loss of generality that
        \[\theta_i^1<\theta_i^2<\theta_i^3.\]
    To conclude the proof, it suffices to show that $i\in\range1n\mapsto\theta_i^2$ is an injection. Indeed, this imply $\#\{\pi_i^r(R):i\in\range1n,r\in\range13\}\geq\#\{\pi_i^2(R):i\in\range1n\}=\{\theta_r^2:i\in\range1n\}\geq\#\range1n=n$ as desired. Fix distinct $i,i'\in\range1n$. To show $\theta_i^2\neq\theta_{i'}^2$, it suffices to check that for each $s\in\{1,2\}$, $\{\theta_{i'}^r\}_{r\in\range13}$ lie entirely within either $[\theta_i^s,\theta_i^{s+1}]$ or $[0,1)\setminus(\theta_s,\theta_{s+1})$. Indeed, if this holds, the conjunction of the assertions for $s=1$ and $s=2$ gives that $\{\theta_{i'}^r\}_{r\in\range13}$ lie entirely within $[\theta_i^1,\theta_i^2]$, $[\theta_i^2,\theta_i^3]$, or $[0,\theta_i^1]\cup[\theta_i^3,1)$, which implies in any case the desired conclusion. Let us then fix $s\in\{1,2\}$. Let $\gamma\subset\R^2$ be a simple path between $\pi_i^s(1)$ and $\pi_i^{s+1}(1)$ in $(X[Q_n(x_i)])_{\R^2}$ and set
        \[J\coloneqq\pi_i^s[(1, R)]\cup\gamma\cup\pi_i^{s+1}[(1,R)].\]
    Then, $R\mathbb D\setminus J$, where $\mathbb D\coloneq\{z\in\R^2:\|z\|<1\}$, has exactly two connected components, denoted $U$ and $U'$, sharing $J$ as their common boundary in $R\mathbb D$, both having a boundary point in $R\mathbb S^1$. To see this, observe that if $h:\mathbb D\to\R^2$ is any homeomorphism, then $h(\frac1RJ)\cup\{\infty\}$ is a Jordan curve in $\R^2\cup\{\infty\}$. Now, let
        \[\Pi\coloneqq(X[Q_n(x_{i'})])_{\R^2}\cup\bigcup_{r\in\range13}\pi_{i'}^r[(1, R)]\subset R\mathbb D\]
    By construction, $\Pi$ is connected. By definition, $(X[Q_n(x_i)])_{\R^2}\cap (X[Q_n(x_j)])_\R^2=\emptyset$, and for each $r\in\range13$, since $y_{i'}^r\notin\pend[Q_n(x_i)]\subset Q_m(x_i)$, then $\pi_{i'}^r$ must avoid $\gamma\subset(X[Q_n(x_i)])_{\R^2}$. Additionally, for each $r, r'\in\range13$, since $y_i^r$ and $y_{i'}^{r'}$ belong to one-ended connected components of the forest $\omega$, then if $\pi_{i'}^{r'}(t_0)\in\pi_i^r(\R_+)$ for some $t_0\in\R_+$, then $\pi_{i'}^{r'}(t)\in\pi_i^r(\R_+)$ for all $t\in[t_0,\infty)$. Together, this imply that $\Pi\setminus J$ is connected, thus one has either
        \begin{equation}
            \label{eq_pi}
            \Pi\subset\overline U\quad\text{or}\quad\Pi\subset\overline{U'}.
        \end{equation}
    Let us now identify $R\mathbb S^1\cap\overline U$ and $R\mathbb S^1\cap\overline{U'}$. To that end, observe that if $\theta<\theta'$ are such that $\{\theta,\theta'\}\subset(\theta_i^s,\theta_i^{s+1})$, then the compact set $f([\theta,\theta'])$ is at positive distance from $J$, and there exists $\varepsilon>0$ such that the connected set
        \[W\coloneqq\bigcup_{a\in(1-\varepsilon, 1)}af([\theta,\theta'])\]
    avoids $J$. Since $f([\theta,\theta'])\subset\overline W$, this shows $f([\theta,\theta'])$ entirely lie in either $R\mathbb S^1\cap U$ and $R\mathbb S^1\cap U'$. Then, letting $\theta\to\theta_i^s$ and $\theta'\to\theta_i^{s+1}$ shows one has either
        \[f([\theta_i^s,\theta_i^{s+1}])\subset R\mathbb S^1\cap\overline U\quad\text{or}\quad f([\theta_i^s,\theta_i^{s+1}])\subset R\mathbb S^1\cap\overline{U'}.\]
    With the same reasoning, one gets that either
        \[R\mathbb S^1\setminus f([\theta_i^s,\theta_i^{s+1}])\subset R\mathbb S^1\cap\overline U\quad\text{or}\quad R\mathbb S^1\setminus f([\theta_i^s,\theta_i^{s+1}])\subset R\mathbb S^1\cap\overline{U'}.\]
    Together, since both $U$ and $U'$ have a boundary point in $R\mathbb S^1$ and $\overline U\cap\overline{U'}=\{f(\theta_i^s), f(\theta_i^{s+1})\}$, then
        \begin{equation}
            \label{eq_boundaries}
            \{R\mathbb S^1\cap\overline U, R\mathbb S^1\cap\overline{U'}\}=\{f([\theta_i^s,\theta_i^{s+1}]), R\mathbb S^1\setminus f([\theta_i^s,\theta_i^{s+1}])\}.
        \end{equation}
    Finally, since $\{f(\theta_{i'}^r)\}_{r\in\range13}\subset\overline{\Pi}\cap R\mathbb S^1$, one deduces from \eqref{eq_pi} with \eqref{eq_boundaries} that $\{f(\theta_{i'}^r)\}_{r\in\range13}$ is entirely contained within either $f([\theta_i^s,\theta_i^{s+1}])$ or $R\mathbb S^1\setminus f([\theta_i^s,\theta_i^{s+1}])$. Applying $f^{-1}$ yields that $\{\theta_{i'}^r\}_{r\in\range13}$ lie entirely within $[\theta_i^s,\theta_i^{s+1}]$ or $[0,1)\setminus(\theta_s,\theta_{s+1})$, as desired. This concludes the proof.
\end{proof}

We finally conclude the section by proving Proposition~\ref{prop_at_most_2}.

\begin{proof}[Proof of Proposition~\ref{prop_at_most_2}]
    Assume by contradiction that $N_1\geq 3$ with positive probability. Since $(X_n)_{n\geq1}$ converges to $X$ almost surely, there exists $n\geq1$ such that
        \[\min_{o\in O}\P(N_1[Q_n(o)]\geq 3)>0.\]
    Since $\pend[Q_n(x)]$ is almost surely finite for each $x\in V$, there exists $m\geq n$ and $k\geq 1$ big enough so that setting
        \[T(x)\coloneqq \{N_1[Q_n(x)]\geq 3\}\cap\{\pend[Q_n(x)]\subset Q_m(x)\}\cap\{\#Q_m(x)\leq k\}\]
    for all $x\in V$, one has
        \[p_0\coloneqq\min_{o\in O}\P[T(o)]>0.\]
    Next, fix a non-empty finite subset $K\subset V$ and set $B(K, k)\coloneqq\{u\in V:d(u, K)\leq k\}$. Observe that by construction one has
        \begin{equation}
            \label{eq_trifurcation}
            T_n^m[B(K, k)]\geq\frac1k\sum_{x\in K}\1_{T(x)}.
        \end{equation}
    To see that, fix $x\in K$ and $\omega\in T(x)$. Then, $Q\coloneqq Q_m(x)$ is automatically included in $B(K, k)$ as it is connected, contains $x\in K$, and has size at most $k$. Also, $\pend[Q_n(x)]\subset C$, $N_1[Q_n(x)]\geq 3$, and $Q_n(x)\subset K$ by definition. Finally, the number of $y\in K$ that satisfies $Q_m(y)=Q$ is at most $\#Q\leq k$, which gives the desired conclusion. Now, applying Lemma~\ref{lemma_planar_burtonkeane} in \eqref{eq_trifurcation} gives that
        \[\E[N_1(B[K, k])]\geq\frac {p_0}k\#K.\]
    Since each infinite cluster of $\omega$ that has a vertex in $B(K, k)$ can not entirely be contained within the latter, which is bounded as $X$ has finite degrees, they must all contain an edge in $\partial B(K, k)$, and the previous display implies
        \[\#\partial B(K, k)\geq\frac {p_0}k\#K\]
    Since $\#\partial B(K, k)\leq D^k\#\partial K$ if $D<\infty$ denotes the maximal degree in $X$, then it comes
        \[\frac{\#\partial K}{\# K}\geq\frac{p_0k}{D^{k+1}}>0.\]
    Since this holds for all non-empty finite subsets $K\subset V$, it implies $\iota(X)>0$, which contradicts the fact that $X$ is amenable.
\end{proof}

\subsection{The planarity constraint $N_1=2\implies N_2<\infty$}

The goal of this subsection is to establish the following.

\begin{theorem}
    \label{thm_N1_is_2_implies_N2_finite}
    Assume $X$ is amenable and invariantly proper planar. Then $N_1=2\implies N_2<\infty$ almost surely.
\end{theorem}

Throughout, we assume that $X$ is amenable and we fix a locally finite embedding for which the group action extends to homeomorphisms of the plane. If $N_1\neq 2$ almost surely, the claim we aim to prove is trivial. Hence, up to conditioning on the invariant event $\{N_1=2\}$, we can assume without loss of generality that $N_1=2$ almost surely. Let $\D$ denote the collection of finite paths with minimal length connecting distinct one-ended connected components of $\omega$ in $X$, represented as subgraphs. Denote by $\Delta$ their random common length in edge count. Up to enlarging the probability space, consider $\omega'$ to be a Bernoulli bond percolation on $X$ independent from $\omega$, with arbitrary fixed parameter $p\in(0, 1)$, and define $\D_1\subset\D$ as the set of $S\in\D_0$ such that $S\subset\omega'$ and $\partial S\cap E(\omega')=\emptyset$. By construction, $\D_1$ consists of disjoint simple paths. Up to enlarging the probability space again, consider $(L_x)_{x\in V}$ to be i.i.d.\ random variables uniform in $[0,1]$, independent from $(\omega,\omega')$, and define
    \[\D_\alpha\coloneqq\{S\in\D_1:\forall x\in V(S),~L_x\leq\alpha\}\]
for all $\alpha\in(0,1)$. Finally, for each $\alpha\in(0,1]$, let $D_\alpha$ denote the graph obtained as the union of all the $S\in\D_\alpha$. We now establish a sequence of five lemmas.

\begin{lemma}
    \label{lemma_KinterDalpha}
    Almost surely, for all compact $K\subset\R^2$, $(D_\alpha)_{\R^2}\cap K=\emptyset$ for all $\alpha\in(0,1]$ small enough.
\end{lemma}

\begin{proof}
    Fix a realization of the full-probability event $\{\forall x\in V,~L_x>0\}$ and a compact $K\subset\R^2$. Since the embedding of $X$ in the plane is locally finite, the set $V_K\subset V$ of vertices that are adjacent to an edge whose segment intersects $K$ is finite. Set $\alpha_K\coloneqq\min\{L_x:x\in V_K\}>0$. Then, by definition, for all $\alpha\in(0,\alpha_K)$, $(D_\alpha)_{\R^2}\cap K=\emptyset$. This completes the proof.
\end{proof}

\begin{lemma}
    \label{lemma_D_alpha_infinite}
    Almost surely, $\D_\alpha$ is infinite for all $\alpha\in(0,1]$.
\end{lemma}

\begin{proof}
    First, observe that since $\Delta<\infty$ almost surely, conditionally on $\Delta$, $\D_\alpha$ is obtained by keeping each element of $\D_1$ independently with probability $\alpha^\Delta$ for each $\alpha\in(0,1)$, then it suffices to show that $\D_1$ is almost surely infinite. Set $V_\D\coloneqq\bigcup_{S\in\D}V(S)$. By construction, $V_\D$ is invariant and almost surely non-empty. Then, the Proposition~\ref{prop_invariance} gives that $\#V_\D=\infty$ almost surely. Then, conditionally on $\omega$, there exists almost surely an infinite collection $\D'\subset\D$ such that the sets $[E(S)\cup\partial_XV(S)]_{S\in\D'}$ are disjoint. Since, conditionally on $\omega$, the probability that $S\in\D_1$ is bounded away from $0$ for $S\in\D'$, one has almost surely infinitely many elements of $\D'$ belonging to $\D_1$. This concludes the proof.
\end{proof}

\begin{lemma}
    \label{lemma_D_alpha_one_ended}
    Almost surely, the graph $\omega_1\cup D_\alpha$ is one-ended for each $\alpha\in(0,1]$.
\end{lemma}

\begin{proof}
    Fix a realization of $(\omega,\omega')$ such that $N_1=2$ and $D_\alpha$ is infinite for each $\alpha\in(0,1]$. Lemma~\ref{lemma_D_alpha_infinite} ensures that it is enough to prove the claim on such a realization. Fix $\alpha\in(0,1]$ and a finite subset $K\subset V$. Let $C$ and $C'$ denote the two clusters of $\omega_1$. Then, as $C$ and $C'$ are one-ended, $C[V\setminus K]$ and $C'[V\setminus K]$ each consist of finitely many connected components, among which exactly one is infinite. Therefore, all but finitely many paths in $\D_\alpha$ are adjacent to both infinite connected components of $C[V\setminus K]$ and $C'[V\setminus K]$. This implies that $(\omega_1\cup D_\alpha)[V\setminus K]$ has only one infinite connected component, and concludes the proof.
\end{proof}

\begin{lemma}
    \label{lemma_component_paths}
    For convenience, denote $H_{\R^2}^-\coloneqq H_{\R^2}\setminus(\omega_1)_{\R^2}$ for all $H\subset X$. Almost surely, for each $\alpha\in(0,1]$ and face $U$ of $(\omega_1\cup D_\alpha)_{\R^2}$, one has the following.
    \begin{itemize}
        \item[\textnormal{(i)}] If $U$ is unbounded, then there exists $S\in\D_\alpha$ such that $S_{\R^2}^-\cap\partial U\neq\emptyset$.
        \item[\textnormal{(ii)}] If $\partial U$ intersects both $S_{\R^2}^-$ and $T_{\R^2}^-$ for distinct $S, T\in\D_\alpha$, then there exists $H\subset\omega_1$ such that $J\coloneqq(S\cup T\cup H)_{\R^2}$ forms a Jordan curve, and $U\subset\Int J$.
    \end{itemize}
\end{lemma}

\begin{proof}
    Fix a realization such that $N_1=2$ and $D_\alpha$ is infinite for each $\alpha\in(0,1]$. Lemma~\ref{lemma_D_alpha_infinite} ensures that it is enough to prove the claim on such a realization. Fix $\alpha\in(0,1]$ and a face $U$ of $(\omega_1\cup D_\alpha)_{\R^2}$. Let $C$ and $C'$ denote the two clusters of $\omega_1$.

    \emph{Proof of item (i).} Assume $U$ is unbounded. By Theorem~\ref{thm_face_boundary}, $\C_{\R^2}$ has at most one unbounded face. Since both $U$ and $C'_{\R^2}$ are unbounded, connected, and avoid $C_{\R^2}$, this implies that there exists a path $\pi:[0,1]\to\R^2\setminus C_{\R^2}$ with $\pi(0)\in U$ and $\pi(1)\in C'_{\R^2}$. Since $C_{\R^2}'$ is closed and disjoint from $U$, one can assume without loss of generality that $\pi(t)\notin C'_{\R^2}$ for all $t\in[0,1)$. Now, set $t_0\coloneqq\sup\{t>0:\pi(t)\in U\}$. By construction, if $t_0<1$, one must have $\pi(t_0)\in\partial U\subset(\omega_1\cup D_\alpha)_{\R^2}$ and $\pi(t_0)\notin (C\cup C')_{\R^2}$, hence $\pi(t_0)\in(D_\alpha)_{\R^2}^-\cap\partial U$, which directly gives the desired conclusion. One can then assume that $t_0=1$ and thus $\pi(1)\in C'_{\R^2}\cap \partial U$, i.e.\ $C'_{\R^2}\cap \partial U\neq\emptyset$. Symmetrically, one can assume that $C_{\R^2}\cap \partial U\neq\emptyset$. Since $\partial U$ is connected from Theorem~\ref{thm_face_boundary}, and the only paths connecting $C$ and $C'$ in $\omega_1\cup D_\alpha$ pass through all the vertices of an element in $\D_\alpha$, it follows that $\partial U$ intersects $S_{\R^2}'$ for some $S\in\D_1$. This shows item (i).

    \emph{Proof of item (ii).} Assume $\partial U$ intersects both $S_{\R^2}^-\cap\partial U\neq\emptyset$ and $T_{\R^2}^-\cap\partial U\neq\emptyset$ for distinct $S, T\in\D_\alpha$. Since $S$ and $T$ are finite paths with exactly one endpoint in $C$ and the other in $C'$, then there exists $P\subset C$ and $P'\subset C'$ such that $J\coloneqq(S\cup S'\cup P\cup P')_{\R^2}$ forms a Jordan curve. Since both $C$ and $C'$ are infinite, there also exist an bi-infinite path $Z\subset S\cup\omega_1$ containing $S$ such that $J\setminus Z_{\R^2}$ is connected. As the embedding is locally finite, $Z_{\R^2}\cup\{\infty\}$ is a Jordan curve in $\R^2\cup\{\infty\}$. As such, $\R^2\setminus Z_{\R^2}$ has two connected components, both unbounded, denoted $Q$ and $Q'$, with $J\subset\overline{Q}$. Since $Q'$ is unbounded, connected, and avoids $J$,
        \begin{equation}
            \label{eq_Q'subextJ}
            Q'\subset\Ext J.
        \end{equation}
    As $U$ avoids $Z_{\R^2}$ and $\overline U$ intersects $J\setminus Z_{\R^2}$, then $J\setminus Z_{\R^2}$ and $U$ lie within the same connected component of $\R^2\setminus Z_{\R^2}$, that is
        \begin{equation}
            \label{eq_UsubQ}
            U\subset Q.
        \end{equation}
    Now, fix $x\in S_{\R^2}^-\cap\partial U$. Then, $x$ belongs to $J$ and lie at positive distance from the symmetric difference $Z_{\R^2}\triangle J$, hence there exists an open neighborhood $W_0\subset\R^2$ of $x$ such that $W_0\setminus J=W_0\setminus Z_{\R^2}$. By the Sch\"onflies-Jordan there exists an homeomorphism $\Psi$ of $\R^2$ such that $\Psi(J)=\mathbb S^1$. Hence, there exists $\varepsilon\in(0,1)$ such that $W'\coloneqq\Psi(x)+\varepsilon\mathbb D\subset\Psi(W_0)$. One can check that $W'\setminus\mathbb S^1$ consists of two connected components. Now, set $W\coloneqq\Psi^{-1}(W')\subset W_0$. Then, by construction, $W\setminus J$ equals $W\setminus Z_{\R^2}$ and consists of two connected components. Identifying the latter, it comes $\{W\cap Q,W\cap Q'\}=\{W\cap\Int J,W\cap\Ext J\}$. Using \eqref{eq_Q'subextJ}, this gives $W\cap Q=W\cap\Int J$. Finally, since $x\in W\cap\partial J$ and $U\cap Q'=\emptyset$ from \eqref{eq_UsubQ}, it comes that $U$ intersects $\Int J$. As $U$ is connected and avoids $J$, this implies $U\subset\Int J$, as desired.
\end{proof}

\begin{lemma}
    \label{lemma_no_unbounded_component}
    Almost surely, for each $\alpha\in(0,1]$, $(\omega_1\cup D_\alpha)_{\R^2}$ has no unbounded face.
\end{lemma}

\begin{proof}
    Since $(\omega_1\cup D_\alpha)_{\R^2}\subset(\omega_1\cup D_{\alpha'})_{\R^2}$ for all $\alpha,\alpha'\in(0,1]$ with $\alpha<\alpha'$, it is enough to prove the claim for a single fixed arbitrary value of $\alpha$. Fix $\alpha\in(0,1]$. Let $A$ denote the set of vertices $x\in V$ that belong to a path $S\in\D_\alpha$ such that $S_{\R^2}^-\cap\partial U\neq\emptyset$ for some unbounded face $U$ of $(\omega_1\cup D_\alpha)_{\R^2}$. By Lemma~\ref{lemma_D_alpha_one_ended}, $\omega_1\cup D_\alpha$ is almost surely one-ended. Hence, $(\omega_1\cup D_\alpha)_{\R^2}$ has a.s.\ at most one unbounded face by Theorem~\ref{thm_face_boundary}. Additionally, Lemma~\ref{lemma_component_paths} gives that with probability one, the boundary of each unbounded face for $(\omega_1\cup D_\alpha)_{\R^2}$ intersects $S_{\R^2}^-$ at a unique $S\in\D_\alpha$. Together, this implies that almost surely, $\setminus(\omega_1\cup D_\alpha)_{\R^2}$ has an unbounded face if and only if $\#A=1$. Finally, since $\#A\in\{0,\infty\}$ almost surely from Proposition~\ref{prop_invariance}, one gets the result.
\end{proof}

Finally, we conclude the subsection by establishing Theorem~\ref{thm_N1_is_2_implies_N2_finite}.

\begin{proof}[Proof of Theorem~\ref{thm_N1_is_2_implies_N2_finite}]
    Let us show that $N_2\leq\Delta-1$ almost surely. Fix a realization on which all Lemmas~\ref{lemma_KinterDalpha}, \ref{lemma_component_paths}, \ref{lemma_no_unbounded_component} holds. Since those lemmas each hold almost surely, it is enough to prove the claim for such a realization. Note that, since the connected components of $\omega_1$ are one-ended by definition, $(\omega_1)_{\R^2}$ has at most one unbounded face by Theorem~\ref{thm_face_boundary}. Let $\mathcal K\subset\C_2$ be finite and non-empty. Since each $C\in\mathcal K$ is infinite and thus $C_{\R^2}$ is unbounded as the embedding is locally finite, the sets $(C_{\R^2})_{C\in\mathcal K}$ all lie within the unique face of $(\omega_1)_{\R^2}$. Hence, considering paths avoiding $(\omega_1)_{\R^2}$ joining the corresponding sets, there exists a connected compact $K\subset\R^2\setminus(\omega_1)_{\R^2}$ such that
        \[C_{\R^2}\cap K\neq\emptyset\]
    for each $C\in\mathcal K$. Using Lemma~\ref{lemma_KinterDalpha}, there also exists $\alpha\in(0,1]$ small enough so that
        \[K\cap(D_\alpha)_{\R^2}=\emptyset.\]
    Then, $K$ is connected and avoids $(\omega_1\cup D_\alpha)_{\R^2}$, hence $K\subset U$ for face $U$ of $(\omega_1\cup D_\alpha)_{\R^2}$. Using Lemma~\ref{lemma_no_unbounded_component}, $U$ is bounded. First, observe that $\partial U$ intersects at most two $S_{\R^2}^-$ with $S\in\D_\alpha$. Let us distinguish two cases. For the first one, assume that $\partial U$ intersects at most one $S_{\R^2}^-$ with $S\in\D_\alpha$. This imply
        \[\#[(V\setminus V(\omega_1)\cap\partial U]\leq\Delta-1\leq2(\Delta-1).\]
    One can check that for each $C\in\mathcal K$, using that $C_{\R^2}$ intersects $U$, then it contains at least two vertices in $[V\setminus V(\omega_1)]\cap\partial U$. Since the graphs $\mathcal K\cup\{\omega_1\}$ are disjoint, then it comes that $\#\mathcal K\leq\Delta-1$. Now, consider the other case in which $\partial U$ intersects $S_{\R^2}^-$ and $T_{\R^2}^-$ for two distinct elements $S, T\in\D_\alpha$, and applying Lemma~\ref{lemma_component_paths} gives the existence of a cycle $J\subset X$ with $\#[V(J)\setminus V(\omega_1)]\leq 2(\Delta-1)$ such that $U\subset\Int J_{\R^2}$. Analogously to the previous case, one then obtains that $\#\mathcal K\leq\Delta-1$, as desired. Since $\Delta<\infty$ almost surely, the proof is complete.
\end{proof}

We have now established all the constraints of the planar classification in the amenable case.

\subsection{Examples}

In this section, we construct examples realizing all admissible end structures in the amenable case for Proposition~\ref{prop_classif_non_planar} and Theorem~\ref{thm_planar_classif}. Throughout, $d\geq2$ is fixed, $X$ is the $d$-dimensional lattice, and $G$ is the group of translation in $\Z^d$. We begin by constructing a particular hyperfinite decomposition of $X$. To that end, consider a sequence $(B_k)_{k\geq0}$ of i.i.d.\ uniform random variables in $\{0,1\}^d$. For each $n\geq0$, set $S_n\coloneqq\sum_{k=0}^{n-1}B_k2^k$ and define 
    \[X_n\coloneqq\bigcup_{o\in O_n}X(o+\range{0}{2^n-1}^d)\quad\text{where}\quad O_n\coloneqq S_n+2^n\Z^d.\]
In words, $X_n$ consists of disjoint blocks of side length $2^n$ spanning $X$, with a shift chosen according to $S_n$. Let $(e_i)_{i\in\range1d}$ denotes the canonical basis of $\R^d$. We have the following.

\begin{proposition}
    \label{prop_lattice_hierarchy}
    The sequence $(X_n)_{n\geq0}$ is non-decreasing, converges almost surely to $X$, and for each $n\geq0$, $X_n$ has no infinite components. Further, $(O_n)_{n\geq0}$ and thus $(X_n)_{n\geq0}$ are invariant.
\end{proposition}

\begin{proof}
    That the sequence is non-decreasing and $X_n$ has no infinite cluster for each $n\geq0$ follows by construction. Let us show that $(O_n)_{n\geq0}$ is invariant. To that end, fix $m\geq 0$ and observe that for each $n\in\range{1}{m}$, one has $O_m=S_n+\sum_{k=n}^{m-1}B_k2^k+2^m\Z^d$ so that, since $\sum_{k=n}^{m-1}B_k2^k+2^m\Z^d\subset 2^n\Z^d$, $O_n=O_m+2^n\Z^d$.
    This shows that $(O_n)_{1\leq n\leq m}$ is entirely determined by $O_m$. Therefore, since finite-dimensional marginals characterize the law, in order to show $(O_n)_{n\geq0}$ is invariant, it suffices to check that $x+O_m$ and $O_m$ are identically distributed for any $x\in\Z^d$ and $m\geq0$. Let $m\geq0$ and $x\in\Z^d$. Since $(B_k)_{1\leq k\leq m}$ are i.i.d.\ and uniform in $\{0,1\}^d$, $S_m$ is uniform in $\range{0}{2^m-1}^d$ and thus $O_m$ is a uniformly distributed random class modulo $2^m\Z^d$. As $z\mapsto x+z$ induces a bijection from $\Z^d/2^m\Z^d$ to itself, $x+O_m$ also has a uniform law and is in particular distributed as $O_m$. This proves $(O_n)_{n\geq0}$ is invariant. It remains to check that $(X_n)_{n\geq0}$ converges almost surely to the whole lattice $X$. Since the sequence $(X_n)_{n\geq0}$ is invariant and non-decreasing, it suffices to show that for each $i\in\range{1}{d}$, $\lim_{n\to\infty}\P[(0,e_i)\in E(X_n)]=1$. Let $i\in\range{1}{d}$ and $n\geq0$. One can check that by construction, $(0,e_i)\notin E(X_n)\iff S_n\cdot e_i=1$. Therefore, since $S_n$ is uniform in $\range{0}{2^n-1}^d$, one deduces that $\P[(0,e_i)\notin E(X_n)]=\P[S_n\cdot e_i=1]=2^{-n}\to 0$ as $n\to\infty$. This completes the proof.
\end{proof}

\subsubsection*{The non-planar case}

We now aim to show the following proposition, which ensures all possibilities allowed by Proposition~\ref{prop_classif_non_planar} in the amenable case are realized within the $d$-dimensional lattice for any fixed $d\geq3$.

\begin{proposition}
    \label{prop_example_amenable_non_planar}
    For all $d\geq3$ and $(n_1, n_2)\in(\Z_+\cup\{\infty\})^2$, there exists an invariant percolation $\omega$ on the $d$-dimensional lattice such that $(N_1,N_2)=(n_1, n_2)$ almost surely.    
\end{proposition}

To that end, we fix $d\geq3$ and develop a construction that essentially ensures one can combine countably many independent invariant subgraphs of $X$ as distinct components of a single invariant percolation of $X$. Note that this flexibility is not available in dimension $2$, which illustrates how the non-planar case is substantially more flexible. We begin by introducing some notation. For each $k\geq1$, define
    \[Z_k\coloneqq X[\{x\in\Z^d:\exists (i,\ell)\in\range{1}{d}\times\Z,~x+\ell e_i\in k\Z^d\}].\]
In words, $Z_k$ is the graph obtained by the union of all paths of length $k$ joining vertices in $k\Z^d$, or equivalently the $k$-subdivision of the lattice realized as one of its subgraphs. If $H\subset X$ and $k\geq2$, set
    \[f_k(H)\coloneqq Z_k\left[kV(H)\cup\bigcup_{\{u, v\}\in\edge(Z)}([ku, kv]\cap\Z^d)\right].\]
In words, $f_k(H)$ is the the $k$-subdivision of $H$, realized as a subgraph of $Z_k$. As such, one can check that $f_k(H)$ and $H$ possess the same end structures. The following proposition formalizes that, up to some transformation preserving end structures, one can combine countably many independent invariant subgraphs of $X$ as distinct components of a single invariant percolation.

\begin{proposition}
    \label{prop_combining_percolation}
    Let $(H_n)_{n\geq1}$ be a sequence of independent invariant random subgraphs of $X$. Assume that $(H_n)_{n\geq1}$ and $(B_n)_{n\geq0}$ are independent. Then, setting $\sigma\coloneqq\sum_{i=1}^de_i$,
        \[(H_n')_{n\geq1}\coloneqq[S_n+2^{n-1}\sigma+f_{2^n}(H_n)]_{n\geq1}\]
    forms an invariant sequence of disjoint graphs. In particular, the percolation $H\coloneqq\bigcup_{n\geq0}H_n'$ is invariant, and its end structure is the sum of those for the $(H_n)_{n\geq1}$.
\end{proposition}

\begin{proof}
    First, observe that if $x\in\Z^d$, $k\geq2$, and $H\subset X$, then $f_k(x+H)=kx+f_k(H)$. Therefore, since $(H_n)_{n\geq 1}$ consists of independent invariant random graphs, for every deterministic sequence $(x_n)_{n\geq1}$ of points in $\Z^d$, the law of
        \[[x_n+f_{2^n}(H_n)]_{n\geq1}\]
    is entirely determined by $(x_n+2^n\Z^d)_{n\geq0}$. Hence, as
        \[(S_n+2^{n-1}\sigma+2^n\Z^d)_{n\geq1}=(O_n+\sigma2^{n-1})_{n\geq1}\]
    is invariant from Proposition~\ref{prop_lattice_hierarchy}, and $(H_n)_{n\geq 1}$ is independent from
    $(S_n+2^{n-1}\sigma+2^n\Z^d)_{n\geq1}$, this proves that $(H_n')_{n\geq1}$ is invariant. It remains to check that the graphs $(H_n')_{n\geq0}$ are disjoint. Let $m>n\geq 1$, $x\in V(H_n')$ and $x'\in V(H_m')$. As $H_n'$ and $H_m'$ are respectively subgraphs of $S_n+2^{n-1}\sigma+\Z_{2^n}^d$ and $S_m+2^{m-1}\sigma+\Z_{2^m}^d$, then by definition there exists $x_0,x_0'\in\Z^d$, $\ell,\ell'\in\Z$ and $i,i'\in\range{1}{d}$ such that $x=S_n+2^{n-1}\sigma+2^nx_0+\ell e_i$ and $x'=S_m+2^{m-1}\sigma+2^mx_0'+\ell' e_{i'}$. Since $d\geq 3$, there exists $j\in\range{1}{d}\setminus\{i, i'\}$ and one can write
        \begin{equation*}
            \begin{split}
                (x-x')\cdot e_j&=S_n-S_m+(2^{n-1}-2^{m-1})\sigma\cdot e_j+2^n x_0-2^m x_0'+\ell e_i\cdot e_j-\ell' e_{i'}\cdot e_j\\
                &=-\left(\sum_{k=n}^{m-1}B_k2^k\right)+2^{n-1}-2^{m-1}+2^nx_0-2^mx_0'\\
                &\in2^{n-1}+2^n\Z.
            \end{split}
        \end{equation*}
    Since $0\notin 2^{n-1}+2^n\Z$, this shows that $x\neq x'$. The graphs $H_n'$ and $H_m'$ are thus disjoint. This completes the proof.
\end{proof}

Using this result, we now prove Proposition~\ref{prop_example_amenable_non_planar}.

\begin{proof}[Proof of Proposition~\ref{prop_example_amenable_non_planar}]
    The existence of single random invariant trees in $\Z^d$ for $d\geq3$ with one and two ends a.s.\ is given by~\cite{existence_single_one_ended} and~\cite{existence_single_two_ended}. Hence, combining independent copies of these examples and the empty graph using Proposition~\ref{prop_combining_percolation} establishes the result.
\end{proof}

\subsubsection*{The planar case}

We now address the planar case by focusing on proving the following. As will be recalled, the construction of the other cases is classical.

\begin{theorem}
    \label{thm_example_1_infty}
    There exists an invariant percolation of the $2$-dimensional lattice for which $(N_1, N_2)=(1,\infty)$ almost surely.
\end{theorem}

Together with examples obtained in the author's previous work, this will show that all admissible end structures in the amenable case of Theorem~\ref{thm_planar_classif} are realized within the $2$-dimensional lattice. Our construction builds on a graph that we call the U-tree, defined below. We mention that the generalizations of this graph in any dimension have previously been used as examples in \cite{nearest_neighbor_graphs}. Throughout, we assume $d=2$. For all $n\geq 1$, define $\amalg_n$ as the graph induced by the set of edges
    \[E(\amalg_n)\coloneqq\bigcup_{i=0}^{2^{n-1}-1}\{ie_1+\bar e_1, ie_2+\bar e_2,2^{n-1}e_1+ie_2+\bar e_2\},\]
where $\bar e_i\coloneqq\{0,e_i\}$ for each $i\in\{1,2\}$. In words, for each $n\geq1$, $\amalg_n$ is a square U-shaped graph of side length $2^{n-1}$ with bottom left corner at $0$. We then define the U-tree as
    \[T\coloneqq\bigcup_{n\geq1}\bigcup_{o\in O_n}(o+\amalg_n).\]
By construction, $T$ is invariant. In what follows, we will need to consider an orientation on the edges of $X$. To that end, each edge $\{u, v\}\in E$ will be associated to $(u, v)$ with $(v-u)\cdot\sigma<0$. In words, we consider the left-down orientation of the edges in the lattice. For any $H\subset X$, we will then denote by $\vec H$ the oriented version of $H$ obtained via the association just described. The following proposition provides the main useful properties of $T$, and in particular justifies the nomenclature.

\begin{proposition}
    \label{prop_u_tree}
    The graph $\vec T$ is almost surely an out-degree $1$ tree with one end spanning $X$. Moreover, $T^*\coloneqq-\frac12\sigma-T$ is dual to $T$ in the sense that for all edges $\{u, v\}\in E$ and $\{u', v'\}\in\frac12\sigma+E$ such that $[u,v]\cap[u', v']\neq\emptyset$, exactly one of the assertions $\{u,v\}\in E(T)$ and $\{u',v'\}\in E(T^*)$ holds.
\end{proposition}

\begin{figure}[h]
    \centering
    \includegraphics[width=0.3\linewidth]{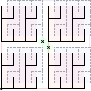}
    \caption{Illustration behind the proof of Proposition~\ref{prop_u_tree}. Here, $n=2$. The dot represent $S_{n+1}$. The graphs $T_n$ and $-\frac12\sigma-T_n$ are drawn with solid black and dashed gray lines, respectively. Thinner red and blue segments represent edges that are added to $T_n$ and $-T_n-\frac12\sigma$ to obtain $T_{n+1}$ and $-T_{n+1}-\frac12\sigma$, respectively. The two crosses represent the only locations modulo $2^{n+1}\Z^2$ that must be checked to ensure duality is preserved.}
    \label{fig_u_tree_induction}
\end{figure}

\begin{proof}
    For each $n\geq0$, set
        \[T_n\coloneqq\bigcup_{k=1}^n\bigcup_{o\in O_k}(o+\amalg_{2^{k-1}})\]
    Then, $T$ is the non-decreasing limit of the sequence $(T_n)_{n\geq0}$. The following arguments are illustrated in Figure~\ref{fig_u_tree_induction}. First, one can check by induction that for all $n\geq0$, $T_n$ is a spanning forest of $X_n$ having the same equivalence class of connected vertices. Since $(X_n)_{n\geq1}$ converges almost surely to $X$ by Proposition~\ref{prop_lattice_hierarchy}, this implies $T$ is a.s.\ a tree spanning the lattice. Second, one can check by induction that for each $n\geq0$, all vertices of $\Z^2\setminus O_n$ and $O_n$ have out-degree $1$ and $0$ in $\vec T_n$, respectively. Since $\P(o\in O_n)=\frac{1}{2^{2n}}\to0$ when $n\to\infty$ for any $x\in\Z^2$ as $O_n$ is a uniformly distributed random class modulo $2^n\Z^2$ from Proposition~\ref{prop_lattice_hierarchy}, this implies that $\vec T$ is almost surely out-degree $1$. Third, one can check by induction over $n\geq 0$ that $T_n$ and $-T_n-\frac12\sigma$ are dual in $X_n$, i.e., for all edges $\{u, v\}\in E(X_n)$ and $\{u', v'\}\in\frac12\sigma+E(X_n)$ satisfying $[u,v]\cap[u', v']\neq\emptyset$, exactly one of the assertions $\{u,v\}\in E(T_n)$ and $\{u',v'\}\in E(-\frac12\sigma-T_n)$ holds. Since $(X_n)_{n\geq0}$ converges almost surely to the lattice by Proposition~\ref{prop_lattice_hierarchy}, taking the non-increasing limit of both $(-\frac12\sigma-T_n)_{n\geq0}$ and $(T_n)_{n\geq0}$, this shows that $T$ and $T^*$ are a.s.\ dual in the desired sense. It remains to prove that $T$ is a.s.\ one-ended. Assume by contradiction that this is not the case. Then, using Proposition~\ref{prop_at_most_2}, with positive probability $T$ must be a two-ended tree so that there exists a unique subgraph $Z\subset T$ isomorphic to $\Z$. As $\vec T$ is out-degree one with all its edges pointing left or down, such $Z$ must intersect the anti-diagonal $\{(t, -t):t\in\Z\}$ at a unique point $(t_Z, -t_Z)$ with $t_Z\in\Z$. But then, conditionally on $T$ having two ends, $t_Z$ must be a uniform random variable in $\Z$ by invariance of $T$. This is absurd and concludes the proof.
\end{proof}

Now, the idea is as follows. First, observe that it is enough to construct random subgraphs $\omega_1$ and $\omega_2$ of $X$ and $\frac12\sigma+X$ lattices, respectively, such that $(\omega_1,\omega_2)$ is invariant with respect to translation of $\Z^2$, $(\omega_1)_{\R^2}\cap(\omega_2)_{\R^2}=\emptyset$ with the canonical joint embedding of $X$ and $\frac12\sigma+X$, and almost surely, $\omega_1$ is a single one-ended tree while $\omega_2$ consists of infinitely many disjoint bi-infinite paths, i.e., graphs isomorphic to $\Z$. Indeed, by $2$-subdividing edges, scaling the resulting graph by a factor of $2$, and enlarging the probability space to add an independent uniform shift in ${0,1}^2$, one obtains the desired example. Second, if we consider $T$ and $T^*$ as the starting point to construct $(\omega_1,\omega_2)$, then Proposition~\ref{prop_u_tree} ensures that, almost surely, both are one-ended trees with $T_{\R^*}\cap T^*_{\R^2}=\emptyset$. However, there is no room within $T$ to construct infinitely many disjoint bi-infinite paths. To address this, we aim to suitably shrink $T^*$ while preserving its one-ended tree structure, thereby creating space to enlarge $T$. This first step is achieved by the following lemmas. Note that, for convenience, we will work with $(-\frac12\sigma+T, -\frac12\sigma+T^*)=(-\frac12\sigma+T,-T)$ rather than $(T,T^*)$.

\begin{lemma}
    \label{lemma_r1}
    Let $r:\Z_{\geq1}\to\Z$ be a non-decreasing function. Then, the set
        \[R_r\coloneqq\bigcup_{n\geq1}(X_n+V[\amalg_n]+\range{0}{r(n)-1}^2)\]
    is almost surely connected in the lattice (i.e.\ $X[R_r]$ is connected). Further, provided $\P(0\notin R_r)>0$ and $r(n)<2^{n-1}$ for each $n\geq1$, the subgraph $T_r^*\coloneqq -T[\Z^2\setminus R_r]$ is almost surely a one-ended tree.
\end{lemma}

\begin{proof}
    Set $n_0\coloneqq\inf\{n\geq1:r(n)>0\}$. If $n_0=\infty$, the result is trivial. Assume from now on that $n_0<\infty$. For each $n\geq n_0$, set
        \[W_n\coloneqq\bigcup_{k=1}^n(X_k+V[\amalg_k]+\range{0}{r(k)-1}^2).\]
    By construction, $R_r$ is the non-decreasing limit of $(W_n)_{n\geq n_0}$. One can check by induction that for each $n\geq n_0$, $W_n\cap V(C)$ is connected in the lattice for every connected component $C$ of $W_n$. Since the non-decreasing sequence $(W_n)_{n\geq0}$ almost surely converges to the full lattice from Proposition~\ref{prop_lattice_hierarchy}, one deduces that $R_r$ is a.s.\ connected in $\Z^2$. Now assume that $\P(0\notin R_r)>0$ and $r(n)<2^{n-1}$ for all $n\geq1$. Let us first show that this implies $V(T_r^*)=\Z^2\setminus R_r\neq\emptyset$ almost surely. To that end, observe that for each $k\geq1$,
        \begin{equation*}
            \begin{split}
                V(T_r^*)\neq\emptyset&\iff -S_k+V(T_r^*)\neq\emptyset\\
                &\iff\Z^2\setminus\bigcup_{n\geq1}(-S_k+O_n+V[\amalg_n]+\range{0}{r(n)-1}^2)\neq\emptyset.
            \end{split}
        \end{equation*}
    Since for each $n\geq1$, $-S_k+O_n=S_n-S_k+2^n\Z^2=\sum_{i=k+1}^{n-1}B_i2^i+2^n\Z^2$, this shows that the event $\{V(T_r^*)\neq\emptyset\}$ belongs to the sigma-algebra generated by the $(B_n)_{n\geq k+1}$. Since $k$ was arbitrary, $\{V(T_r^*)\neq\emptyset\}$ is a tail event for the sequence of independent random variables $(B_n)_{n\geq0}$, which implies $\P[V(T_r^*)\neq\emptyset]\in\{0,1\}$. As $\P[V(T_r^*)\neq\emptyset]\geq\P(0\notin R_r)>0$, one has $V(T_r^*)\neq\emptyset$ almost surely.
    
    It remains to prove that $T_r^*$ is one-ended with probability one. Since $-\vec T$ is a.s.\ an out-degree one tree with one end by Proposition~\ref{prop_u_tree}, it suffices to show that for all $x\in R_r$ and $i\in\{1,2\}$, either $x-e_i\in R_r$ or $(x-e_i, x)\notin E(-\vec T)$. Indeed, this guarantees that for any vertex $v$ of $T_r^*$, the unique infinite oriented path starting from $v\notin R_r$ in $-\vec T$ is entirely contained in $\Z^2\setminus R_r$, and consequently, since the latter is almost surely non-empty, $-\vec T[\Z^2\setminus R_r]$ inherits the one-ended tree structure of $-\vec T$ with probability one. Let $x\in R_r$, $i\in\range{1}{2}$ and assume $x-e_i\notin R_r$. One can check that, by definition, this means there exists $n\geq1$, $x_0\in O_{n-1}$, $\ell\in\range{0}{2^{n-1}+r(n)-1}$ and $\delta\in\{0,1\}$ such that
        \[x=x_0+\delta 2^{n-1}e_i+\ell e_i'\quad\text{where}\quad e_i'\coloneqq\sigma-e_i.\]
    By duality given in Proposition~\ref{prop_u_tree}, in order to check that $(x-e_i, x)\notin E(-\vec T)$, it suffices to prove that $(x+e_i', x)\in E(T)$. Since $r(n)<2^{n-1}$, then $\ell<2^n-1=\sum_{k=0}^{n-1}2^k$ and there exists $k_0\in\range{1}{n-1}$ such that
        \[\ell\geq\ell_0\coloneqq\sum_{k=k_0}^{n-1}2^i\quad\text{while}\quad\ell-\ell_0<2^{k_0-1}.\]
    Then, since $x_0\in O_{n-1}\subset O_{k_0}$, $\delta 2^{n-1}e_i\in O_{k_0}$ and $\ell_0\in 2^{k_0}\Z$, then $x_1\coloneqq x_0+\delta 2^{n-1}e_i+\ell_0 e_i'\in O_{k_0}$. Additionally, $\ell-\ell_0\in\range{0}{2^{k_0-1}-1}$ implies
        \[\{x+e_i', x\}=\{x_1+[\ell-\ell_0+1]e_i',x_1+[\ell-\ell_0]e_i')\}\in x_1+ E(\amalg_{k_0}).\]
    Together, this shows $(x+e_i', x)\in E(\vec T)$ and completes the proof.
\end{proof}

\begin{lemma}
    \label{lemma_r2}
    There exists a non-decreasing function $r:\Z_+^*\to\Z_+$ with $\lim_{n\to\infty}r(n)=\infty$ and $r(n)<2^{n-1}$ for each $n\geq0$ such that $\P(0\notin R_r)>0$.
\end{lemma}

\begin{proof}
    For any function $r$, using a union bound, one can write
        \begin{equation}
            \label{eq_density_bound}
            \P(0\in R_r)\leq\sum_{n\geq1}a_k\quad\text{where}\quad a_k\coloneqq\P(0\in O_n+V[\amalg_n]+\range{0}{r(n)-1}^2)
        \end{equation}
    for all $n\geq 1$. Now, if $n\geq1$ is fixed and $r(n)<2^{n-1}$, then $V[\amalg_k]+\range{0}{r(n)-1}^2\subset\range{0}{2^n-1}^2$ and one can write
        \begin{equation*}
            \begin{split}
                a_n=\P(-O_n\cap[V(\amalg_n)+\range{0}{r(n)-1}^2]\neq\emptyset)
                &=\frac{\#(V[\amalg_n]+\range{0}{r(n)-1}^2)}{2^{2n}}\\
                &\leq\frac{\#V(\amalg_n)\#(\range{0}{r(n)-1}^2)}{2^{2n}}\\
                &=\frac{(3\cdot2^{n-1}+1)[r(n)]^2}{2^{2n}},
            \end{split}
        \end{equation*}
    where the first equalities uses that $O_n$ is a uniformly distributed random class modulo $2^n\Z^2$ for each $n\geq1$ from Proposition~\ref{prop_lattice_hierarchy}. Injecting in~\eqref{eq_density_bound}, one deduces that there exists $r:\Z_+^*\to\Z_+$ non-decreasing, such that $\lim_{n\to\infty}r(n)=\infty$, $r(n)<2^{n-1}$ for all $n\geq1$, and $\P(0\in R_r)<1$, as desired.
\end{proof}

For now on, we fix the function $r$ given in Lemma~\ref{lemma_r2}, and consider $\omega_1=T_r^*$, which is almost surely a one-ended tree in $X$ by Lemma~\ref{lemma_r1}. Since $T_r^*$ is a shrunk version of $-T$, we can now hope that there is enough room in the dual space to construct infinitely many disjoint bi-infinite paths. This is what we achieve in the remainder of this section, by defining an appropriate height function, considering its level lines, and showing they indeed satisfy the sought properties.

For any point $x\in\Z^2$ and non-empty subset $A\subset\Z^2$, let $d(x,A)\coloneqq\inf_{y\in A}\|x-y\|_\infty$. For all $n\geq1$, set
    \[h_n:x\in\Z^2\mapsto\sup_{x_0\in O_n}d[x-x_0,\Z^2\setminus (V[\amalg_n]+\range{0}{r(n)-1})^2].\]
We then define the height function
    \[h\coloneqq\sup_{n\geq1}h_n.\]
By construction, for all $x\in\Z^2$, $h(x)>0\iff x\in R_r$. Observe that for any non-empty $A\subset\Z^2$, the map $x\mapsto d(x,A)$ is $1$-Lipchitz for the $\ell^\infty$ norm. Therefore, since $h^{-1}(\{0\})=V(T_r^*)\neq\emptyset$ with probability one, $h$ is almost surely a $1$-Lipchitz function from $\Z^2$ to $\Z_+$ as non-trivial point-wise supremum of the $(h_n)_{n\geq0}$. Now, in order to properly define the level lines of $h$, we introduce the notion of contour below.

\begin{definition}[Contour]
    Let $A\subset\Z^2$. The contour $\Cont A\subset\frac12\sigma+X$ is defined as the graph induced by the set of edges $\{u, v\}\in \frac12\sigma+E$ such that there exists $(x, y)\in A\times(\Z^2\setminus A)$ with $\{x, y\}\in E$ and $[x,y]\cap[u, v]\neq\emptyset$.
\end{definition}

\begin{figure}[h]
    \label{fig_u_tree}
    \centering
    \includegraphics[width=0.4\linewidth]{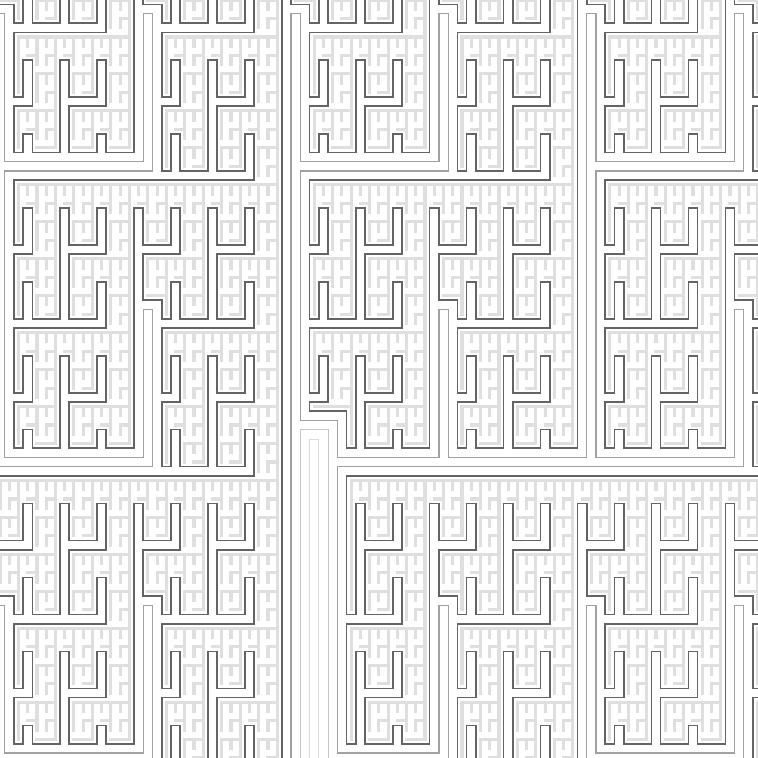}
    \caption{Illustration of $\omega_1$ and $\omega_2$. The edges of $\omega_1=T_r^*$ are shown in the thickest gray lines. The remaining edges show the contour lines $C_\ell$ for $\ell\geq1$ of $h$. The darkest lines correspond to $C_1$, and each $C_\ell$ becomes brighter as $\ell\geq 1$ increases.}
\end{figure}

The level lines of $h$ are then defined as the graphs $(C_\ell)_{\ell\geq1}\coloneqq[\Cont \,h^{-1}([\ell,\infty])]_{\ell\geq1}$. Almost surely, the $(C_\ell)_{\ell\geq0}$ are disjoint because $h$ is $1$-Lipchitz. Indeed, if $h$ is $1$-Lipchitz, $\ell\geq1$ and $\{x,y\}\in E$ satisfy $h(x)<\ell$ while $h(y)\geq\ell$, then we must have $h(x)=\ell-1$ and $h(y)=\ell$. Consequently, if $\ell'\geq1$ is different from $\ell$, the edge $\{x, y\}$ can not satisfy both $x\notin h^{-1}([\ell',\infty])$ and $y\in h^{-1}([\ell',\infty])$. By definition this implies the $(C_\ell)_{\ell\geq0}$ are almost surely disjoint. Furthermore, since by construction for any $\{x,y\}\in E(T_r^*)$, $h(x)=h(y)=0$, then for all $\ell\geq1$, $(C_\ell)_{\R^2}\cap \omega_1=(C_\ell)_{\R^2}\cap (T_r^*)_{\R^2}=\emptyset$. Hence, considering $\omega_2\coloneqq\bigcup_{\ell\geq1}C_\ell$, it remains to check that $C_\ell$ is isomorphic to $\Z$ for all $\ell\geq1$. An illustration of $\omega_1$ and $\omega_2$ is provided on Figure~\ref{fig_u_tree}.

The following proposition provides a sufficient condition to verify in order to ensure a contour is a bi-infinite line. It can be seen as some form of a discrete converse for the Jordan curve theorem.

\begin{proposition}
    \label{prop_jordan_converse}
    Let $A\subset\Z^2$. If both $A$ and $\Z^2\setminus A$ are connected in the lattice, then $\Cont A$ is a $2$-regular connected graph. Further, if both $A$ and $\Z^2\setminus A$ are infinite, then $\Cont A$ is isomorphic to $\Z$.
\end{proposition}

\begin{proof}
    Let us first show that $\Cont A$ is $2$-regular. Consider a vertex $v\in\frac12\sigma+\Z^2$ of $\Cont A$. Set $x\coloneqq v-\frac12\sigma$ so that $v=\frac12\sigma+x$. By definition of $v$ being a vertex of $\Cont A$, the set $\{x, x+(1, 0), x+(0, 1), x+(1, 1)\}$ contains both points of $A$ and $\Z^2\setminus A$. One can check that $v$ has degree different from two if and only if one diagonal pair, $\{x,x+(1,1)\}$ or $\{x+(1,0),x+(0,1)\}$, lies entirely in $A$ while the other is contained in $\Z^2\setminus A$. Assume by contradiction that $v$ has a degree different than two. Then, up to considering $A\setminus \Z^2$ instead of $A$, on can assume without loss of generality that $\{x,x+(1,1)\}\subset A$ and $\{x+(1,0),x+(0,1)\}\subset \Z^2\setminus A$. Since $\{x,x+(1,1)\}\subset A$ and $A$ is connected, there exists a continuous simple path $\gamma\subset(X[A])_{\R^2}$ between $x$ to $x+(1,1)$, and $J\coloneqq\gamma\cup[x, x+(1,1)]$ forms a Jordan curve avoiding $(X[\Z^2\setminus A])_{\R^2}$. Considering $J$ locally around $v$, one can check that $x+(0,1)$ and $x+(1, 0)$ must lie in different connected components of $\R^2\setminus J$. This is absurd since $\{x+(1,0), x+(0, 1)\}$ is contained in $(X[\Z^2\setminus A])_{\R^2}$, which is connected and hence lie either within $\Int J$ or $\Ext J$. This shows that $\Cont A$ is $2$-regular.

    Let us now check that $\Cont A$ is connected. Fix two edges $\{u_1, u_1'\}$ and $\{u_2,u_2'\}$ of $\Cont A$. By definition, for each $i\in\{1,2\}$, there exists vertices $v_i\in A$ and $v_i'\in\Z^2\setminus A$ such that $\{v_i,v_i'\}$ is the unique edge of $X$ whose associated line segment intersects $[u_i, u_i']$. Since $X[A]$ is connected, there exists a continuous simple path $\gamma\subset(X[A])_{\R^2}$ between $v_1$ and $v_2$. Similarly, there exists a continuous simple path $\gamma'\subset(X[\Z^2\setminus A])_{\R^2}$ between $v_1'$ and $v_2'$. Then, $J\coloneqq\gamma\cup[v_1, v_1']\cup\gamma'\cup[v_2,v_2']$ forms a Jordan curve whose only intersections with the line segments associated with edges of $\Cont A$ are those corresponding to $\{u_1,u_1'\}$ and $\{u_2,u_2'\}$. Considering $J$ locally around $\frac12(u_1+u_1')$, one can check that $u_1$ and $u_1'$ lie in different connected components of $\R^2\setminus J$. Up to switching $u_1$ and $u_1'$, one can assume without loss of generality that $u_1\in\Ext J$ and $u_1'\in\Int J$. Since $\Int J$ is bounded, it contains only finitely many vertices of the $2$-regular graph $\Cont A$, hence the unique path in $\Cont A$ that starts by entering $\Int J$ along $\{u_1,u_1'\}$ and never immediately retraces an edge must eventually exit $\Int J$ through $\{u_2,u_2'\}$. This shows that $\Cont A$ is connected.

    Finally, assume that both $A$ and $\Z^2\setminus A$ are infinite. Let us show that $\Cont A$ is isomorphic to $\Z$. Since $\Cont A$ is $2$-regular and connected, it suffices to check that $\Cont A$ is infinite. Fix $x\in A$ and $y\in \Z^2\setminus A$. Considering any path connecting $x$ to $y$ in $X$, there exists $(x',y')\in A\times(\Z^2\setminus A)$ such that $\{x', y'\}\in E$. This implies that $\Cont A$ is non-empty. Assume by contradiction that $\Cont A$ is finite. Then, it is a cycle, and $J\coloneqq(\Cont A)_{\R^2}$ is a Jordan curve. Considering $J$ locally around its intersection with $[x', y']$, one gets that either $x'$ or $y'$ belongs to $\Int J$. Since both $(X[A])_{\R^2}$ and $(X[\Z^2\setminus A])_{\R^2}$ are connected and avoid $J$, this implies either $x'\in(X[A])_{\R^2}\subset\Int J$ or $y'\in(X[\Z^2\setminus A])_{\R^2}\subset\Int J$. Since $\Int J$ is bounded, this yields that either $A$ or $\Z^2\setminus A$ is bounded, which is absurd since they are both infinite.
\end{proof}

Using the previous proposition, we finally prove Theorem~\ref{thm_example_1_infty} by establishing that each $C_\ell$ for $\ell\geq 1$ is almost surely isomorphic to $\Z$.

\begin{proof}[Proof of Theorem~\ref{thm_example_1_infty}]
    As discussed above, it remains to check that for all $\ell\geq 1$, $C_\ell$ is a.s.\ isomorphic to $\Z$. Let $\ell\geq 1$ and set $A_\ell\coloneqq h^{-1}([\ell,\infty])$. First, observe that for each $n\geq1$, the set of points in $\Z^2$ that are at $\ell^\infty$ distance at least $\ell$ from $\Z^2\setminus(V[\amalg_n]+\range{0}{r(n)-1}^2)$ is exactly
        \[V[\amalg_n]+\range{\ell}{r(n)-\ell-1}^2=\ell\sigma+V[\amalg_n]+\range{0}{r(n)-2\ell-1}^2.\]
    Then, by definition, one can write
        \begin{equation}
            \label{eq_R_r2l}
            A_\ell=\bigcup_{n\geq1}(\ell\sigma+O_n+V[\amalg_n]+\range{0}{r(n)-2\ell-1}^2)=\ell\sigma+R_{r-2\ell}.
        \end{equation}
    Now, since $r-2\ell\leq r$, one has $R_{r-2\ell}\subset R_r$ and thus $\P(0\notin R_{r-2\ell})\geq\P(0\notin R_r)>0$ by construction of $r$. As $r-2\ell$ is non-decreasing, one can apply Lemmas~\ref{lemma_r1} and~\ref{lemma_r2} to get that with probability one, both $R_{r-2\ell}$ and $\Z^2\setminus R_{r-2\ell}=V(T_{r-2\ell}^*)$ are connected. Injecting in~\eqref{eq_R_r2l} gives that both $A_\ell$ and $\Z^2\setminus A_\ell$ are connected almost surely. Since both $A_\ell$ and $\Z^2\setminus A_\ell$ are infinite a.s. by Proposition~\ref{prop_invariance} since they are invariant and non-empty, together with Proposition~\ref{prop_jordan_converse}, this ensures $C_\ell$ is isomorphic to $\Z$ with probability one. The proof is complete.
\end{proof}

We conclude the subsection by establishing that admissible end structures in the amenable case of the planar classification are realized within $\Z^2$.

\begin{corollary}
    \label{coro_planar_amenable_examples}
    For each $(n_1,n_2)\in(\Z_+)^2$ with $n_1\leq2$ and $n_1=2\implies n_2<\infty$, there exists an invariant percolation of the $2$-dimensional lattice for which $(N_1, N_2)=(n_1,n_2)$ almost surely.
\end{corollary}

\begin{proof}
    Theorem~\ref{thm_example_1_infty} gives the case $(1,\infty)$. The non-random collection of vertical lines realizes the case $(0,\infty)$. Finally, the constructions described in~\cite[Section 4]{stationary_planar_forests} realizes all the cases with $n_2<\infty$.
\end{proof}

This concludes the study of the amenable case.

\section{The nonamenable case}

\label{section_nonamenable}

In this section, we treat the nonamenable cases of Proposition~\ref{prop_classif_non_planar}, Theorem~\ref{thm_planar_classif} and Theorem~\ref{thm_forest_reducibility}. We begin by proving that one can assume without loss of generality that the $2$-ended clusters of $\omega$ are acyclic. To that end, we introduce the following notion.

\begin{definition}[Cut-sets]
    Given a fixed realization of $\omega$ and $C\in\C_2$, we call a finite subset $K\subset V(C)$ a \emph{cut-set} for $C$ if $C[V\setminus K]$ has two infinite connected components. The collection of cut-sets connected in $\omega$ with minimal size for $C$ is denoted by $\cut(C)$.
\end{definition}

Next, we establish the following.

\begin{lemma}
    With probability one, for all $C\in\C_2$, $\cut(C)$ is infinite.
\end{lemma}

\begin{proof}
    First, observe that by definition, almost surely, for all $C\in\C_2$, $\cut(C)\neq\emptyset$. Now consider the following mass transport. For every $C\in C_2$ such that $\#\cut(C)<\infty$, make each vertex of $C$ distribute $1$ unit of mass uniformly in the finite non-empty set $\bigcup_{K\in\cut(C)}K$. Then, the average mass sent from any vertex is at most $1$. Since the mass received from a vertex is infinite when the latter lies in an element of $\cut(C)$ for some $C\in\C_2$ with $\#\cut(C)<\infty$, the result follows from the MTP.
\end{proof}

Then, we use cut-sets to construct a suitable partition of $V_2\coloneqq\bigcup_{C\in\C_2}V(C)$.

\begin{proposition}
    Up to enlarging the probability space, there exists $\Pi$ that is almost surely a partition of $V_2$ into cut-sets connected in $\omega$ and such that $(\Pi, \omega)$ is invariant.
\end{proposition}

\begin{proof}
    First, let us select disjoint cut-sets for every $C\in\C_2$ in an invariant way. To that end, consider, up to enlarging the probability space, a Bernoulli bond percolation $\omega'$ on $X$ independent from $\omega$, with arbitrarily fixed parameter $p\in(0, 1)$. Then, for each $C\in\C_2$, let $\cut'(C)$ denote the collection of $K\in\cut(C)$ such that the edges of $E(K)$ are all open in $\omega'$ while those of $\partial_X(K)$ are closed. Since the sets of $\cut(C)$ have the same size and $X$ has finite degrees, whenever $\cut(C)$ is infinite for $C\in\C_2$, one can find $\{K_i\}_{i\geq0}\subset\cut(C)$ such that the elements of $\{E(K_i)\cup\partial_X K_i\}_{i\geq 0}$ are disjoint. Moreover, conditionally on conditionally on $\omega$, if $C\in\C_2$ is fixed, then since $p\in(0, 1)$, the probability that edges in $E(K)$ and $\partial_X K$ are all respectively open and closed in $\omega'$ is bounded away from $0$ with respect to $K\in\cut(C)$. This implies that with probability one, $\cut'(C)\neq\emptyset$ for all $C\in\C_2$. Note that by construction, the connected sets of $\cut'\coloneqq\bigcup_{C\in\C_2}\cut'(C)$ are disjoint. Set $V(\cut')\coloneqq\bigcup_{K\in\cut'}K$. Up to enlarging the probability space again, a.s., conditionally on $(\omega,\omega')$, one can choose uniformly and independently for every $x\in V_2\setminus V(\cut')$ a vertex $v(x)\in V_2$ such that, in $\omega$, $v(x)$ is adjacent to $x$ and lies at a closer distance from $V(\cut')$. Set $v(x)\coloneqq x$ by convenience for all $x\in V(\cut')$ and let $v_n$ denote the $n$-th fold composition of $v:V_2\to V_2$. Finally, set
        \[\Pi\coloneqq\{\pi_K:K\in\cut'\}\quad\text{where}\quad \pi_K\coloneqq\{x\in V_2:\exists n\geq0,~v_n(x)\in K\}\]
    for all $K\in\cut'$. By construction, $(\Pi, \omega)$ is invariant, and as with probability one $\cut'(C)\neq\emptyset$ for all $C\in\C_2$, then $\Pi$ forms almost surely a partition of $V_2$ into pieces connected in $\omega$, each containing a cut-set. To conclude, it remains to check that almost surely, each $\pi\in\Pi$ is finite. To that end, consider the following mass-transport. For each $(x, y)\in V^2$, send $1$ unit of mass from $x$ to $y$ if $x\in V_2$ and $y=v_n(x)$ for some $n\geq0$. Then, as the average sent mass is less than $1$, one has
        \[\E[\#\{x\in V_2:\exists n\geq0,~v_n(x)=y\}]<\infty\]
    for each $y\in V$ by the MTP. This implies in particular that with probability one, each $\pi\in\Pi$ is finite. This completes the proof.
\end{proof}

Finally, we show that the adjacency graph of $\Pi$ in $\omega$ (i.e.\ the random graph with vertex set $\Pi$ and an edge between any distinct $\pi,\pi'\in\Pi$ if and only if there exists an edge $\{x, x'\}\in E(\omega)$ with $x\in\pi$ and $x'\in\pi'$) is almost surely $2$-regular and acyclic.

\begin{lemma}
    \label{lemma_Pi_adjacency}
    Almost surely, the adjacency graph of $\Pi$ in $\omega$ is $2$-regular and acyclic.
\end{lemma}

\begin{proof}
    Almost surely, one has the following. For each $\pi\in\Pi$, there exists $C\in\C_2$ such that $\pi\subset C$ and $\omega[V\setminus \pi]$ has two infinite clusters. Since $\Pi$ forms a partition of $V(\C_2)$, there exists $\pi_1,\pi_2\in\Pi$ lying in distinct clusters of $\omega[V\setminus \pi]$. Assume by contradiction that there exists $\pi_3\in\Pi\setminus\{\pi,\pi_1,\pi_2\}$ adjacent to $\pi$. Then, for each $i\in\{1, 2, 3\}$, $\hat\pi_i\coloneqq\pi\cup\bigcup_{j\in\{1, 2, 3\}\setminus\{i\}}\pi_i$ is connected and adjacent to $\pi_i$. Hence, since $\pi_i$ is a cut-set, an infinite cluster of $C[V\setminus\pi_i]$ is adjacent to $\pi_i$ but not $\hat\pi_i$. Denote it by $C_i$. It follows that $C_i$ is an infinite cluster of $C[V\setminus K]$ where $K\coloneqq\pi\cup\bigcup_{i\in\{1, 2, 3\}}\pi_i$. Now observe that if $i,j\in\{1, 2, 3\}$ are different, then $C_i\neq C_j$ as $C_i$ is adjacent to $\pi_i$ but this is not the case for $C_j$. This implies that $C[V\setminus K]$ has at least $3$ infinite clusters. This is absurd since $K$ is finite and $C$ is two-ended. This shows that $\pi_1$ and $\pi_2$ are the only elements of $\Pi\setminus\{\pi\}$ that are adjacent to $\pi$, i.e., $\pi$ has degree $2$ in the adjacency graph of $\Pi$. Finally, since $\pi_1$ and $\pi_2$ lie in different clusters of $C[V\setminus\pi]$, $\pi$ can not belong to a cycle in the adjacency graph of $\Pi$. This completes the proof.
\end{proof}

As a corollary of this construction, we obtain the following.

\begin{corollary}
    \label{coro_two_ended_components}
    Up to enlarging the probability space, $\omega$ is equivalent to an invariant percolation $\omega'\subset\omega$ that has almost surely acyclic two-ended clusters. Furthermore, if $N_2\notin\{0,\infty\}$ with positive probability, then $X$ is amenable.
\end{corollary}

\begin{proof}
    Almost surely, conditionally on $(\Pi,\omega)$, one can uniformly and independently select a spanning tree of the connected finite graph $\omega[\pi]$ for each $\pi\in\Pi$, and an edge of $\omega$ connecting any adjacent elements of $\Pi$. Let $\omega'$ denote the graph obtained via this procedure and by adding all the clusters of $\omega$ that do not have $2$ ends. Then, by construction, $\omega'\subset\omega$ is invariant and since $\Pi$ is a.s.\ a partition of $V_2$, the $\omega$ and $\omega'$ have the same equivalence classes of connected vertices with probability one. Additionally, since the adjacency graph of $\Pi$ in $\omega$ is a.s.\ $2$-regular and acyclic, then $\omega$ and $\omega'$ are equivalent. This shows the first claim of the result. Now, if $N_2\notin\{0,\infty\}$ with positive probability, then up to conditioning on this invariant event, one can assume without loss of generality that $N_2\notin\{0,\infty\}$ almost surely. Then, it is possible to select a two-ended tree $X_0$ of $\omega'$ uniformly at random. Finally, as $p_c(X_0)=1$ since $X_0$ is a two-ended tree with finite degrees, then Corollary~\ref{coro_pc_random_subgraph} yields that $X$ is amenable.
\end{proof}

We have now established all the non-planar constraints of the classification in the nonamenable case.

\subsection{Planarity constraints}

Next, we focus on the planarity constraints. In this subsection, we assume that $X$ is nonamenable and fix a locally finite embedding of $X$ in the plane on which the action of $G$ extends by homeomorphisms. Up to enlarging the probability space, assume one has a sequence $(L_e)_{e\in E}$ of i.i.d.\ uniform variables in $[0,1]$, independent of $\omega$. The key argument is the following.

\begin{proposition}[Boundary tree]
    \label{prop_boundary_tree}
    If $H\subset X$ is connected and $U$ is a face of $H_{\R^2}$, we denote by $H^{\partial U}_*$ the subgraph obtained from $H^{\partial U}$ by removing the edges whose labels are minimal within a cycle, that is, elements $e\in E(H^{\partial U})$ such that there exists a cycle $C\subset H^{\partial U}$ for which $L_e=\min_{e'\in E(C)} L_{e'}$. Then, $H^{\partial U}_*$ is almost surely a tree with at most two ends.
\end{proposition}

\begin{proof}
    By Theorem~\ref{thm_face_boundary}, $H^{\partial U}$ is connected, with edge-disjoint cycles, and has at most two ends. Then, by construction, $H^{\partial U}_*$ is almost surely a tree. Now, fix a realization of $(L_e)_{e\in E}$ on which $H^{\partial U}_*$ is a tree and let $K_0\subset V$ be finite. Let $K\subset V$ be a finite subset connected in $H_{\partial U}$ that contains $K_0$. Set $K^+$ to union of $K$ with all cycles of $H^{\partial U}$ that intersects $K$. As $X$ has finite degree and the cycles of $H^{\partial U}$ are edge-disjoint, then $K^+$ is finite. Since $K_0\subset K^+$, then $H^{\partial U}_*[V\setminus K^+]$ has at least as many infinite connected components than $H^{\partial U}_*[V\setminus K_0]$. It therefore suffices to check that if $x$ and $y$ are two non-connected vertices of $H^{\partial U}_*[V\setminus K^+]$, then they are also not connected in $H^{\partial U}[V\setminus K^+]$. Indeed, if this holds, then as $H^{\partial U}_*[V\setminus K^+]$ is a spanning subgraph of $H^{\partial U}[V\setminus K^+]$, this implies that both graphs have the same equivalence classes of connected vertices. Then, since $H^{\partial U}$ has at most two end, $H^{\partial U}_*[V\setminus K_0]$ has at most two infinite connected component. As $K_0$ was arbitrary, this shows $H^{\partial U}_*$ has at most 2 ends and concludes the proof. Let us then fix two non-connected vertices $x$ and $y$ of $H^{\partial U}_*[V\setminus K^+]$. Assume by contradiction that $x$ and $y$ are connected in $H^{\partial U}[V\setminus K^+]$. Then by construction there must exist a cycle $C\subset H^{\partial U}$ containing both both $x$ and $y$, with an edge in $H^{\partial U}[K^+]$. Observe that $V(C)$ can not intersect $K$, as if it did, then $C$ would be a cycle with all its vertices in $K^+$ by definition, which is impossible since $x\notin K^+$. Hence, $V(C)\cap(K^+\setminus K)\neq\emptyset$. Therefore, $C$ is a cycle with an edge $e$ in $H^{\partial U}[K^+\setminus K]$. By definition of $K^+$, there must exists two cycles $C_1,C_2\subset H^{\partial U}[K^+]$ both touching $K$, such that $e$ is an edge connecting $C_1$ and $C_2$. If $C_1=C_2$, then $e$ is an edge of $C$ and $C_1$, hence $C=C_1$, and $x\in K^+$ which is absurd. Otherwise, $C_1$ and $C_2$ must be edge-disjoint and as $K$ is connected in $H^{\partial U}$, there is a path $P\subset C_1\cup C_2\cup K$ between the endpoints of $e$. Then, closing this path with $e$ creates a cycle distinct from $C_1$ that shares a common edge. This contradicts the fact that $H^{\partial U}$ has edge-disjoint cycles. The proof is complete.
\end{proof}

\begin{corollary}
    \label{coro_nonamenable_planarity_constraints}
    One has $N_1\in\{0,1,\infty\}$ and $N_\infty\in\{0,1,\infty\}$ almost surely. Further, the implication $N_1=1\implies N_2=N_\infty=0$ holds almost surely.
\end{corollary}

\begin{proof}
    Assume by contradiction that $N_1\notin\{0,1,\infty\}$ or $N_\infty\notin\{0,1,\infty\}$ with positive probability. Then up to conditioning on this invariant event, one can assume that it occurs almost surely. Then one can a.s.\ select uniformly two distinct clusters of $\omega$, denoted $C$ and $C'$. Let $U$ denote the unique face of $C_{\R^2}$ that contains the connected set $C'_{\R^2}$. Then, the invariant subgraph $X_0\coloneqq C_*^{\partial U}$ is almost surely a tree with at most two ends using Proposition~\ref{prop_boundary_tree}, hence $p_c(X_0)=1$ a.s.\ and $X$ must be amenable by Corollary~\ref{coro_pc_random_subgraph}, which is absurd. 
    
    Similarly, assume by contradiction that $N_1=1$ and $N_2+N_\infty>0$ with positive probability. Again, up to conditioning on this invariant event, one can assume that it occurs almost surely. Let $C$ denote the a.s.\ unique one-ended cluster of $\omega$. Almost surely, $C$ is one-ended and $N_2+N_2>0$ hence there is a unique unbounded face $U$ of $C_{\R^2}$ from Theorem~\ref{thm_face_boundary}. Finally, we conclude as above, considering $X_0\coloneqq C^{\partial U}_*$.
\end{proof}

\begin{proposition}
    \label{prop_nonamenable_forest_reducibility}
    The percolation $\omega$ is reducible to a forest if and only if $N_1\neq1$ almost surely.
\end{proposition}

\begin{proof}
    If $N_1=1$ with positive probability and $\omega$ is equivalent to a forest $\omega'$, then up to conditioning on this event, considering the unique one-ended cluster of $\omega'$ gives an invariant connected subgraph $X_0\subset X$ for which $p_c(X_0)=1$ almost surely, which is absurd by Corollary~\ref{coro_pc_random_subgraph} as $X$ is nonamenable. Now assume $N_1\neq 1$ almost surely. It remains to check that $\omega$ is reducible to a forest. Up to enlarging the probability space, conditionally on $\omega$, for each $C\in\C_\infty$ independently, one can consider the free uniform spanning forest $\mathrm{FUSF}(C)$ on $C$, that is a random variable whose law is the weak limit of uniform trees spanning $C[K_n]$ as $n\to\infty$ where $(K_n)_{n\geq0}$ is a sequence of finite subsets connected in $\omega$ that converges to $V(C)$. That such free uniform spanning forests are well-defined and do not depend on the choice of $(K_n)_{n\geq0}$ is classical, see~\cite{uniform_spanning_forest}. Furthermore, as each $C\in\C_\infty$ is proper planar and has bounded degree, applying~\cite{planar_FUSF} gives that $\mathrm{FUSF}(C)$ is almost surely a tree for each $C\in\C_\infty$. Using Lemma~\ref{lemma_ends_subgraph}, one gets that the percolation $\omega'\subset\omega$ obtained from $\omega$ by replacing each $C\in\C_\infty$ by $\mathrm{FUSF}(C)$ is equivalent to $\omega$. It is also invariant. Next, using Corollary~\ref{coro_two_ended_components}, there exists, up to enlarging the probability space, an invariant percolation $\omega''\subset\omega$ equivalent to $\omega$ having almost surely acyclic $1$- and $\infty$-ended clusters. It remains to address the one-ended components. To that end, observe that since $N_1\neq1$ almost surely, then with probability one, using Theorem~\ref{thm_face_boundary}, for each $C\in\C_1$, there is a unique unbounded face $U(C)$ of $C_{\R^2}$. Next, for each $C\in\C_1$, up to enlarging the probability space, choose uniformly and independently for each $x\in V(C)\setminus V(C^{\partial U(C)})$ a vertex $v(x)$ adjacent to $x$ in $C$ that lies at a closer graph distance from $V(C^{\partial U(C)})$. Set $v(x)\coloneqq x$ for each $x\in V(C^{\partial U(C)})$ for convenience. For each $C\in\C^1$, let $C^*$ be the graph obtained from $C^{\partial U(C)}$ by adding the vertices $V(C)\setminus V(C^{\partial U(C)})$ with the edges $\{x, v(x)\}$ for each $x\in V(C)\setminus V(C^{\partial U(C)})$. By construction, $C^*\subset C$ is a tree spanning $C$. Let us prove that with probability one, each $C^*$ has at most two ends for each $C\in\C_1$. To that end, consider the following mass transport. Send one unit of mass from $x\in V$ to $y\in V$ if $y$ is the closest vertex of $V(C^{\partial U(C)})$ from $x$ in $C^*$ for some $C\in\C_1$. Then, the average mass sent is at most one. Since the incoming mass at a vertex $y\in V$ is infinite if and only if $y\in V(C^*)$ for some $C\in\C_1$ and there exists an infinite simple path in $C^*$ with vertices in $V(C)\setminus V(C^{\partial U(C)})$ adjacent to $y$, then the MTP ensures that with probability one, $C^*$ does not have more ends than $C^{\partial U(C)}$. Applying Theorem~\ref{thm_face_boundary}, this shows that almost surely, each $C^*$ has at most two ends for $C\in\C_1$. Up to enlarging the probability space one last time, one can take the $\swap$ function given by Theorem~\ref{thm_swapping_trick} independent of everything else. Then, consider the percolation $\omega_F\subset\omega$ obtained from $\omega''$ by replacing each $C\in\C_1$ by $C^*$ when the latter is one-ended, and $\swap(C, C^*)$ otherwise. Finally, one can check that by construction, $\omega_F$ is invariant and equivalent to $\omega$.
\end{proof}

We now have established the forest reducibility statement and the constraints of the classification in the planar nonamenable case.

\subsection{Examples}

In this section, we construct examples realizing all the admissible end structures in the planar nonamenable classification.

\subsubsection*{The planar case}

We first address the planar case. The aim of this subsection is to show the following.

\begin{proposition}
    \label{prop_example_nonamenable_planar}
    One can choose an invariantly proper planar nonamenable graph $X$ such that for all $(n_1,n_2,n_\infty)\in(\Z_+)^3$ with $n_1\in\{0,1,\infty\}$, $n_2\in\{0,\infty\}$, $n_\infty\in\{0,1,\infty\}$, and $n_1=1\implies n_2=n_\infty=0$, there exists an invariant percolation on $X$ for which $(N_1,N_2,N_\infty)=(n_1,n_2,n_\infty)$ almost surely.
\end{proposition}

\begin{figure}[h]
    \centering
    \includegraphics[width=0.3\linewidth]{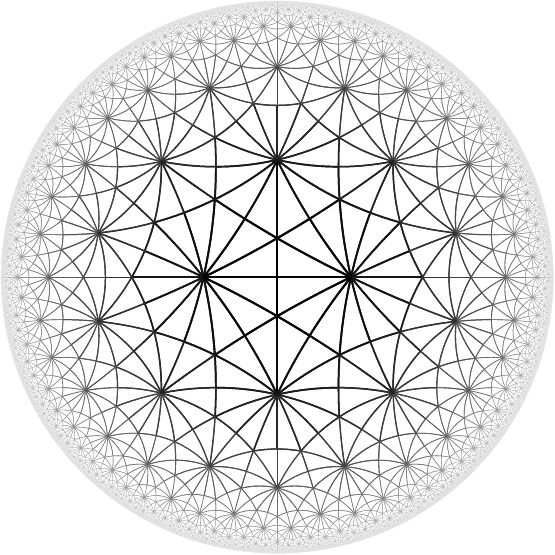}
    \includegraphics[width=0.3\linewidth]{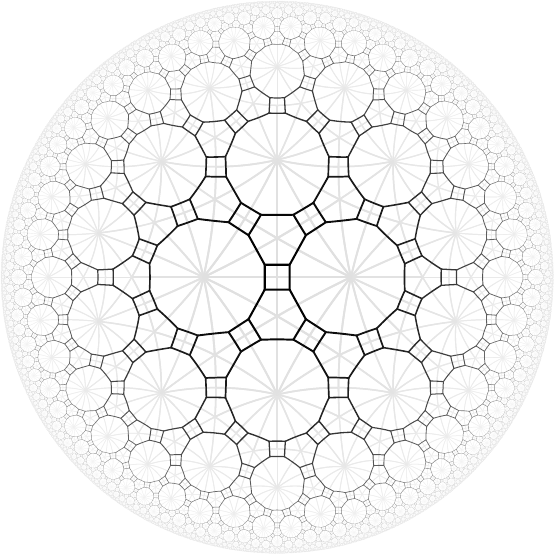}
    \includegraphics[width=0.3\linewidth]{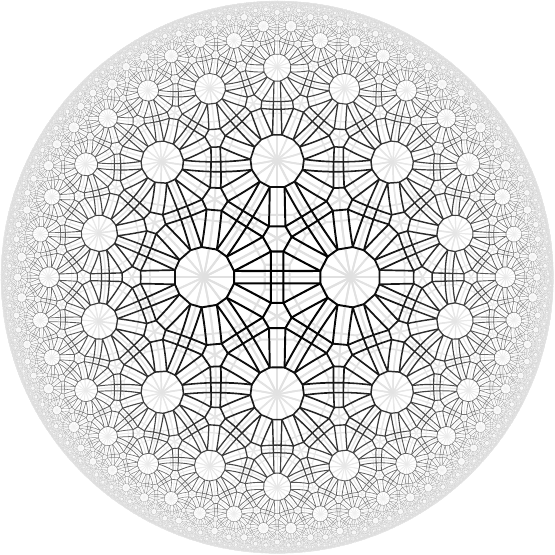}
    \caption{The left picture represents $(X_\triangle)_{\mathbb D}$. The middle picture represents $(X_\times)_{\mathbb D}$ in bold black with $(X_\triangle)_{\mathbb D}$ in light gray. The right pictures represents $(X_I)_{\mathbb D}$ in bold black with $(X_\times)_{\mathbb D}\cup(X_\triangle)_{\mathbb D}$ in light gray.}
    \label{fig_hyperbolic_lattice}
\end{figure}

To that end, consider the hyperbolic plane in the Poincaré disk model, i.e. $\mathbb D$ equipped with the metric
    \[d_{\mathbb D}:(z, z')\in\mathbb D^2\mapsto\mathrm{arcosh}\left[1+\frac{2\|z-z'\|}{(1-\|z\|^2)(1-\|z'\|^2)}\right]\in\R_+.\]
Let $\triangle\subset\mathbb D$ be any hyperbolic triangle with angles $(\frac\pi2,\frac\pi3,\frac\pi7)$ and geodesic sides represented as a Jordan curve. Such a triangle exists because $\frac\pi2+\frac\pi3+\frac\pi7<\pi$. Denote by $\{a, b, c\}$ the three hyperbolic reflections of $\mathbb D$ along the sides of $\triangle$. Then, $\{bc, ac, ab\}$ are hyperbolic rotations around the vertices of $\triangle$ with angles $\{2\frac\pi2,2\frac\pi3,2\frac\pi7\}$. The subgroup $G_\triangle$ of hyperbolic isometries generated by $\{a, b, c\}$ can be presented as
    \[G_\triangle=\langle a, b, c~|~a^2=b^2=c^2=(bc)^2=(ac)^3=(ab)^7=1\rangle.\]
It is usually referred to as the full $(2, 3, 7)$ triangle reflection group. Next, one can check that
    \[(X_\triangle)_{\mathbb D}\coloneqq\bigcup_{g\in G_\triangle}g\triangle\subset\mathbb D\]
is a locally finite embedding of some graph $X_\triangle$ in $\mathbb D$, having $\{\Int(g\triangle):g\in G_\triangle\}$ for faces. Consider the adjacency graph $X_\times$ of the faces for $(X_\triangle)_{\mathbb D}$. Then, $X_\times$ is the Cayley graph of $G_\triangle$ with generators $\{a, b, c\}$. It is classical that $X_\times$ is nonamenable and one-ended. Further, one can embed $ X_\times$ naturally in $\mathbb D$ by mapping each face of $(X_\triangle)_{\mathbb D}$ to its vertex barycenter, and realizing edges as geodesics. Let $X_I$ be the adjacency graph of the faces for $(X_\triangle)_{\mathbb D}\cup (X_\times)_{\mathbb D}$, embedded analogously as $(X_I)_\mathbb D$ in $\mathbb D$. Then,
    \[X_{\mathbb D}\coloneqq(X_\triangle)_\mathbb D\cup(X_\times)_\mathbb D\cup(X_I)_\mathbb D\]
is a locally finite embedding of some connected graph $X$. An illustration of $(X_\triangle)_{\mathbb D}$, $(X_\times)_{\mathbb D}$, and $(X_I)_{\mathbb D}$ is presented on Figure~\ref{fig_hyperbolic_lattice}. From now on, if $H$ is a subgraph of $X$, $X_\triangle$, $X_\times$, or $X_I$, we will denote by $H_\mathbb D$ its corresponding embedding in $\mathbb D$. Note that the action of $G_\triangle$ on $\mathbb D$ preserves $(X_\triangle)_{\mathbb D}$, $(X_\times)_{\mathbb D}$, $(X_I)_{\mathbb D}$, and thus $X_\mathbb D$. As such, $G_\triangle$ can be conflated, by slight abuse of notation, with the subgroups of automorphisms it induces on $X_\triangle$, $X_\times$, $X_I$, and $X$. One can check that the action of $G_\triangle$ on $X$ is quasi-transitive. It is however not transitive since $X_\triangle$ has vertices of degree $2\times2$, $2\times3$, and $2\times 7$. Of course, since $G_\triangle$ is a group of isometries of $\mathbb D$, which is homeomorphic to $\R^2$, then $X$ is invariantly proper planar.

We will now construct invariant percolations on $X$ that realize all the end structure compatible with the nonamenable classification of Theorem~\ref{thm_planar_classif}. To that end, first consider the \emph{free uniform spanning forest} $\omega_\times$ of $X_\times$, obtained as the weak limit of uniform spanning trees for finite subgraphs of $X_\times$ increasing to $X_\times$. We recall that it is well-defined and does not depend on the chosen sequence of finite subgraphs, see~\cite{uniform_spanning_forest}. As such, the law of $\omega_\times$ is invariant under the action of $G_\triangle$. Let $\omega_\triangle$ be the dual of $\omega_\times$ in $X_\triangle$, i.e., the random subgraph of $X_\triangle$ induced by all the edges whose embedding does not intersect $(X_\times)_\mathbb D$. Similarly, consider the random subgraph $\omega_I$ of $X_I$ induced by edges whose embedding do not intersect $(X_\triangle)_\mathbb D\cup(X_\times)_\mathbb D$. In words, $\omega_I$ is the interface between $\omega_\times$ and $\omega_\triangle$. A simulation is presented in Figure~\ref{fig_cover}. One has the following.

\begin{lemma}
    \label{lemma_ends_hyperbolic_ex}
    Almost surely, $\omega_\times$ is connected and has infinitely many ends. Further, the connected components of $\omega_\triangle$ and $\omega_I$ are a.s.\ all one- and two-ended, respectively.
\end{lemma}

\begin{proof}
    First, $\omega_\times$ is connected from~\cite{planar_FUSF} since it is the free uniform spanning forest of a connected proper planar graph with bounded degree. Since $\omega_\times$ is a random tree invariant under $G_\triangle$, and $X_\times$ is a nonamenable Cayley graph of $G_\triangle$, then $p_c(\omega_\times)<1$ almost surely from Corollary~\ref{coro_pc_random_subgraph}. This implies that $\omega_\times$ is a.s.\ a tree with infinitely many ends. Next, observe that since $\omega_\triangle$ is the dual of an a.s.\ connected graph, then, almost surely, it is acyclic and none of its subgraphs is isomorphic to $\mathbb Z$. Indeed, fixing a connected realization of $\omega_\times$ spanning $X_\times$, if $C\subset\omega_\triangle$ is either a cycle or isomorphic to $\Z$, then $\mathbb D\setminus C_\mathbb D$ consists of exactly two connected components, and one can check by considering the embedding locally around any edge of $C$ that each of them intersect $(\omega_\times)_{\mathbb D}$. This is absurd since $(\omega_\times)_\mathbb D$ is connected and avoids $C_\mathbb D$. This already gives that with probability one, the connected components of $\omega_\triangle$ have at most one end. It remains to check that $\omega_\triangle$ has almost surely no finite connected component. Fix an acyclic realization of $\omega_\times$. Assume by contradiction that $C$ is a finite connected component of $\omega_\triangle$. Consider the subgraph $C^+\subset\omega_\triangle$ induced by the edges having an endpoint in $C$ and the other outside. Let $C^*$ be the subgraph of $\omega_\times$ induced by the edges whose embedding intersects $(C^+)_\mathbb D$. One can check that $C^*$ must be finite and $2$-regular. This implies that $C^*$ contains a cycle, and contradicts the fact that $\omega_\times$ is acyclic. Let us finally check that the connected components of $\omega_I$ are two-ended with probability one. Fix a realization such that $\omega_\times$ is connected, spans $X_\times$ and $\omega_\triangle$ has no finite connected components. One can check that, as the interface between $\omega_\times$ and $\omega_\triangle$, $\omega_I$ is $2$-regular. Assume by contradiction that $C$ is a finite connected component of $\omega_\times$. Then, $C$ is a cycle, and considering any of its edges shows that $\Int C_{\mathbb D}$ intersects $(\omega_\times)_\mathbb D\cup(\omega_\triangle)_\mathbb D$. By locally finiteness, since $\Int C_{\R^2}$ is precompact in $\mathbb D$, this implies $\Int C_{\mathbb D}$ contains the embedding of a finite component of $\omega_\times$ or $\omega_\triangle$. This contradicts the fact that neither $\omega_\times$ nor $\omega_\triangle$ has a finite connected component, and concludes the proof.
\end{proof}

\begin{lemma}
    \label{lemma_split_n_infty}
    For any $p\in(0,1)$ close enough to $1$, if $\omega_\times'$ denotes the Bernoulli bond percolation of parameter $p$ on $\omega_\times$, then $\omega_\times'$ has a.s.\ infinitely many connected components having infinitely many ends.
\end{lemma}

\begin{proof}
    First, observe that since $X_\times$ is nonamenable and $\omega_\times$ is a.s.\ connected, then $p_c(\omega_\times)<1$ almost surely using Corollary~\ref{coro_pc_random_subgraph}. Since the free uniform spanning forest of any graph is ergodic with respect to its automorphism group when the latter has at least one infinite orbit from~\cite[Corollary 8.2]{uniform_spanning_forest}, $p_c(\omega_\times)$ is constant on an event of full probability. Fix $p\in(0,1)$ such that $p>p_c(\omega_\times)$ almost surely. Let $\omega_\times'$ denote the Bernoulli bond percolation of parameter $p$ on $\omega_\times$. Then, $\omega_\times'$ has almost surely at least one infinite connected component. Let us show that there must be infinitely many of them with probability one. To that end, consider the mass transport where every vertex of $X_\times$ sends one unit to the closest vertex of an infinite connected component in $\omega_\times'$. Then, by the MTP, the average mass received by any vertex must be finite. Hence, almost surely, every vertex of $\omega_\times$ receives finite mass. Next, fix an acyclic realization of $\omega_\times$ and consider any infinite simple path $P\subset\omega_\times$ from an arbitrary vertex $o$. Since $p<1$, infinitely many edges of $P$ do not belong to $\omega_\times'$. If $\omega_\times'$ has a unique infinite connected component, denoted by $C$, and $P$ intersects it, then one can consider $v$ to be the furthest vertex from $o$ in $P$ that belongs to $C$. Since $C$ is the unique infinite connected component of $\omega_\times'$, then all the vertices that lie further away from $o$ than $v$ send one unit of mass to $v$. As such, $v$ receives infinite mass. Hence, almost surely, either $P$ does not intersect any infinite connected component of $\omega_\times'$, or $\omega_\times'$ admits several of them. Since, by considering a large enough finite set of infinite simple paths, one has with probability that one of them intersects an infinite connected component of $\omega_\times'$, one deduces that $\omega_\times'$ does not have a unique cluster. As $\omega_\times'$ is an invariant percolation on the non-amenable graph $X_\times$, one gets then that it has almost surely infinitely many infinite connected components. Finally, since $p>0$, $\omega_\times'$ is insertion-tolerant and one can apply~\cite{indistinguishability_percolation} to get that almost surely, all the infinite connected components of $\omega_\times'$ have infinitely many ends. This concludes the proof.
\end{proof}

\begin{proof}[Proof of Proposition~\ref{prop_example_nonamenable_planar}]
    Let $\omega$ denote the unique subgraph of $X$ that satisfies 
        \[\omega_\mathbb D=(\omega_\times)_\mathbb D\cup (\omega_\triangle)_\mathbb D\cup(\omega_I)_\mathbb D.\]
    Then, by construction, $\omega$ is invariant. Further, using Lemma~\ref{lemma_ends_hyperbolic_ex}, one has $N_1>0$, $N_2>0$, and $N_\infty=1$ almost surely. Hence, $(N_1,N_2,N_\infty)=(\infty,\infty,1)$ almost surely using Corollary~\ref{coro_nonamenable_planarity_constraints}. The cases with $(n_1, n_2,n_\infty)\times\{0,\infty\}\times\{0,\infty\}\times\{0,1\}$ are then realized by restricting $\omega$ to the connected components whose number of end $k$ satisfies $n_k>0$. To obtain the cases with $n_\infty=\infty$, one proceeds similarly but considers $\omega_\times'$ instead of $\omega_\times$ and uses Lemma~\ref{lemma_split_n_infty}. Finally, the case $(1,0,0)$ is obtained by considering the unique subgraph of $X$ whose embedding coincides with $(X_\times)_\mathbb D$. Since $X_\times$ is one-ended and $G_\triangle$ preserves $(X_\times)_\mathbb D$, this non-random percolation is invariant and indeed consists of a single one-ended component.
\end{proof}

We mention that results are available concerning the asymptotic directions of infinite branches of an invariant forest when $X$ is one-ended and the action of $G$ on some locally finite embedding of the graph can be realized by a subgroup of isometries of the hyperbolic plane, see~\cite{unimod_random_trees}.

\subsubsection*{The non-planar case}

We now use the previous subsection to construct examples realizing all the admissible end structures of the non-planar nonamenable classification.

\begin{proposition}
    \label{prop_example_nonamenable_nonplanar}
    For each $(n_1,n_2,n_\infty)\in(\Z_+)^3$ with $n_2\in\{0,\infty\}$, one can choose a graph $X$ and construct an invariant percolation on $X$ for which $(N_1,N_2,N_\infty)=(n_1,n_2,n_\infty)$ almost surely.
\end{proposition}

\begin{proof}
    Fix $(n_1,n_2,n_\infty)\in(\Z_+)^3$ with $n_2\in\{0,\infty\}$ and set
        \[n\coloneqq n_1\1_{n_1<\infty}+n_\infty\1_{n_\infty<\infty}+\sum_{k\in\{1,2,\infty\}}\1_{n_k=\infty}<\infty.\]
    Let $X_1$ be the graph given by Proposition~\ref{prop_example_nonamenable_planar}, with associated subgroup of automorphisms $G_1$. Consider any connected graph $X_2$ on $n$ vertices and set $X\coloneqq X_1\times X_2$, where $\times$ denotes a graph product. By construction, $X$ is connected and nonamenable. Let $G\subset\mathrm{Aut}(X)$ be the automorphisms that act as $G_1$ on the factor $X_1$ and fix the other. Then, $G$ is closed, unimodular, and acts quasi-transitively on $X$ since $n<\infty$. Let $V_2$ denote the vertex set of $X_2$. Consider a sequence $(\omega_u)_{u\in V_2}$ of independent percolations on $X_1$, such that exactly $n_k\1_{n_k<\infty}$ of them consists a.s.\ of a single $k$-ended connected component for each $k\in\{1,2\}$, and exactly $\1_{n_k=\infty}$ of them consists of infinitely many $k$-ended connected components for each $k\in\{1,2,\infty\}$. Such a sequence exists from Proposition~\ref{prop_example_nonamenable_planar}. Finally, setting
        \[\omega\coloneqq\bigcup_{u\in V_2}\omega_u\times(\{u\},\emptyset),\]
    one obtains an invariant percolation on $X$ with $(N_1,N_2,N_\infty)=(n_1,n_2,n_\infty)$ almost surely.
\end{proof}

This concludes the study of the nonamenable case.

\section{Topological proofs}

\label{section_topological_proofs}

The aim of this section is to prove the technical topological results we need, namely Theorem~\ref{thm_face_boundary} and the following proposition.

\begin{proposition}
    \label{prop_ipplanar_implies_unimod}
    If $X$ is invariantly proper planar, then $G$ is countable, hence unimodular.
\end{proposition}

\subsection{Proof of Theorem~\ref{thm_face_boundary}}

Throughout this subsection, we consider a locally finite embedding of $X$ in the plane and focus on proving Theorem~\ref{thm_face_boundary}. Note that we will not need any assumption that refers to $G$. Throughout, we call any $\gamma\subset\R^2$ a simple path if it is homeomorphic to $[0,1]$.

\begin{proposition}[Local flatness outside endpoints]
    \label{prop_local_flatness}
    If $\gamma\subset\R^2$ is a simple path and $z\in\gamma$ is not an endpoint of $\gamma$, then there exists an homeomorphism $\psi:\R^2\to\R^2$ such that $\psi(z)=0\in[-1,1]\times\{0\}\subset\psi(\gamma)$.
\end{proposition}

\begin{proof}
    Let $f:[0,1]\to\gamma$ be a homeomorphism. There exists $t\in(0,1)$ such that $z=f(t)$. Set $\varepsilon\coloneqq\min\{\|z-f(0)\|,\|z-f(1)\|\}$ and $S\coloneqq z+\varepsilon\mathbb S^1$. By definition of $\varepsilon$, both $F^-\coloneqq f([0,t])\cap S$ and $F^+\coloneqq f([t,1])\cap S$ are non-empty. Since $f$ is a simple path, $F^-$ and $F^+$ are two non-empty disjoint closed subsets of $S$. Next, define the continuous surjection
        \[h:\R\to S,~\theta\mapsto z+\varepsilon(\cos\theta,\sin\theta)\]
    and consider $\theta^+\coloneqq\inf\{t\geq0:h(t)\in F^+\}$ as well as $\theta^-\coloneqq\sup\{t<\theta^+:h(t)\in F^-\}$. There exists by definition $0<t^-<t<t^+<1$ such that $h(\theta^-)=f(t^-)$ and $h(\theta^+)=f(t^+)$. By construction, $h([\theta^-,\theta^+])$ is a simple path between $f(t^-)$ and $f(t^+)$ that avoids $f[(t^-,t^+)]$. It follows that $J\coloneqq h([\theta^-,\theta^+])\cup f[(t^-,t^+)]$ forms a Jordan curve. Finally, applying the Jordan-Sch\"onflies theorem, there exists an homeomorphism $\psi$ from $J$ to the Jordan curve $[-1,1]\times\{0,1\}\cup\{-1,1\}\times[0,1]$ sending $z$ to $0$. Then, for $R>0$ large enough, $R\psi$ is an homeomorphism with $\psi(z)=0\in[-1,1]\times\{0\}\subset\psi(\gamma)$.
\end{proof}

\begin{corollary}
    \label{coro_boundary_graph}
    If $H\subset X$ and $A$ is an union of faces for $H_{\R^2}$ and embedded edges in $H$, then $\partial A=H^{\partial A}$.
\end{corollary}

\begin{proof}
    Since $A$ contains all the faces of $H_{\R^2}$ it intersects, then $\partial A\subset H_{\R^2}$. Indeed, if $z\in\R^2\setminus H_{\R^2}$, then $z$ belongs to a face $U$ of $H_{\R^2}$ and one has either $z\in U\subset A$ or $z\in U\subset\R^2\setminus A$, implying $z\notin\partial A$. By definition, this already shows that $\partial A\subset H^{\partial A}$. To prove the reverse inclusion, it suffices to check that if $e\in E(H)$, then $\gamma_e\setminus e$ is either disjoint from or entirely contained within $\partial A$. To that end, fix $e\in E(H)$ and an homeomorphism $f:[0,1]\to\gamma_e$. Let us show that
        \[I\coloneqq(0,1)\cap f^{-1}(\gamma_e\cap\partial A)\]
    is both closed and open in $(0,1)$. Fix $t\in(0,1)$. Thanks to Proposition~\ref{prop_local_flatness}, one can assume without loss of generality that $f(t)=0$ and $[-1,1]\times\{0\}\subset\gamma_e$. Then, $0$ lie at positive distance from $\gamma_e\setminus[(-1,1)\times\{0\}]$ and there exists $\varepsilon\in(0,1)$ such that $(\varepsilon\mathbb D)\setminus\gamma_e=(\varepsilon\mathbb D)\setminus(\R\times\{0\})$. Therefore, $(\varepsilon\mathbb D)\setminus\gamma_e$ consists of exactly two connected components, denoted $U$ and $U'$, having $\gamma_e\cap(\varepsilon\mathbb D)$ in their boundaries. Now, there are two cases. If none or all of the assertions $\gamma_e\subset A$, $U\subset A$, and $U'\subset A$ holds, then $\gamma_e\cap(\varepsilon\mathbb D)\cap\partial A=\emptyset$. Otherwise, one has necessarily $\gamma_e\cap(\varepsilon\mathbb D)\subset\partial A$. In both cases, this shows that the open neighborhood $f^{-1}[\gamma_e\cap (\varepsilon\mathbb D)]$ of $t$ is either disjoint from or contained within $I$. One concludes that $I$ is both open and closed in $(0,1)$. As $(0,1)$ is connected, one has then either $I=\emptyset$, i.e.\ $f[(0,1)]\cap\partial A=\emptyset$, or $I=(0,1)$, in which case $f[(0,1)]\subset\partial A$. This concludes the proof.
\end{proof}

\begin{proposition}
    Let $H\subset X$ and $U$ be a face of $H_{\R^2}$. Then, the cycles of $H^{\partial U}$ are edge-disjoint.
\end{proposition}

\begin{proof}
    Assume by contradiction that there exist two distinct cycles $C, C'\subset H^{\partial U}$ sharing a common edge. Fix $e\in E(C')\setminus E(C)$ and consider its connected component $P$ in the graph $[V(C'),E(C')\setminus E(C)]$. Then, $P$ must be a simple path whose endpoints $u$ and $v$ both lie in $V(C)$. By connecting $u$ and $v$ with a simple path in $C$, one extends $P$ into a cycle $C''$ such that $C''_{\R^2}\setminus C_{\R^2}=P_{\R^2}\setminus\{u, v\}$. In particular, $C$ and $C''$ are two cycles sharing at least a common edge, such that $C''_{\R^2}\setminus C_{\R^2}$ is non-empty as well as connected. Then, there exists $W\in\{\Int C_{\R^2},\Ext C_{\R^2}\}$ such that $C''_{\R^2}\setminus C_{\R^2}\subset W$. Since $C''_{\R^2}\subset\partial U$, then $\partial U\cap W\neq\emptyset$, hence $U\cap W\neq\emptyset$ as $W$ is open and finally $U\subset W$. Without loss of generality, thanks to the Jordan-Sch\"onflies theorem, one can assume that $C_{\R^2}=\mathbb S^1$. Fix a point $z\in (C_{\R^2}\cap C''_{\R^2})\setminus V$. Such a point exists since $C$ and $C'$ share at least one common edge. Then, $z$ lie at positive distance from $C''_{\R^2}\setminus C_{\R^2}$ so that there exists $\varepsilon\in(0,1)$ small enough so that setting $O\coloneqq z+\varepsilon\mathbb D$ $O\setminus\mathbb S^1=O\setminus C''_{\R^2}$. By construction, $(1-\frac\varepsilon2)z$ and $(1+\frac\varepsilon2)z$ then lie in different connected components of $\R^2\setminus C''_{\R^2}$. Set $\sigma=1$ if $W=\Int C_{\R^2}=\mathbb D$ and $\sigma=-1$ otherwise. Let $Q_\sigma\in\{\Int C''_{\R^2},\Ext C_{\R^2}\}$ denote the connected component of $(1+\sigma\frac\varepsilon2)z$ in $\R^2\setminus C''_{\R^2}$ and $Q_{-\sigma}$ denote the other one. By construction, $O\cap W\cap Q_\sigma=\emptyset$ so that
        \[z\notin\overline{W\cap Q_{\sigma}}.\]
    Let $\alpha\subset\mathbb S^1$ be a simple path between $z$ and $z'$. Then, $\pi\coloneqq(1+\sigma\frac\varepsilon2)\alpha\cup[(1+\sigma\frac\varepsilon2)z', z']$ forms a simple path between $z'$ and $(1+\sigma\frac\varepsilon2)z$ that avoids $C''_{\R^2}$ since $\pi\setminus\{z'\}\subset\R^2\setminus\overline W$ by definition of $\sigma$. In particular, $z'$ lie in the same connected component of $\R^2\setminus C''_{\R^2}$ than $(1+\sigma\frac\varepsilon2)z$, namely $Q_\sigma$. In particular, $z\notin\overline{Q_\sigma}$, and
        \[z'\notin\overline{W\cap Q_{-\sigma}}.\]
    Finally, since $U\subset W$ is connected and avoids $C''_{\R^2}$, then there is $Q\in\{Q_\sigma, Q_{-\sigma}\}$ such that $U\subset Q$, hence $U\subset W\cap Q$ and
        \[\partial U\subset\overline{Q\cap W}.\]
    But then, $z$ or $z'$ must lie outside $\partial U$, which contradicts that $C$ and $C'$ are subgraphs of $H^{\partial U}$. This concludes the proof.
\end{proof}

\begin{proposition}
    \label{prop_boundary_at_most_2_ends}
    Fix $H\subset X$ and a face $U$ of $H_{\R^2}$. Then, the connected components of $H^{\partial U}$ have at most $2$ ends.
\end{proposition}

\begin{proof}
    Assume by contradiction that some connected component of $H^{\partial U}$ has at least $3$ ends. Then, there exists a vertex $v$ of $H^{\partial U}$ and three infinite simple paths $(P_i)_{i\in\{1,2,3\}}$ in $H^{\partial U}$ started at $u$ such that the sets $[V(P_i)\setminus\{v\}]_{i\in\{1,2,3\}}$ are disjoint. Set $\Gamma\coloneqq P_1\cup P_2$. Then, $\Gamma$ is isomorphic to $\Z$, hence by local finiteness of the embedding $\Gamma_{\R^2}\cup\{\infty\}$ forms a Jordan curve in $\R^2\cup\{\infty\}$. Up to applying the Jordan-Sch\"onflies theorem and a vertical translation, one can assume $\Gamma_\R^2=\{0\}\times\R$ as well as $v=0$. Up to applying a reflection, one can also assume $U\subset(0,+\infty)\times\R$. Fix a point $z\in[\{0\}\times(0,+\infty)]\setminus V$. Since it lies in $\Gamma_{\R^2}\subset\partial U$, using local finiteness with $z\notin V$, there exists $\varepsilon>0$ small enough so that $(z+\varepsilon\mathbb D)\setminus H_{\R^2}=(z+\varepsilon\mathbb D)\setminus\Gamma_{\R^2}$, and one deduces $[z,z+(\frac\varepsilon2,0)]\setminus\{z\}\subset U$. Similarly, fixing $z'\in[\{0\}\times(-\infty,0)]\setminus V$, there exists $\varepsilon'>0$ such that  $[z',z'+(\frac{\varepsilon'}2,0)]\setminus\{z\}\subset U$. Let $\gamma\subset \R^2$ be any simple path between $z+(\frac{\varepsilon}2,0)$ and $z'+(\frac{\varepsilon'}2,0)$ in the open connected set $U$. Then, $[z,z+(\frac{\varepsilon'}2,0)]\cup\gamma\cup[z',z'+(\frac{\varepsilon'}2,0)]$ contains a simple path $\pi$ between $z$ and $z'$ such that $\pi\setminus\{z, z'\}\subset U$. By construction,
        \[J\coloneqq\pi\cup[z,z']\]
    forms a Jordan curve. Now, $0\in J$ lies at positive distance from $\pi$. Hence, for $\delta>0$ small enough, $(\delta\mathbb D)\setminus J=(\delta\mathbb D)\setminus\Gamma_{\R^2}$. Hence, identifying the connected component of those sets, 
        \[\{(\delta\mathbb D)\cap\Int J,(\delta\mathbb D)\cap\Ext J\}=\{(\delta\mathbb D)\cap[(0,+\infty)\times\R], (\delta\mathbb D)\cap[(-\infty,0)\times\R]\}.\]
    Next, observing that $(-\infty,0)\times\R$ is connected, unbounded and avoids $J\subset\overline U\subset\R_+\times\R$, one deduces $(-\infty,0)\times\R\subset\Ext J$. Hence, together with the previous display, this gives
        \[(\delta\mathbb D)\cap\Int J=(\delta\mathbb D)\cap[(0,+\infty)\times\R].\]
    Finally, consider $\Pi\coloneqq(P_3)_{\R^2}\setminus\{v\}$. Since $0\in\overline\Pi$ and $\Pi\subset\partial U\setminus\Gamma_{\R^2}\subset(0,+\infty)\times\R$, then $\Pi$ intersects $(\delta\mathbb D)\cap[(0,+\infty)\times\R]$ and thus $\Int J$ using the last display. Moreover, $\Pi$ avoids $J$ and is connected. Hence, $\Pi\subset\Int J$. This is absurd since $\Pi$ is unbounded by local finiteness. This concludes the proof.
\end{proof}

\begin{proposition}[Local connectedness at endpoints]
    \label{prop_local_connectedness}
    Let $f:[0,1]\to\gamma\subset\R^2$ be a homeomorphism. Then, for all $\varepsilon>0$, there exists an open neighborhood $U\subset f(0)+\varepsilon\mathbb D$ of $f(0)$ such that $U\setminus\gamma$ is connected.
\end{proposition}

\begin{proof}
    Up to translating everything, one can assume $f(0)=0$. Up to considering a smaller $\varepsilon$, one can assume $\varepsilon<\|f(1)\|$. For each $r>0$, set
        \[t_r^+\coloneqq\sup\{t\in[0,1]:\|f(t)\|\leq r\}.\]
    Since $f$ is injective and continuous, for each $\delta>0$, $f(0)=0$ lie a positive distance from $f([\delta,1])$. Hence, $t_r^+\to0$ as $r\to0$. One can then fix $\bar r>0$ small enough so that
        \[\sup_{t\in[0,t_{\bar r}^+]}\|f(t)\|<\varepsilon.\]
    Note that $\bar r=\|f(t_{\bar r}^+)\|<\varepsilon$. Now, let us separate two cases. First, assume that for each $r\in(0,\bar r)$, $\gamma\cap r\mathbb S^1$ consists of a unique point. Then, $(r\mathbb S^1)\setminus\gamma$ is connected for all $r\in(0,s)$. Consider the set $I$ of $r\in(0,\bar r)$ such that $(r\mathbb S^1)\setminus\gamma$ is connected to $(\frac {\bar r}2 \mathbb S^1)\setminus\gamma$ by a path in $(\bar r\mathbb D)\setminus\gamma$. Let us show that this set is both open and closed in $(0,\bar r)$. Fix $r\in(0,\bar r)$ and $z\in (r\mathbb S^1)\setminus\gamma$. Since $(\bar r\mathbb D)\setminus\gamma$ is open, there exist $\eta>0$ such that $z+\eta\mathbb D\subset (\bar r\mathbb D)\setminus\gamma$. This implies that for each $r'\in(r-\eta,r+\eta)$, $(r'\mathbb S^1)\setminus\gamma$ is connected to $(r\mathbb S^1)\setminus\gamma$ by a path in $(\bar r\mathbb D)\setminus\gamma$. Then, one has then either $(r-\eta,r+\eta)\subset I$ or $(r-\eta,r+\eta)\subset (0,1)\setminus I$. This shows that $I$ is both open and closed in the connected set $(0,\bar r)$. Hence, $I=(0,\bar r)$ as $I\neq\emptyset$ from $\frac{\bar r}2\in I$.  Finally,
        \[(\bar r\mathbb D)\setminus\gamma=\bigcup_{r\in I}[(r\mathbb S^1)\setminus\gamma]\]
    is connected, and one gets the desired result setting $U\coloneqq \bar r\mathbb D\subset\varepsilon\mathbb D$.

    It remains to address the second case. Assume there exists $r\in(0, s)$ such that $\gamma\cap r\mathbb S^1$ does not consist of a unique point. Note that since $f(0)\in\Int(r\mathbb S^1)$ while $f(1)\in\Ext(r\mathbb S^1)$, then $\gamma\cap (r\mathbb S^1)$ is not empty and thus consists of at least $2$ distinct point. Consider any connected component $W$ of $\R^2\setminus\gamma$ such that $f(\frac12)\in\partial W$. Thanks to Corollary~\ref{coro_boundary_graph}, $\gamma\subset\partial W$, and in particular both $f(0)$ and $f(1)$ belong to $\partial W$. Set
        \[t_r^-\coloneqq\inf\{t\in[0,1]:\|f(t)\|\geq r\}\in(0,t_r^+]\]
    Since the points $0$ and $f(1)$ both lie at positive distance from $f([t_r^-,t_r^+])\subset\R^2\setminus W$, and $W$ is path-connected, then there exists a path $g:[0,1]\to\R^2$ from $0$ to $f(1)$ that avoids $f([t_r^-,t_r^+])$. Consider the compact set
        \[K\coloneqq(r\mathbb S^1)\cup f([t_r^-,t_r^+])\subset\varepsilon\mathbb D,\]
    and denote by $\Ext K$ the unique unbounded connected component of $\R^2\setminus K$, which must contain $f(1)\in\R^2\setminus(\varepsilon\mathbb D$. Since $0\in\Int(r\mathbb S^1)$, then $g(0)=0\notin\Ext K$ while $g(1)=f(1)\in\Ext K$. Set
        \[s_K\coloneqq\inf\{s\in[0,1]:g(s)\in \Ext K\}.\]
    By construction, $z_{\Ext}\coloneqq g(s_K)\in(\partial\Ext K)\setminus f([t_r^-,t_r^+])\subset K\setminus f([t_r^-,t_r^+])\subset (r\mathbb S^1)\setminus\gamma$. Let $\alpha$ denote the connected component of $z_{\Ext}$ in $(r\mathbb S^1)\setminus\gamma$.  Since $(r\mathbb S^1)\setminus\gamma$ consists of at least $2$ distinct points, then there exists $t_r^-\leq t_0<t_1\leq t_r^+$ such that $f(t_0)$ and $f(t_1)$ both belong to $\partial\pi$. As such,
        \[J\coloneqq f([t_0,t_1])\cup\alpha\]
    forms a Jordan curve. Since $z_{\Ext}$ lie at positive distance from $\gamma$, then for $\delta\in(0,r)$ small enough, setting $O\coloneqq z_{\Ext}+\delta\mathbb D$, one has $O\setminus J=O\setminus(r\mathbb S^1)=O\setminus K$. Then, since $O\setminus(r\mathbb S^1)$ consists of exactly two connected components, and $K\cap O\cap\partial E\neq\emptyset$ from $z_{\Ext}\in\partial E$, one deduces $\{O\cap\Int J,O\cap\Ext J\}=\{O\cap\Ext K,O\setminus(K\cup\Ext K)\}$. Observing that $\Ext K\subset\Ext J$ as $\Ext K$ is unbounded, connected and avoids $J$, one gets $O\cap\Int J=O\setminus(K\cup\Ext K)$. As a consequence, since the connected set $g[(0,s_K)]\subset\R^2\setminus J$ avoids $\Ext K$ by definition and $g(s_K)=z_\Ext\in O\cap J$, then $g[(0,s_K)]\subset\Int J$. In particular, since $g(0)=0\notin J$,
        \[0\in\Int J\quad\text{while}\quad f(1)\in \Ext K\subset\Ext J.\]
    Now, set $z_\gamma\coloneqq f(\frac{t_0+t_1}2)$. Let $\pi_0,\pi_1\subset\R^2$ be the unique simple paths from $z_\Ext$ to $z_\gamma$ in $J$ that avoids $f(t_0)$ and $f(t_1)$, respectively. By the Jordan-Sch\"onflies theorem, there exists a homeomorphism $\psi:\R^2\to\R^2$ such that $\psi(J)=\mathbb S^1$. By construction, $\pi_1$ lie at positive distance from $f([t_1,1])$ and $\R^2\setminus(\varepsilon\mathbb D)$, hence there exists $\delta_1>0$ such that $\psi(\pi_1)+\delta_1\mathbb D$ avoids $\psi[f([t_1,1])\cup\R^2\setminus(\varepsilon\mathbb D)]$. Set
        \[U'\coloneqq\mathbb D\cup[\psi(\pi_1)+\delta_1\mathbb D]\quad\text{and}\quad U\coloneqq\psi^{-1}(U').\]
    By construction, $U'\subset\psi(\Int J)\cup\psi(\varepsilon\mathbb D)$, hence $U\subset\varepsilon\mathbb D$ as $\Int J\subset\varepsilon\mathbb D$. Indeed, $\R^2\setminus \varepsilon\mathbb D$ is connected, unbounded, and avoid $J\subset\varepsilon\mathbb D$, hence it lies within $\Ext J$. Clearly, $0\in U$. It therefore remains to check that $U\setminus\gamma$ is connected. To that end, let us first show that $\psi(z_\gamma)+\delta_1\mathbb D$ intersects a unique connected component of $U'\setminus\psi(\gamma)$. By construction, $\pi_0$ lie at positive distance from $f([0,t_0])$, hence there exists $\delta_0\in(0,\delta_1)$ such that $\psi(\pi_0)+\delta_1\mathbb D$ avoids $\psi\circ f([0,t_0])$. Clearly, $[\psi(z_\gamma)+\delta_1\mathbb D]\setminus\psi(\gamma)$ consists of exactly two connected components, one containing $(1+\frac{\delta_1}{2})\psi(z_\gamma)$, and the other $(1-\frac{\delta_0}{2})\psi(z_\gamma)$. Then, since $\Psi\circ f([0,t_0])\subset\overline{\mathbb D}=\clInt\Psi(J)$ from $f(0)\in\Int J$ while $(1+\frac{\delta_0}2)\psi(\pi_0)\subset\R^2\setminus\overline{\mathbb D}$, then $(1+\frac{\delta_0}2)\psi(\pi_0)$ avoids $\psi(\gamma)$ by definition of $\delta_0$. Similarly, $(1-\frac{\delta_1}2)\psi(\pi_1)$ avoids $\psi(\gamma)$. Finally,
        \[(1+\tfrac{\delta_1}{2})\psi(\pi_1)\cup (1-\tfrac{\delta_0}{2})\psi(\pi_0)\cup[(1+\tfrac{\delta_1}{2})\psi(z_\Ext),(1-\tfrac{\delta_0}{2})\psi(z_\Ext)]\]
    forms a path from $(1+\frac{\delta_1}{2})\psi(z_\gamma)$ to $(1-\frac{\delta_0}{2})\psi(z_\gamma)$ that avoids $\psi(\gamma)$. This shows that $\psi(z_\gamma)+\delta_1\mathbb D$ intersects a unique connected component of $U'\setminus\psi(\gamma)$, denoted $Q$. Next, observe that $\psi(\gamma\setminus\{0\})\cap U'=\psi\circ f[(0,t)]$ for some $t_U\in(\frac{t_0+t_1}2,t_1]$ and consider the set $I$ of $t\in(t,t_U)$ such that $f(t)$ avoids the boundary of every connected component of $U'\setminus\psi(\gamma)$ different from $Q$. That $I\neq\emptyset$ has been shown above since $z_\Ext=f(\frac{t_0+t_1}2)$. Moreover, using Proposition~\ref{prop_local_flatness}, one can check that $I$ must be both open and closed. Hence, $I=(0,t_U)$. Finally, let $z\in U'\setminus\psi(\gamma)$. Clearly, $U'\setminus\{\psi(0)\}$ is path-connected. Then, there exists a continuous path $h:[0,1]\to U'\setminus\{\psi(0)\}$ from $z$ to $\psi\circ f(t)$ for some $t\in(0,t_U)$ such. Up to considering a first-intersection time, one can assume that $h(t)\notin\psi(\gamma)$ for all $t\in[0,1)$. Then, since $t\in I$, $h(t)\in Q$ for $t\in[0,1)$ big enough, and therefore $z=h(0)\in Q$. This shows $U'\setminus\psi(\gamma)=Q$, hence $U\setminus\gamma$ is connected by applying $\psi^{-1}$.
\end{proof}

\begin{proposition}[Face hull]
    \label{prop_face_hull}
    If $H\subset X$ and $U$ is a face of $H_{\R^2}$, define its \emph{hull} by
        \[U^*\coloneqq\overline{U}\cup\bigcup_{C\in\mathfrak C(H^{\partial U})}\clInt C_{\R^2},\]
    where $\mathfrak C(H^{\partial U})$ denotes the set of cycles in $H^{\partial U}$. Then, $U^*$ is a closed connected set that contains $U$ and is bounded whenever $U$ is, and $U^*\setminus U$ does not intersect any unbounded face of $H_{\R^2}$. Further, one has that
        \begin{itemize}
            \item[\textnormal{(i)}] $(H^{\partial U^*})_{\R^2}=\partial U^*\subset\partial U$,
            \item[\textnormal{(ii)}] if $C\subset H^{\partial U^*}$ is a cycle then $U^*=\clInt C_{\R^2}$, and
            \item[\textnormal{(iii)}] the graph $H^{\partial U^*}$ has all its vertices with degree at least $2$.
        \end{itemize}
\end{proposition}

\begin{proof}
    Since $U$ is connected, so is $\overline{U}$. As $\clInt C_{\R^2}$ is homeomorphic to $\overline{\mathbb D}$ hence connected and intersects $\overline{U}$ for each $C\in\mathfrak C(H^{\partial U})$, it follows that $U^*$ is connected. To see that $U^*$ is closed, note that although $\mathfrak C(H^{\partial U})$ might be infinite, if $z\notin U^*$, then $z$ lies at a positive distance $\delta>0$ from the closed set $\overline U$. Therefore, for all $C\in\mathfrak C(H^{\partial U})$, since $z\notin\clInt C_{\R^2}$ from $z\notin U^*$ and $C_{\R^2}$ is a Jordan curve in $\overline U$, then $z$ lie at distance at least $\delta$ from $\clInt C_{\R^2}$. This shows $z+\delta\mathbb D\subset\R^2\setminus U^*$, hence $U^*$ is indeed closed. Now, if $U$ is bounded, then $\overline U$ avoids the connected set $\R^2\setminus (R\mathbb D)$ for $R>0$ big enough, hence every Jordan curve $J\subset\overline U$ satisfies $\R^2\setminus (R\mathbb D)\subset\Ext J$, implying $\clInt J\subset R\mathbb D$, and thus $U^*\subset R\mathbb D$. This shows $U^*$ is bounded whenever $U$ is. Next, if $z\in U^*\setminus (U\cup H_{\R^2})$, then by definition, $z\in\Int J$ for some Jordan curve $J\subset H_{\R^2}$, hence since $\Int J$ is bounded, then it does not intersects any unbounded connected component of $\R^2\setminus H_{\R^2}$. This shows that $U^*\setminus U$ does not intersect any unbounded face of $H_{\R^2}$. 
    
    Let us now show item (i). To that end, set $E_\Int\coloneqq\{e\in E(H^{\partial U}):\exists C\in\mathfrak C(H^{\partial U}),~\gamma_e\cap\Int J\neq\emptyset\}$ and
        \[U'\coloneqq U\cup\bigcup_{C\in\mathfrak C(H^{\partial U})}\Int C_{\R^2}\cup\bigcup_{e\in E_\Int}\gamma_e.\]
    By construction, $U'\subset U^*$ and $\overline{U'}=U^*$. By construction, $U$ is a face of $(H^{\partial U})_{\R^2}=\partial U$ using Corollary~\ref{coro_boundary_graph}. Moreover, for each $C\in\mathfrak C(H^{\partial U})$ and $z\in\Int C_{\R^2}$, either $z\notin (H^{\partial U})_{\R^2}$, in which case $z$ belong to a face of $(H^{\partial U})_{\R^2}$ included in $\Int C_{\R^2}$, or $z\in\gamma_e$ for some $e\in E_\Int$. This shows that $U'$ is an union of faces for $(H^{\partial U})_{\R^2}$ and embedded edges in $H^{\partial U}$. Applying Corollary~\ref{coro_boundary_graph} then gives
        \[\partial U'=([H^{\partial U}]^{\partial U'})_{\R^2}.\]
    This has two consequences. First, $\partial U^*=\partial\overline{U'}\subset\partial U'\subset\partial U$. Second, $\partial U'$ is a union of embedded edges in $H^{\partial U}$. Hence $U^*=\overline{U'}$ is an union of faces for $(H^{\partial U})_{\R^2}$ and embedded edges in $H^{\partial U}$. Finally, applying Corollary~\ref{coro_boundary_graph} gives $\partial U^*=([H^{\partial U}]^{\partial U^*})_{\R^2}=(H^{\partial U})_{\R^2}$ where the last equality uses $\partial U^*\subset\partial U$. This proves item (i).

    To get item (ii), first observe that if $C\subset H^{\partial U^*}$ is a cycle, then since $\partial U^*\subset\partial U$ by item (i), $C\in\mathfrak C(H^{\partial U})$, so that $\clInt C_{\R^2}\subset U^*$ by definition of $U^*$. Next, assume without loss of generality that $C_{\R^2}=\mathbb S^1$ up to applying the Jordan-Sch\"onflies theorem. Pick a point $z\in C_{\R^2}\setminus V$. Then, there exists $\varepsilon\in(0,1)$ such that setting $O\coloneqq z+\varepsilon\mathbb D$, $O\setminus \mathbb S^1=O\setminus H_{\R^2}$. Identifying the connected components, one gets
        \[\{O\cap\mathbb D, O\setminus\overline{\mathbb D}\}=\{O\cap U, O\setminus\overline{U}\}.\]
    Note that $O\cap U=O\setminus\overline{\mathbb D}$ is impossible. Indeed, one has $O\setminus\overline{\mathbb D}\subset U^*$ and $O\cap\overline{\mathbb D}=O\cap\clInt C_{\R^2}\subset U^*$ if this holds, which imply $O\subset U^*$ and contradicts that $z\in C_{\R^2}\subset\partial U^*$. Hence, $O\cap U=O\cap\mathbb D$. Therefore, as $U$ is connected and avoids $C_{\R^2}$, one gets $U\subset\Int C_{\R^2}$ and thus $\overline U\subset\clInt C_{\R^2}$. Now, if $J\subset\overline U$ is a Jordan curve, then since $\Ext C_{\R^2}$ is unbounded, connected, and avoid $J$, then $\Int J$ avoids $\Ext C_{\R^2}$, i.e., $\clInt J\subset\overline U$. Together with the definition of $U^*$, one deduces that $U^*\subset\clInt C_{\R^2}$ as desired.

    It remains to show item (iii). Let $z$ be a vertex of $H^{\partial U^*}$. Let $\varepsilon>0$ be such that $z+\varepsilon\mathbb D$ only intersect embedded edges of $H$ that are adjacent to $z$, and $(z+\varepsilon\mathbb D)\cap p(V)=\{z\}$. Such $\varepsilon$ exists by local finiteness of the embedding. Since $U^*$ is connected and not reduced to a single point, then $z$ is not isolated in $U^*$. Hence, there exists $z'\in z+\varepsilon\mathbb D$ distinct from $z$. Moreover, since $z\in\partial U^*$, there exists $z''\in (z+\varepsilon\mathbb D)\setminus U^*$. Clearly, there exists a path $\gamma\subset\R^2$ between $z'$ and $z''$ in $(z+\varepsilon\mathbb D)\setminus \{z\}$. As $z'\in U^*$ while $z''\notin U^*$, there must exists $y\in\gamma$ with $y\in\partial U^*$. Then, as $y\notin p(V)$, it must exist an edge $e$ of $H^{\partial U^*}$ such that $y\in\gamma_e$. By construction of $\varepsilon$, $z\in\gamma_e$. This already shows that $u$ has degree at least one in $H^{\partial U^*}$. Next, applying Proposition~\ref{prop_local_connectedness}, there exists an open neighborhood $O\subset z+\varepsilon\mathbb D$ of $z$ such that $O\setminus\gamma_e$ is connected. Since $\gamma_e\subset\partial U^*$, there exists $x\in O\setminus\gamma_e$ with $x\notin U^*$. Since $\gamma_e\subset\partial U$ from $\partial U^*\subset\partial U$ in item (i), there exists also $x'\in O$ with $x'\in U$. Since $U$ avoids $H_{\R^2}$, then $x'\in O\setminus\gamma_e$. As $O\setminus\gamma_e$ is open and connected, there exists a path $\pi\subset O\setminus\gamma_e$ between $x$ and $x'$. As $x'\in U\subset U^*$ while $x\notin U^*$, then there exists $x''\in\pi$ with $x''\in\partial U^*$. Then, by construction, $x''\in\gamma_{e'}$ for some edge $e$ in $H^{\partial U^*}$ different from $e$, and $z\in\gamma_{e'}$. This shows $u$ has degree at least $2$ in $H^{\partial U^*}$. The proof is complete. 
\end{proof}

\begin{corollary}
    \label{coro_bounded_face}
    For any $H\subset X$ and bounded face $U$ of $H_{\R^2}$, there exists a cycle $C\subset H^{\partial U}$ such that $U\subset\Int C_{\R^2}$.
\end{corollary}

\begin{proof}
    Since $U$ is bounded, so is its hull $U^*$. Consequently, $\partial U^*$ is bounded and non-empty. By local finiteness, $H^{\partial U^*}$ is therefore a finite non-empty graph. Since every one of its vertices has degree at least $2$, it follows that it contains a cycle $C$. Finally, $C\subset H^{\partial U}$ and $U\subset U^*=\clInt C_{\R^2}$, hence $U\subset\Int C_{\R^2}$ since $U$ is open. This concludes the proof.
\end{proof}

\begin{proposition}
    \label{prop_boundary_connectedness}
    Fix a connected graph $H\subset X$ and a face $U$ of $H_{\R^2}$. Then, $H^{\partial U}$ is connected.
\end{proposition}

\begin{proof}
    If $H$ is reduced to a single vertex, the result is clear. Therefore, one can assume without loss of generality that $H$ has no isolated vertices. For each vertex $u$ of $H^{\partial U}$, using local finiteness and since $u\in\partial U$, there exists $z_u\in U$ close enough to $u$ such that $u+\|z_u-u\|\mathbb S^1$ intersects some embedded edges in $H_{\R^2}$, all of which are adjacent to $u$. Let $\pi_u$ denote the unique simple path obtained by traversing the circle $u+\|z_u-u\|\mathbb S^1$ clockwise from $z_u$ to the first embedded edge $\gamma_{e_u}$ encountered, with $e_u\in E(H)$. By construction, $e_u\in H^{\partial U}$. Now, fix two distinct vertices $u,v$ of $H^{\partial U}$. If $\gamma_{e_u}\cap\gamma_{e_v}\neq\emptyset$, then $u$ and $v$ are clearly connected in $H^{\partial U}$. Assume $\gamma_{e_u}\cap\gamma_{e_v}=\emptyset$. Let $\pi_{u, v}$ be any simple path from $z_u$ to $z_v$ in the connected open set $U$. Then, $\pi_u\cup\pi_{u, v}\cup\pi_v$ contains a simple path $\pi$ from $\gamma^u$ to $\gamma^v$ lying entirely within $U$ except for its endpoints. Next, consider the set $\Pi$ of simple paths $P\subset H$ between $e_u$ and $e_v$. Since $H$ is connected, $\Pi\neq\emptyset$. For each $P\in\Pi$, there exists a unique Jordan curve
        \[J_P\subset P_{\R^2}\cup\gamma_{e_u}\cup\gamma_{e_v}\cup\pi.\]
    Let $P$ be a path of $\Pi$ for which the integer $\#[V\cap\Int J_P]$ is minimal. Let us show that $P\subset H^{\partial U}$. Without loss of generality, up to applying the Jordan-Sch\"onflies theorem, one can assume that $J_P=\mathbb S^1$. Let $e$ be an edge of $P$. Assume by contradiction that $e$ is not an edge of $H^{\partial U}$. Then, $\gamma_e\subset\partial W$ for some face $W$ of $H_{\R^2}$ different from $U$ intersecting $\mathbb D$. Since $U\cap W=\emptyset$, then $W$ avoids $J_P$. Hence, as $W$ intersects $\mathbb D=\Int J_P$, $W\subset\mathbb D$. In particular, $W$ is bounded, and there exists a cycle $C\subset H^{\partial W}$ such that $W\subset\Int C_{\R^2}$. Observe that
        \[\gamma_e\subset\R^2\setminus\mathbb D=\overline{\R^2\setminus\overline{\mathbb D}}\subset\clExt C_{\R^2}\]
    since $\R^2\setminus\overline{\mathbb D}$ is connected, unbounded, and $C_{\R^2}\subset\partial W\subset\overline{\mathbb D}$. Since one has also $\gamma_e\subset\overline W\subset\clInt C_{\R^2}$, then $\gamma_e\subset \clExt C_{\R^2}\cap\clInt C_{\R^2}=C_{\R^2}$, i.e., $e\in E(C)$. This shows $E(C)\cap E(P)\neq\emptyset$. Fix $e'\in E(C)\setminus E(P)$ and consider the connected component $\Gamma$ of $e'$ in the graph $[V(C), E(C)\setminus E(P)]$. Then, $\Gamma$ is a path joining distinct vertices of $P$, and $\#V(\Gamma)\geq 3$. Consider the unique simple path $P'\in\Pi$ between $e_u$ and $e_v$ in $P\cup\Gamma$ that contains $\Gamma$. By construction, $P'_{\R^2}\subset \clInt J_P$, hence $J_{P'}\subset \clInt J_P$ which imply $\Int J_{P'}\subset\Int J_P$. As such, $\#[V\cap\Int J_{P'}]\leq \#[V\cap\Int J_P]$. Moreover, $V(\Gamma)\setminus V(P)\neq\emptyset$ hence $\Gamma_{\R^2}\subset J_{P'}$ contains a point $z\in V\cap \Int J_P$. Then, $z\notin\Int J_{P'}$ and $\#[V\cap\Int J_{P'}]<\#[V\cap\Int J_P]$. This contradicts that $P$ minimizes $\#[V\cap\Int J_P]$ in $\Pi$. Hence, $e$ must be an edge of $H^{\partial U}$. Finally, one deduces that $P\subset H^{\partial U}$, showing that $u$ and $v$ are connected in $H^{\partial}$. This completes the proof.
\end{proof}

\begin{proposition}
    \label{prop_at_most_one_unbounded_face}
    Fix a graph $H\subset X$ such that all of its connected components have at most one end. Then, $H_{\R^2}$ has at most one unbounded face.
\end{proposition}

\begin{proof}
    Assume $U$ is an unbounded face of $H_{\R^2}$. Consider the hull $U^*$ of $U$. As $U^*\setminus U$ do not intersect any unbounded face of $H_{\R^2}$, it remains to check that every point $z\in\R^2\setminus (H_{\R^2}\cup U^*)$ belongs to a bounded connected component of $\R^2\setminus H_{\R^2}$. Let $z\in\R^2\setminus (H_{\R^2}\cup U^*)$. As $z\notin U^*$, $U^*\neq\R^2$ hence $\partial U^*\neq\emptyset$. Consider a continuous path $f:[0,1]\to\R^2$ from $z$ to $\partial U^*$ with $f(t)\notin U^*$ for all $t\in[0,1)$. Let us first show one can assume without loss of generality that $f(1)\notin V$. Assume $f(1)=u\in V$. Then, using local finiteness and because $u$ has degree at least $1$ in $H^{\partial U*}$, fixing $\varepsilon>0$ small enough and setting $S\coloneqq u+\varepsilon\mathbb S^1$, $S$ intersects $\partial U^*$ as well as $f[(0,1)]$ but avoids $V$. Fix $t\in(0,1)$ such that $f(t)\in S$ and consider the simple path obtained by traversing $S$ clockwise at constant speed from $f(t)$ to the first point of $\partial U^*$ encountered. Then,
        \[\tilde f:s\mapsto\begin{cases}
            f(s) &\text{if $s\in[0, t)$}\\
            \alpha(\tfrac{s-t}{1-t})&\text{if $s\in[t,1]$}
        \end{cases}\]
    forms a continuous path from $z$ to $\alpha(1)\in\partial U^*\setminus V$ such that $\tilde f(s)\notin U^*$ for all $s\in[0,1)$, as desired. From now on, up to considering $\tilde f$ instead of $f$, let us assume that $f(1)\notin V$. Since all the vertices of $H^{\partial U^*}$ have degree at least two in this graph and $f(1)\in\partial U^*$, there exists a $2$-regular connected graph $\Gamma\subset H^{\partial U^*}$ such that $f(1)\in\Gamma_{\R^2}$. Note that $\Gamma$ can not be a cycle, as otherwise one would have $U\subset U^*=\clInt \Gamma_{\R^2}$, contradicting that $U$ is unbounded. Hence, $\Gamma$ is isomorphic to $\Z$. Let $K$ denote the set of vertices $v\in V(H)$ that lie in the compact set $f([0,1])$, or are the endpoints of an edge $e\in E(H)$ such that $\gamma_e\cap f([0,1])\neq\emptyset$. By local finiteness of the embedding, $\#K<\infty$, and since $f([0,1])\cap\Gamma_{\R^2}\neq\emptyset$, then $K$ contains at least one vertex of $\Gamma$. On the one hand, $\Gamma[V\setminus K]$ contains exactly two infinite connected components because $\Gamma$ is isomorphic to $\Z$. On the other hand, the component $H_\Gamma$ of $\Gamma$ in $H$ is one-ended, hence $H_\Gamma[V\setminus K]$ has a unique infinite connected component. Consequently, there must exist a simple path $P\subset H_\Gamma[V\setminus K]$ whose endpoints belong to distinct infinite connected components of $\Gamma[V\setminus K]$, while all other vertices of $P$ lie outside $V(\Gamma)$. Let $P'$ be the only simple path joining the endpoints of $P$ in $\Gamma$. Let $C\coloneqq P\cup P'$ be the cycle obtained by joining $P$ and $P'$. By construction, $f(1)$ lie in $C_{\R^2}$, at positive distance from $C_{\R^2}\setminus\Gamma_{\R^2}$. Up to applying the Jordan-Sch\"onflies theorem to $\Gamma_{\R^2}\cup\{\infty\}\subset\R^2\cup\{\infty\}$, one can assume without loss of generality that $\Gamma_{\R^2}=\{0\}\times\R$. Then, because $f(1)\notin V$, by local finiteness, considering $\delta>0$ small enough, setting $O\coloneqq f(1)+\delta\mathbb D$, one has $O\setminus\Gamma_{\R^2}=O\setminus H_{\R^2}=O\setminus C_{\R^2}$. Since $O\setminus\Gamma_{\R^2}$ consists of exactly two connected components, identifying the latter using the previous equality and $\Gamma_{\R^2}\subset\partial U^*\subset\partial U$ gives $\{O\cap U,O\setminus \overline U\}=\{O\cap\Int C_{\R^2}, O\cap\Ext C_{\R^2}\}$. Since $U$ is an unbounded face of $H_{\R^2}$ and $C_{\R^2}\subset H_{\R^2}$ is a Jordan curve, then $U\subset\Ext C_{\R^2}$ and it follows that $O\setminus\overline{U}=O\cap\Int C_{\R^2}$. By construction of $f$ and definition of $K$, 
        \[f([0,1])\cap C_{\R^2}\subset f([0,1])\cap (\Gamma\cup H[V\setminus K])_{\R^2}\subset f([0,1])\cap\partial U^*=\{f(1)\},\]
    which implies either $f([0,1])\subset\clInt C_{\R^2}$ or $f([0,1])\subset\clExt C_{\R^2}$ since $f([0,1])\setminus\{f(1)\}$ is connected. Now, since for $t\in(0,1)$ close enough to $1$ one has $f(t)\in O$ while $f(t)\notin U^*$ hence
        \[f(t)\in O\setminus U^*\subset O\setminus\overline U=O\cap\clInt C_{\R^2},\]
    one deduces $f([0,1])\subset\clInt C_{\R^2}$. In particular, $z=f(0)\in\Int C_{\R^2}$, which shows $z$ belongs to a face of $\R^2$ included within $\Int C_{\R^2}$, hence bounded. This concludes the proof.
\end{proof}

\subsection{Proof of Proposition~\ref{prop_ipplanar_implies_unimod}}

In this subsection, we prove Proposition~\ref{prop_ipplanar_implies_unimod}.

\begin{lemma}
    \label{lemma_jordan_extension}
    If $f:[0,1]\to\gamma\subset\R^2$ is an homeomorphism and $0<t^-<t^+<1$, then there exists a Jordan curve $J$ such that $f([t^-,t^+])\subset J$.
\end{lemma}

\begin{proof}
    Using Proposition~\ref{prop_local_flatness} at $t^-$, one can check that there is a simple path $\pi^-$ from $f(t^-)$ to a point $z^-\notin f([0,1])$ with $\pi^-\setminus\{f(t^-)\}\subset\R^2\setminus f([0,1])$. If $U$ denotes the connected component of $z^-$ in $\R^2\setminus f([0,1])$, then $f(t^-)\in\partial U$. Using Proposition~\ref{prop_local_flatness}, one can check that the set $I$ of $t\in(0,1)$ such that $f(t)\in\partial U$ is both open and closed in the connected set $(0,1)$. Hence, since $t^-\in I$, $I=(0,1)$. In particular, $f(t^+)\in\partial U$. Using Proposition~\ref{prop_local_flatness} at $t^+$, one then checks that there exists a simple path $\pi^+$ from $f(t^+)$ to a point $z^+\in U$ with $\pi^+\setminus\{f(t^+)\}\subset\R^2\setminus f([0,1])$. Since both $z^-$ and $z^+$ belong to the open connected set $U$, there exists a simple path $\gamma\subset U$ between those two points. Then, by construction, $\pi^-\cup\gamma\cup\pi^+$ contains a simple path $\pi$ between $f(t^-)$ and $f(t^+)$ such that $\pi\setminus f(\{t^-,t^+\})\subset\R^2\setminus f([0,1])$. Finally, this implies $J\coloneqq f([t^-,t^+])\cup\pi$ forms a Jordan curve, and concludes the proof.
\end{proof}

\begin{proposition}
    \label{prop_Y_fix}
    Fix $g\in G$ and two distinct vertices $u,v\in V$. Assume $g$ fixes a simple path $P\subset X$ between $u$ and $v$, as well as two distinct neighbors of $u$ that do not belong to $V(P)$. Then, $g$ fixes all the neighbors of $v$.
\end{proposition}

\begin{proof}
    Fix a simple path $P\subset X$ from $u$ to $v$ as well as two distinct neighbors $u'$ and $u''$ of $u$ that do not belong to $V(P)$. Assume $g$ preserves $P$, $u'$, and $u''$. Let $W$ denote the set of neighbors of $v$ that do not belong to $V(P)$. Since there is nothing to be shown when $W=\emptyset$, one can assume $W\neq\emptyset$. For each $w\in W$, fix an homeomorphism $f_w:[0,1]\to\pi_w\coloneqq \gamma_{\{u', u\}}\cup P_{\R^2}\cup\gamma_{\{v, w\}}$. For all $w\in W$, one can fix $0<t^-<t^+<1$ such that $f_w^{-1}(u),f_w^{-1}(v)\in[t^-,t^+]$, so that applying Lemma~\ref{lemma_jordan_extension}, there exists a Jordan curve $J_w$ with $f_w([t^-,t^+])\subset J_w$. By construction,
        \begin{equation}
            \label{eq_positive_distance}
            P_{\R^2}\subset J_w\quad\text{and}\quad\{u,v\}\cap\overline{J_w\setminus\pi_w}=\emptyset
        \end{equation}
    for each $w\in W$. Consider $\Psi\coloneqq\Psi_g$ given by invariant proper planarity, that extend the action of $g$ on $X$ to an homeomorphism of the plane. Applying $\Psi$ to the set equality in \eqref{eq_positive_distance} gives
        \begin{equation}
            \label{eq_positive_distance_psi}
            \{u, v\}\cap\overline{\Psi(J_w)\setminus\pi_{gw}}=\Psi(\{u,v\})\cap\overline{\Psi(J_w)\setminus\Psi(\pi_w)}=\emptyset
        \end{equation}
    for each $w\in W$. Up to applying the Jordan-Sch\"onflies theorem on $J_w$ for some $w\in W$, one can assume without loss of generality that
        \[\gamma_{\{u', u\}}\cup P_{\R^2}\subset\mathbb S^1.\]
    Next, for each $w\in W$ and $r\in(0,\|w-v\|)$, let $\chi_w^r$ denote the connected component of $w$ in $\gamma_{\{v, w\}}\setminus (v+r\mathbb S^1)$, and $\gamma_w^r\coloneqq\gamma_{\{v, w\}}\setminus\chi_w^r$ be its complement in $\gamma_{\{v, w\}}$. Then, fixing $w\in W$, $\gamma_w^r$ is connected for all $r\in(0,\|w-v\|)$, and one can check that $\sup_{z\in\gamma_w^r}\|z-v\|\to0$ as $r\to 0$. Since $\{u,v\}$ lie at positive distance from $[J_w\setminus\pi_w]\cup[\Psi_g(J_w)\setminus\pi_{gw}]$ by (\ref{eq_positive_distance}, \ref{eq_positive_distance_psi}) and $W$ is finite, this implies there exists $0<r<\min(\{\|w-v\|:w\in W\}\cup\{\|u'-u\|,\|u''-u\|,\frac12\|u-v\|\})$ small enough so that
        \[[(v+r\mathbb S^1)\cup\gamma_{w'}^r]\cap [(J_w\setminus\pi_w)\cup(\Psi_g[J_w]\setminus\pi_{gw})]=\emptyset\]
    for every $w,w'\in W$. In particular,
        \[[\gamma_w^r\setminus\{v\}]\cap[J_{w'}\cup \Psi_g(J_{w''})]\subset(\gamma_w^r\setminus \{v\})\cap(\pi_{w'}\cup\pi_{gw''})=\emptyset\]
    for all $w, w',w''\in W$ with $w\notin\{w', gw''\}$. Let $z_u$ denotes the unique intersection point of $P_{\R^2}\subset\mathbb S^1$ with $u+r\mathbb S^1$. Up to applying a reflection of the plane, one can assume without loss of generality that when traversing the circle $u+r\mathbb S^1$ anti-clockwise from $z_u$, one intersects $\gamma_{\{u, u''\}}$ before $\gamma_{\{u, u'\}}$. Let $z_v$ denotes the unique intersection point of $P_{\R^2}\subset\mathbb S^1$ with $v+r\mathbb S^1$. For each $J\in\mathcal J\coloneqq\{J_w\}_{w\in W}\cup\{\Psi(J_w)\}_{w\in W}$, denote by $Q_J\in\{\Int J, \Ext J\}$ the connected component of $\R^2\setminus J$ that is encountered immediately when traversing the circle $v+r\mathbb S^1$ clockwise from $z_v$. 
    
    Let us show that $Q_{\Psi(J_w)}=\Psi(Q_{J_w})$ for each $w\in W$. To that end, for each $J\in\mathcal J$, denote by $Q_J'$ the connected component of $\R^2\setminus J$ that contains $\gamma_{\{u, u''\}}\setminus\{u\}$. By definition, since $\Psi(\gamma_{\{u, u''\}}\setminus\{u\})=\gamma_{\{u, u''\}}\setminus\{u\}$ from $gu=u$ and $gu''=u''$, then clearly $Q'_{\Psi(J_w)}=\Psi(Q'_{J_w})$ for each $w\in W$. Additionally, for each $J\in\mathcal J$, $Q_J=Q_J'$. To see that, first observe that $Q_J'$ corresponds to the connected component of $\R^2\setminus J$ that is encountered immediately when traversing the circle $u+r\mathbb S^1$ anti-clockwise from $z_v$. This follows from the fact that $\gamma_{\{u, u''\}}$ is intersected first when traversing $u+r\mathbb S^1$ anti-clockwise from $z_v$. Therefore, one can check that there exists a circle arc close enough to the simple path joining $z_u$ to $z_v$ in $P_{\R^2}\subset\mathbb S^1$, that connects $Q_J'$ to $Q_J$ and avoids $J$, implying $Q_J=Q_J'$. Finally, putting together the two intermediate results, one gets
        \begin{equation}
            \label{eq_commute_psi}
            Q_{\Psi(J_w)}=Q'_{\Psi(J_w)}=\Psi(Q'_{J_w})=\Psi(Q_{J_w})
        \end{equation}
    for each $w\in W$, as desired. Next, for each $J\in\mathcal J$, define
        \[N[J]\coloneqq1+\#\{w\in W:\gamma_w^r\setminus\{v\}\subset Q_J\}.\]
    First, observe that for each $w\in W$ and $J\in\mathcal J$, $\gamma_w^r\setminus\{v\}$ is either contained within $Q_J$ or $\R^2\setminus Q_J$. Using that $\Psi(\gamma_{g^{-1}w'}^r\setminus v)\cap(\gamma_{w'}^r\setminus\{v\})\neq\emptyset$ for each $w'\in W$ and $gW=W$, fixing $w\in W$, one can then write
        \begin{equation}
            \label{eq_N_Psi_inv}
            \begin{split}
                N[\Psi(J_w)]&=1+\#\{w'\in W:\Psi(\gamma_{w'}^r\setminus\{v\})\subset Q_{\Psi(J_w)}\}\\
            &=1+\#\{w'\in W:\Psi(\gamma_{w'}^r\setminus\{v\})\subset \Psi(Q_{J_w})\}=N[J_w],
            \end{split}
        \end{equation}
    where the second equality uses \eqref{eq_commute_psi}. Let us now show that there exists a bijection $h:W\to\range1{\#W}$ such that $N[J_w]=h(w)=N[\Psi(J_{g^{-1}w})]$ for each $w\in W$. To that end, consider the the enumeration $(w_i)_{1\leq i\leq\# W}$ of $W$ such that if one traverse $v+r\mathbb S^1$ clockwise from $z$, one first encounters the simple paths $(\gamma_{w_i}^r)_{1\leq i\leq\#W}$ in this order. Then, since $\gamma_w^r\cap(v+r\mathbb S^1)=J_w\cap(v+r\mathbb S^1)=\Psi(J_{g^{-1}w})\cap(v+r\mathbb S^1)$ for each $w\in W$ by construction, then using the definition of $Q_J$,
        \begin{equation}
            \label{eq_w_i}
            N[J_{w_i}]\geq i\quad\text{and}\quad N[\Psi(J_{g^{-1}w_i})]\geq i
        \end{equation}
    for each $i\in\range1{\#W}$. Next, consider the enumeration $(w'_i)_{1\leq i\leq\# W}$ of $W$ such that if one traverse $v+r\mathbb S^1$ anti-clockwise from $z$, one first encounters the simple paths $(\gamma_{w_{\#W-i}}^r)_{1\leq i\leq\#W}$ in this order. Analogously, one gets
        \begin{equation}
            \label{eq_w'_i}
            N[J_{w'_i}]\leq i\quad\text{and}\quad N[\Psi(J_{g^{-1}w'_i})]\leq i
        \end{equation}
    for each $i\in\range1{\#W}$. One can then check that the correspondence between the enumerations $(w_i)_{1\leq i\leq\# W}$ and $(w'_i)_{1\leq i\leq\# W}$ that make \eqref{eq_w_i} and \eqref{eq_w'_i} compatible is $w_i=w'_i$ for each $i\in\range1{\#W}$. Then, setting $h(w_i)\coloneqq i$ for each $i\in\range1{\#W}$, $w\mapsto h(w)$ forms a bijection from $W$ to $\range1{\#W}$ such that $N[J_w]=h(w)=N[\Psi(J_{g^{-1}w})]$ for each $w\in W$. Finally, for each $w\in W$, using \eqref{eq_N_Psi_inv}, one can write
        \begin{equation*}
            \begin{split}
                h(w)=N[\Psi(J_{g^{-1}w})]=N[J_w]=N[\Psi(J_w)]=h(gw)
            \end{split},
        \end{equation*}
    so that applying $h^{-1}$, $gw=w$. This shows $g$ fixes all neighbors of $v$, as desired.
\end{proof}

\begin{corollary}
    \label{coro_fix_graph}
    If $g\in G$ fixes a vertex of degree at least $3$ and all of its neighbors, then $g=\mathrm{Id}$.
\end{corollary}

\begin{proof}
    Fix $g\in G$. Assume $g$ fixes a vertex $u\in V$ of degree at least $3$ and all of its neighbors. Let us show by induction that for all $n\geq1$, $g$ fixes every vertex $v\in V$ with distance at most $n$ from $u$. The initialization is trivial. Let $n\geq 1$ and assume $g$ fixes every vertex with distance at most $n$ from $u$. Let $v\in V$ be at distance $n+1$ from $u$. Then, $v$ is a neighbor of a vertex $v'\in V$ at distance $n$ from $u$. Additionally, there exists a simple path from $u$ to $v'$ with all its vertices having distance at most $n$ from $u$. Applying Proposition~\ref{prop_Y_fix} then gives that $gv=v$. This shows the heredity. Since $X$ is connected, all vertices of $V$ lie at positive distance from $u$, hence one has just shown that $gv=v$ for all $v\in V$, i.e., $g=\mathrm{Id}$.
\end{proof}

\begin{proof}[Proof of Proposition~\ref{prop_ipplanar_implies_unimod}]
    If $X$ has no vertices of degree at least $3$, then since it is infinite and connected, then $X$ must be isomorphic to either the semi-line graph $\Z_+$, or $\Z$. Clearly, both $\mathrm{Aut}(\Z_+)$ and $\mathrm{Aut}(\Z)$ are at most countable, hence the result follows in this case. Now assume that there exists a vertex $u\in V$ with degree at least $3$. Let $V_0$ be the set consisting of $u$ and all its neighbors. Since $X$ is locally finite, $\#V_0<\infty$. Set
        \[f:G\to V^{V_0},~g\mapsto (gv)_{v\in V_0}.\]
    The function $f$ is injective. Indeed, if $g,g'\in G$ are such that $f(g)=f(g')$, then
        \[f(g^{-1}g')=g^{-1}f(g')=g^{-1}f(g)=f(g^{-1}g)=f(\mathrm{Id}),\]
    i.e., $g^{-1}g'$ fixes all elements of $V_0$. Then, applying Corollary~\ref{coro_fix_graph} gives $g^{-1}g'=\mathrm{Id}$ and thus $g=g'$. Hence, $f$ realizes a bijection on its image, and since $V^{V_0}$ is countable, so is $G$.
\end{proof}

\section{Proofs of the main results}

\label{section_summary}

In this final section, we gather everything together to obtain the results stated in the introduction.

\begin{proof}[Proof of Proposition~\ref{prop_classif_non_planar}]
    The result is obtained by combining the constraints given by Corollaries~\ref{coro_classic_BK} and~\ref{coro_two_ended_components} with the examples of Propositions~\ref{prop_example_amenable_non_planar} and~\ref{prop_example_nonamenable_nonplanar}.
\end{proof}

\begin{proof}[Proof of Theorem~\ref{thm_planar_classif}]
    That $G$ must be countable and hence unimodular is given by Proposition~\ref{prop_ipplanar_implies_unimod}. The constraints are then obtained by adding Proposition~\ref{prop_at_most_2}, Theorem~\ref{thm_N1_is_2_implies_N2_finite} and Corollary~\ref{coro_nonamenable_planarity_constraints} to Proposition~\ref{prop_classif_non_planar}. Finally, the examples are provided by Corollary~\ref{coro_planar_amenable_examples} and Proposition~\ref{prop_example_nonamenable_planar}.
\end{proof}

\begin{proof}[Proof of Theorem~\ref{thm_forest_reducibility}]
    Obtained by combining Corollary~\ref{coro_amenable_forest_reducibility} and Proposition~\ref{prop_nonamenable_forest_reducibility}.
\end{proof}

\noindent\textbf{Acknowledgments.} The author warmly thanks his PhD advisors, David Coupier and Viet Chi
Tran, for their continuous support throughout this work, as well as Jean-Baptiste Gouéré, François Baccelli and Sébastien Martineau for stimulating discussions that greatly contributed to the development and refinement of
the ideas. This research was partly supported by the INRIA project-team \emph{PoPoPoP}, the ANR project \emph{GrHyDy} (ANR-20-CE40-0002), the CEFIPRA project \emph{Directed random networks and their scaling limits} (No. 6901), the CNRS RT
\emph{MAIAGES} (Action 2179), the University of Lille, and by a doctoral fellowship from ENS Paris.

\paragraph{AI use statement.} Generative artificial intelligence was not used for the mathematical research or the writing of this paper.

\bibliographystyle{amsalpha}
\bibliography{bibliography}

\end{document}